\documentclass[11pt,a4paper]{article}

\usepackage[T1]{fontenc}
\usepackage[english]{babel}
\usepackage{lmodern,microtype,amsmath,amssymb,amsthm,etoolbox}
\usepackage{booktabs,float}
\usepackage{tikz}
\usetikzlibrary{arrows.meta}
\usepackage[margin=27mm]{geometry}
\numberwithin{equation}{section}
\newsavebox{\resultboxcontent}
\newenvironment{resultframe}{%
  \par\addvspace{8pt}%
  \begingroup
  \setlength{\fboxsep}{8pt}%
  \setlength{\fboxrule}{0.5pt}%
  \begin{lrbox}{\resultboxcontent}%
  \begin{minipage}{\dimexpr\linewidth - 2\fboxsep - 2\fboxrule\relax}%
}{%
  \end{minipage}%
  \end{lrbox}%
  \noindent\fbox{\usebox{\resultboxcontent}}%
  \endgroup
  \par\addvspace{8pt}%
}
\newtheoremstyle{boxedresult}%
  {0pt}{0pt}%
  {\itshape}%
  {}%
  {\bfseries}%
  {.}%
  {.5em}%
  {}
\theoremstyle{boxedresult}
\newtheorem{lemma}{Lemma}[section]
\newtheorem{theorem}{Theorem}[section]
\newtheorem{proposition}{Proposition}[section]
\newtheorem{corollary}{Corollary}[section]
\newtheorem*{restatedinner}{\restatedtitle}
\BeforeBeginEnvironment{lemma}{\begin{resultframe}}
\AfterEndEnvironment{lemma}{\end{resultframe}}
\BeforeBeginEnvironment{theorem}{\begin{resultframe}}
\AfterEndEnvironment{theorem}{\end{resultframe}}
\BeforeBeginEnvironment{proposition}{\begin{resultframe}}
\AfterEndEnvironment{proposition}{\end{resultframe}}
\BeforeBeginEnvironment{corollary}{\begin{resultframe}}
\AfterEndEnvironment{corollary}{\end{resultframe}}
\newenvironment{restated}[3]{%
  \def\restatedtitle{#1~\ref{#2}}%
  \begin{resultframe}%
  \begin{restatedinner}[{#3, restated}]%
}{\end{restatedinner}\end{resultframe}}
\theoremstyle{remark}
\newtheorem{remark}{Remark}[section]
\usepackage[round,authoryear]{natbib}
\PassOptionsToPackage{hyphens}{url}
\definecolor{linkBlue}{HTML}{1C4E94}
\definecolor{citeBlue}{HTML}{257DE0}
\usepackage[colorlinks=true,linkcolor=linkBlue,citecolor=citeBlue,urlcolor=linkBlue]{hyperref}
\hypersetup{
  pdftitle={Minimax Rates for Wasserstein Barycenters and Quantile Covariance Kernels: Three Sampling Regimes},
  pdfauthor={Nassim Bourarach, Ga\"el Heck, Valentin Patilea}
}
\definecolor{blueInk}{HTML}{257DE0}
\definecolor{orangeInk}{HTML}{F47230}
\definecolor{aquaInk}{HTML}{00B894}
\definecolor{figureInk}{HTML}{191919}
\definecolor{guideInk}{HTML}{555555}

\begin{document}
\begin{center}
  \fontsize{16}{19}\selectfont\bfseries
  Minimax Rates for Wasserstein Barycenters and\\[2pt]
  Quantile Covariance Kernels: Three Sampling Regimes
\end{center}
\vspace{4pt}
\begin{center}
  \normalsize
  Nassim Bourarach\textsuperscript{1,2},\quad Ga\"el Heck\textsuperscript{3},\quad Valentin Patilea\textsuperscript{1}\\[6pt]
  \footnotesize
  \textsuperscript{1}\,Univ Rennes, Ensai, CNRS, CREST (Center for Research in Economics and Statistics)\\
  - UMR 9194, F-35000 Rennes, France\\
  \textsuperscript{2}\,CEREMADE, CNRS, Universit\'e Paris-Dauphine, Universit\'e PSL, 75016 Paris, France\\
  \textsuperscript{3}\,SATIE Laboratory UMR 8029, Universit\'e Paris-Saclay, Gif-sur-Yvette, 91190, France\\[3pt]
  \texttt{nassim.bourarach@ensai.fr}, \texttt{gael.heck@universite-paris-saclay.fr}, \texttt{valentin.patilea@ensai.fr}
\end{center}

\begin{abstract}
We study how accurately the mean and covariance of random quantile functions can be estimated from a fixed number of observations per individual.
In our two-level sampling model for distributional data, $n$ individual distributions on a common compact real interval are sampled independently from the same population.
We observe $m$ independent draws from each.
The mean quantile function determines the quadratic Wasserstein barycenter.
We derive finite-sample minimax rates for estimating the barycenter in expected $W_2$ distance and the full quantile covariance kernel in expected Hilbert--Schmidt norm.
For all $n\geq 2$ and $m\geq 1$, the minimax risk for each target is of order $n^{-1/2}+m^{-1/2}+\{m\log(2n)\}^{-1/4}$ over arbitrary distributions, including those with atoms.
For distributions whose densities are uniformly bounded away from zero and uniformly bounded in $C^\alpha$, with $\alpha>0$ fixed, the rate is $n^{-1/2}+m^{-(1+\alpha)}+\{m\log(2n)\}^{-(1+\alpha)/2}$.
These rates quantify the respective gains from recruiting more individuals and collecting more observations per individual.
For fixed $m$, risk decreases with $n$ at the parametric rate in the dense regime but only logarithmically in the intermediate regime.
In the sparse regime, nonidentifiability prevents recruiting more individuals from improving the rate, yet the choice of estimator still matters: the sample mean and covariance of empirical quantile functions are suboptimal on both classes.
To attain the minimax rates, we use order statistics to estimate Legendre projections of quantile functions without bias.
For covariance estimation, we use sample splitting to remove shared sampling noise.
Moment matching yields the lower bounds in the sparse and intermediate regimes.
\end{abstract}

\section{Introduction}
\label{sec:introduction}

In distributional data analysis, each individual is represented by an unobserved probability distribution, accessed only through a finite sample of repeated measurements. Given $m$ draws from each of $n$ individuals, how accurately can we recover the population average distribution and the way quantile levels vary together across individuals?

We formalize this question under \emph{two-level sampling}. The $n$ individual distributions are independent draws from a population $Q$. Conditional on these distributions, all observations are independent, with each individual contributing a block of $m$ draws from their own distribution. Our results extend by affine rescaling to any compact interval of positive length, so we work on $I=[0,1]$. Writing $q_\mu$ for the quantile function of $\mu\sim Q$, our targets are
\[
  q_{\bar\mu}(u)=\mathbb E_Q[q_\mu(u)],\qquad
  C_Q(u,v)=\operatorname{Cov}_Q\!\big(q_\mu(u),q_\mu(v)\big),\qquad 0<u,v<1.
\]
Averaging quantiles at each level gives the quantile function of the quadratic Wasserstein barycenter $\bar\mu$ \citep{BGKL2018}. This averaging step is used, for example, to define a reference distribution in flow cytometry \citep{VanGassen2020} and a common scale for aggregating ratings \citep{Raban2026}. The kernel $C_Q$ describes how deviations from this average at any two levels vary together across individuals. The leading eigenfunctions of the associated covariance operator give the main modes of variation in functional principal component analysis of quantile curves \citep{GBC2026}, as used for instance to analyze local soil erosion distributions \citep{Qiu2026}.

A natural strategy is to reconstruct each quantile function from its block and take the sample mean or covariance of the reconstructed curves. For the barycenter, \citet[Remark~3.7]{BGKL2018} left open how to obtain a minimax lower bound that captures the dependence on $m$ under sparse sampling. \citet{PSWG2026} showed that without further structural assumptions, the barycenter is generally nonidentifiable when block sizes are bounded; to restore identifiability, they impose a parametric model on the population distribution of $\mu([0,x])$ at each $x$.

For covariance estimation, \citet[supplement, Theorem~3]{PM2019b} reconstruct each individual quantile function via density estimation and take the sample covariance of the resulting curves, while \citet{GBC2026} study a broader class of embeddings that includes centered quantiles in one dimension. As in the barycenter literature, these works establish upper bounds on the estimation error involving both $n$ and $m$. However, none of them addresses minimax optimality with respect to $m$, leaving open a common question for both targets: \emph{how much of the dependence on $m$ is unavoidable, and how much is due to the reconstruction procedure?}

In this work, we answer this question by determining the \textbf{finite-sample minimax rates} in $n$ and $m$ for both targets. We use the expected $W_2$ Wasserstein distance for the barycenter and the expected $L^2(I^2)$ error for the full kernel, or equivalently the expected Hilbert--Schmidt error for its operator. We consider two population classes (defined in Section~\ref{sec:cadre}). The unrestricted class allows arbitrary distributions, including atoms. The regular class requires individual densities uniformly bounded away from zero with uniformly bounded H\"older smoothness of order $\alpha$ (bounded $C^\alpha$ norm, for fixed $\alpha>0$). For all $n\ge 2$ and $m\ge 1$, the minimax risk for either target is of order
\[
\begin{array}{@{}ll@{}}
  \text{Unrestricted distributions:} & n^{-1/2}+m^{-1/2}+\{m\log(2n)\}^{-1/4},\\[5pt]
  \text{Regular densities:} & n^{-1/2}+m^{-(1+\alpha)}+\{m\log(2n)\}^{-(1+\alpha)/2}.
\end{array}
\]
The upper and lower bounds match up to constants independent of $n$ and $m$, including the logarithmic factor in the last term.

The $n^{-1/2}$ term already appears in the minimax lower bounds of \citet{BGKL2018} for the barycenter and \citet{GBC2026} for covariance embeddings. These bounds are sharp whenever $m$ is sufficiently large for the error due to $m$ to be negligible, but they do not capture the dependence on $m$.

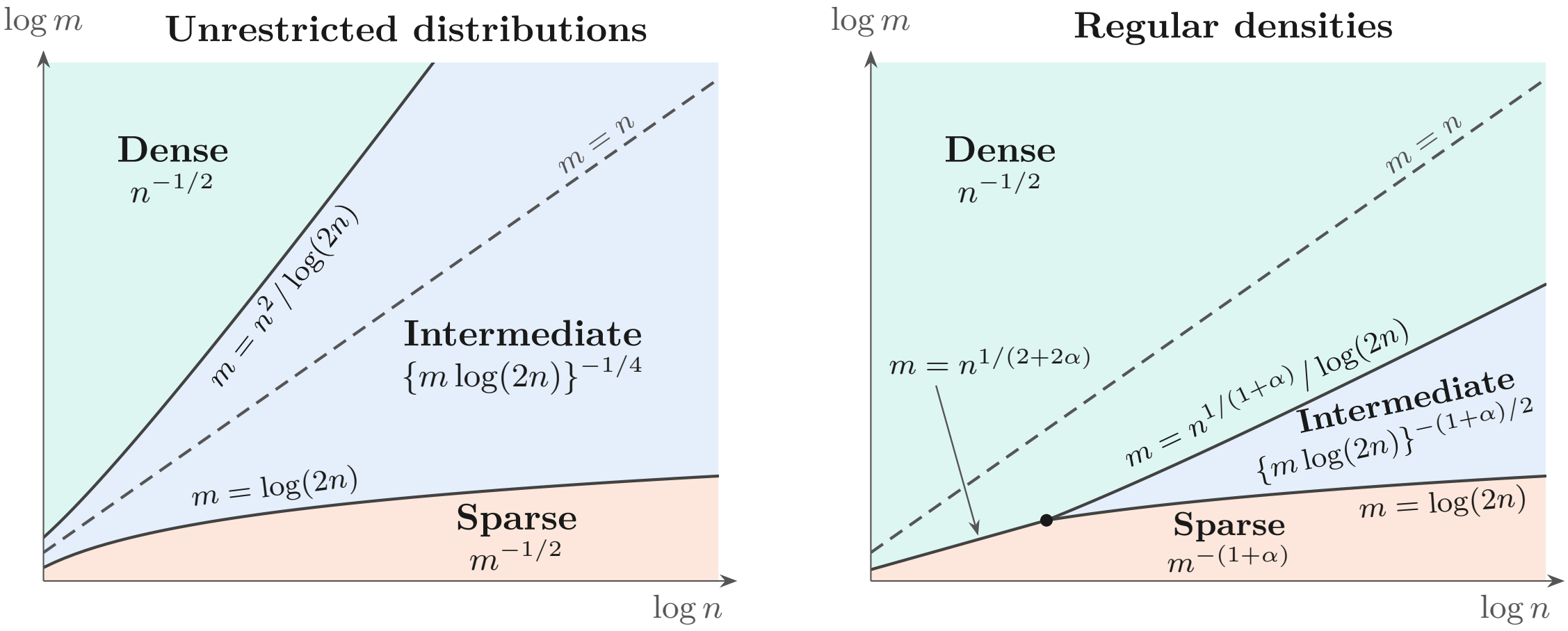
\begin{figure}[t]
\centering
\begin{tikzpicture}[>=Stealth, font=\small, text=figureInk,
    declare function={absc(\x)=ln(2)+1.8*\x; diagm(\x)=0.39*absc(\x); lo(\x)=0.39*ln(absc(\x)+ln(2)); hi(\x)=2*diagm(\x)-lo(\x); reg(\x)=0.8*diagm(\x)-lo(\x);},
    boundary/.style={draw=figureInk!82,line width=0.8pt,line cap=round},
    tag/.style={font=\scriptsize,inner sep=1pt},
    zone/.style={align=center,inner sep=1pt,font=\small\bfseries}]
  \def\W{6.42}\def\H{4.93}\def\T{1.67062}
  \foreach \side/\shift/\titletext in {0/0/Unrestricted distributions,1/7.87/Regular densities}{
    \begin{scope}[xshift=\shift cm]
      \begin{scope}
        \clip (0,0) rectangle (\W,\H);
        \fill[aquaInk!13] (0,0) rectangle (\W,\H);
        \ifnum\side=0
          \fill[blueInk!12] (0,0) -- plot[domain=0:4,samples=60] (\x,{hi(\x)}) -- (\W,\H+1) -- (\W,0) -- cycle;
          \fill[orangeInk!17] (0,0) -- plot[domain=0:\W,samples=65] (\x,{lo(\x)}) -- (\W,0) -- cycle;
          \draw[boundary] plot[domain=0:4,samples=60] (\x,{hi(\x)});
          \draw[boundary] plot[domain=0:\W,samples=65] (\x,{lo(\x)});
        \else
          \fill[blueInk!12] plot[domain=\T:\W,samples=60] (\x,{reg(\x)}) -- (\W,0) -- (\T,0) -- cycle;
          \fill[orangeInk!17] (0,0) -- (0,{0.4*diagm(0)}) -- plot[domain=\T:\W,samples=55] (\x,{lo(\x)}) -- (\W,0) -- cycle;
          \draw[boundary] (0,{0.4*diagm(0)}) -- (\T,{lo(\T)}) -- plot[domain=\T:\W,samples=55] (\x,{lo(\x)});
          \draw[boundary] plot[domain=\T:\W,samples=55] (\x,{reg(\x)});
          \fill[figureInk] (\T,{lo(\T)}) circle (1.7pt);
        \fi
        \draw[guideInk,dash pattern=on 4pt off 2.4pt,line width=0.8pt] (0,{diagm(0)}) -- (\W,{diagm(\W)});
      \end{scope}
      \draw[->,thin,guideInk] (0,0) -- (\W+0.18,0) node[below left,font=\footnotesize] {$\log n$};
      \draw[->,thin,guideInk] (0,0) -- (0,\H+0.12) node[above,font=\footnotesize] {$\log m$};
      \node[font=\small\bfseries] at (3.45,\H+0.33) {\titletext};
      \node[tag,rotate=35.1,anchor=south,text=guideInk] at (5.32,4.07) {$m=n$};
      \node[zone] at (1.23,3.92) {Dense\\[-1pt]\footnotesize $n^{-1/2}$};
      \ifnum\side=0
        \node[zone] at (4.56,2.13) {Intermediate\\[-1pt]\footnotesize $\{m\log(2n)\}^{-1/4}$};
        \node[zone] at (4.50,0.42) {Sparse\\[-1pt]\footnotesize $m^{-1/2}$};
        \node[tag,rotate=52,anchor=north] at (2.12,2.84) {$m=n^2/\log(2n)$};
        \node[tag,rotate=7,anchor=south] at (2.23,0.70) {$m=\log(2n)$};
      \else
        \node[zone,font=\footnotesize\bfseries,rotate=12] at (4.96,1.49) {\hspace{0.35cm}Intermediate\\[-1pt]\scriptsize $\{m\log(2n)\}^{-(1+\alpha)/2}$};
        \node[zone,font=\footnotesize\bfseries] at (3.41,0.37) {Sparse\\[-1pt]\scriptsize $m^{-(1+\alpha)}$};
        \draw[guideInk,line width=0.45pt,-{Stealth[length=4.2pt,width=3.1pt]},shorten >=1pt] (0.62,1.86) -- (1.03,{0.4*diagm(1.03)});
        \node[tag,anchor=west] at (0.13,2.10) {$m=n^{1/(2+2\alpha)}$};
        \node[tag,rotate=25.3,anchor=south] at (3.85,1.61) {$m=n^{1/(1+\alpha)}/\log(2n)$};
        \node[tag,rotate=4,anchor=north east] at (6.28,0.97) {$m=\log(2n)$};
      \fi
    \end{scope}
  }
\end{tikzpicture}
\caption{Dominant risk terms for $n$ individuals and $m$ draws each. The dashed line marks $m=n$. For regular densities ($\alpha=1/4$ here), the intermediate regime opens when $n^{1/(2+2\alpha)}>\log(2n)$. Left of the dot, increasing $m$ takes us directly from sparse to dense sampling.}
\label{fig:phase-diagrams}
\end{figure}

\emph{What do we gain by recruiting more individuals at fixed $m$?} For the unrestricted class, follow a horizontal line from left to right in the first panel of Figure~\ref{fig:phase-diagrams}.
\begin{itemize}
\setlength{\itemsep}{3pt}\setlength{\parskip}{0pt}
\item \textbf{Dense regime} ($m\ge n^2/\log(2n)$). The error decreases as $n^{-1/2}$, just as if we observed the individual distributions themselves.
\item \textbf{Intermediate regime} ($\log(2n)\le m\le n^2/\log(2n)$). Populations with different targets can be nearly indistinguishable from $n$ blocks, so more individuals improve precision only logarithmically.
\item \textbf{Sparse regime} ($m\le\log(2n)$). Populations with different targets can induce identical block distributions, so recruiting more individuals no longer changes the order of the risk.
\end{itemize}

The same design, $m=n$, gives intermediate sampling on the unrestricted class, with risk of order $\{n\log(2n)\}^{-1/4}$, but dense sampling on every regular class, with risk of order $n^{-1/2}$.

In the sparse regime, a change of estimator can achieve what recruiting more individuals cannot. The sample mean and covariance of the empirical quantile functions each have worst-case error at least of order $m^{-1/4}$ on the unrestricted class, against a minimax rate of $m^{-1/2}$. On the regular class, the lower bound for these procedures is of order $m^{-1}$, against $m^{-(1+\alpha)}$.

The intermediate regime poses a different puzzle. For smooth functional data observed on a common regular grid, two results on squared $L^2$ error combine a discretization term in $m$ alone with a sampling term in $n$ alone: a minimax rate in probability for the mean \citep{CaiYuan2011} and an upper bound in expectation for the covariance kernel \citep{BPRR2026}. \emph{Why does an intermediate regime emerge when, instead of observing individual quantile functions at $m$ fixed levels, we observe $m$ independent draws from each distribution?}

Stepping back, reconstructing each individual quantile function $q_\mu$ is not the most suitable objective for our population targets. Instead, we can target a suitable approximation of $q_\mu$ and exploit the link between quantile functions and order statistics: conditional on $\mu$, the expectation of each order statistic is an integral of $q_\mu$ against a beta density. Because these $m$ densities span the polynomials of degree less than $m$, linear combinations of the order statistics estimate the orthogonal projection of $q_\mu$ onto polynomials of degree at most $K$, for any $K<m$, without conditional bias. Unlike reconstruction bias, this unbiased estimation noise averages out across the $n$ individuals.

Once this polynomial projection is chosen as our intermediate target, we represent it in the Legendre basis because it diagonalizes the operator induced by the order statistics, making the cost of inversion explicit at each degree. The resulting coefficient estimates are rescaled unbiased sample L-moments \citep{Hosking1990}. For the barycenter, we average these estimates of the approximated quantile functions across individuals and project the resulting curve onto the set of quantile functions. For the covariance ($m\ge 4$), we split each block into two disjoint halves and form the cross-covariance between the two half-block estimates, so as to avoid introducing artificial covariance from shared sampling noise. We choose the dimension of the projection space to balance the approximation error against the estimation noise left after averaging over $n$ individuals; because inverting the smoothing of the beta densities amplifies variance rapidly at high dimensions, this balance limits the usable dimension and gives rise to the intermediate regime. This construction attains the minimax rates in all three regimes.

On the lower-bound side, the mechanism behind our minimax limits highlights the key role of the nonlinearity of the quantile embedding $\mu\mapsto q_\mu$. Consider a family of individual distributions that depends affinely on a latent parameter. The probability of any event involving a block of $m$ observations is then a polynomial of degree at most $m$ in that parameter, whereas the quantile function $q_\mu$ can depend on it nonlinearly. We construct two populations that match the first $m$ moments of the parameter and thus induce identical block distributions, yet have different barycenters. For the covariance, we apply the same argument conditionally, changing how two parts of the quantile curve vary together. By matching fewer moments on a shorter interval, the populations remain nearly indistinguishable from $n$ blocks. These constructions give the sparse and intermediate lower bounds for all estimators.

This contrast with linearity also clarifies the role of the distributional representation under two-level sampling. For a linear embedding such as a kernel mean embedding with a bounded kernel, two draws per individual already suffice to estimate both the population mean and covariance with expected error of order $n^{-1/2}$, without any sparse or intermediate barrier (see Remark~\ref{rem:kme-contrast}). Such linear summaries, however, no longer directly describe how quantiles vary together. Choosing between quantile and linear representations therefore involves a trade-off between quantile interpretability and the number of observations $m$ available per individual.

\paragraph{Organization of the paper.}
Section~\ref{sec:cadre} formalizes the two-level sampling model, the targets, and the population classes, and Section~\ref{sec:minimax-rates} states the minimax rates, details the three sampling regimes, and compares them with existing results. Turning to achievability, Section~\ref{sec:estimators} constructs the debiased Legendre projection estimators for both targets and establishes finite-sample upper bounds, while Section~\ref{sec:comparison} shows that reconstruction-based procedures are suboptimal in the sparse regime. To prove that these rates cannot be improved, Section~\ref{sec:lower-bounds} develops the moment-matching and sign-coupling lower bounds. Section~\ref{sec:discussion} concludes with a synthesis of the main findings and open directions, and complete proofs together with complementary results are deferred to Appendices~\ref{sec:proofs-upper}--\ref{sec:proofs-lower}.

\section{Statistical framework}
\label{sec:cadre}

\subsection{Notation}

As noted in Section~\ref{sec:introduction}, we work on $I=[0,1]$; by affine rescaling, modulo a change in the constants, all the results extend to any nondegenerate compact interval. We write $\|\cdot\|_2$ for the $L^2(I)$ norm of a curve or the $L^2(I^2)$ norm of a kernel. For $a,b\in L^2(I)$, we use the inner product $\langle a,b\rangle=\int_0^1 a(u)b(u)\,du$ and the tensor product $(a\otimes b)(u,v)=a(u)b(v)$, with $a^{\otimes 2}=a\otimes a$. Let $\mathcal P(I)$ be the set of Borel probability measures on $I$, endowed with the topology of weak convergence and the associated Borel $\sigma$-field. Since $I$ is compact, the quadratic Wasserstein distance $W_2$ between distributions on $I$ metrizes the weak topology \citep[Theorem~7.12]{Villani2003}. For $\mu\in\mathcal P(I)$, let $F_\mu(x)=\mu([0,x])$, $x\in I$, and let
\[
  q_\mu(u)=\inf\{x\in I : F_\mu(x)\ge u\},\qquad 0<u<1,
\]
be its quantile function. Recall that every nondecreasing, left-continuous function $q\colon(0,1)\to I$ is the quantile function of a unique $\mu\in\mathcal P(I)$, namely the distribution of $q(U)$ with $U\sim\mathcal U(0,1)$. The quadratic Wasserstein distance between two distributions $\mu$ and $\nu$ on $I$ satisfies $W_2(\mu,\nu)=\|q_\mu-q_\nu\|_2$ \citep[Theorem~2.18]{Villani2003}. Hence the quantile embedding $\mu\mapsto q_\mu$ is an isometry from $(\mathcal P(I),W_2)$ into $L^2(I)$, and in particular it is Borel measurable. When $\mu$ admits a density with respect to the Lebesgue measure, we denote it by $f_\mu$. To describe its smoothness, let $C^k(I)$ denote the space of functions $g\colon I\to\mathbb R$ with continuous derivatives up to order $k$, including at the boundary. For noninteger $\alpha=k+\beta$ with $k=\lfloor\alpha\rfloor$, let $C^\alpha(I)=\{g\in C^k(I):\|g\|_{C^\alpha}<\infty\}$, where
\[
  \|g\|_{C^k}=\sum_{j=0}^k\|g^{(j)}\|_\infty
  \quad\text{and}\quad
  \|g\|_{C^{k+\beta}}=\|g\|_{C^k}
    +\sup_{\substack{x,y\in I\\x\ne y}}\frac{|g^{(k)}(x)-g^{(k)}(y)|}{|x-y|^\beta}.
\]
For random curves $h_1,h_2\in L^2(I)$ with $\mathbb E\|h_1\|_2^2,\mathbb E\|h_2\|_2^2<\infty$, let $\mathrm{Cov}(h_1,h_2)=\mathbb E[(h_1-\mathbb E[h_1])\otimes(h_2-\mathbb E[h_2])]$ denote their cross-covariance and let $\mathrm{Cov}(h)=\mathrm{Cov}(h,h)$ if $h=h_1=h_2$. For conditional covariances, all expectations in this definition are conditional.

\subsection{Model, targets, and population classes}

Let $Q\in\mathcal P(\mathcal P(I))$ be a Borel probability measure on $\mathcal P(I)$, which we call the population distribution. We observe $m$ measurements on each of $n$ individuals, $m,n\ge 1$, according to the two-level sampling model
\begin{equation}
  \mu_1,\ldots,\mu_n\overset{\mathrm{i.i.d.}}{\sim}Q,
  \qquad
  X_{i1},\ldots,X_{im}\mid\mu_1,\ldots,\mu_n\overset{\mathrm{i.i.d.}}{\sim}\mu_i,
  \qquad i=1,\ldots,n,
  \label{eq:sampling-model}
\end{equation}
where, conditional on $\mu_1,\ldots,\mu_n$, the blocks (samples) $\mathbf X_i=(X_{i1},\ldots,X_{im})$ are independent. The latent distributions $\mu_i$ are not observed; we write $q_i=q_{\mu_i}$ for their quantile functions. We write $\mathbb P_Q$ and $\mathbb E_Q$ (or $\mathbb P_{Q,n,m}$ and $\mathbb E_{Q,n,m}$ when the dependence on $n$ and $m$ matters) for probability and expectation under \eqref{eq:sampling-model}.

We now formalize the two population characteristics introduced in Section~\ref{sec:introduction}: a mean and a covariance. The mean is the Wasserstein barycenter, which minimizes the expected squared Wasserstein distance to the individual distributions. To define a covariance, we need a way to express each individual's deviation from this mean. Since $W_2$ does not derive from a linear structure on $\mathcal P(I)$, these deviations cannot be formed by subtracting distributions while respecting the Wasserstein geometry. We use instead the quantile embedding $\mu\mapsto q_\mu$, which maps $(\mathcal P(I),W_2)$ isometrically into $L^2(I)$. In this representation, a centered curve records how far an individual's quantile lies above or below the population mean quantile at each level, and the covariance describes how these deviations at two levels vary together across individuals.

For $\mu\sim Q$, the random curve $q_\mu$ satisfies $0\le q_\mu\le 1$, so its Bochner mean and covariance kernel,
\[
  q_{\bar\mu}=\mathbb E_Q[q_\mu]
  \qquad\text{and}\qquad
  C_Q=\mathrm{Cov}(q_\mu),
\]
are well defined; the notation $q_{\bar\mu}$ is justified below. Since $(\mu,u)\mapsto q_\mu(u)$ is bounded and jointly measurable, Fubini's theorem shows that, for $u,v\in(0,1)$, they admit the pointwise representatives
\begin{equation}
  \begin{aligned}
    q_{\bar\mu}(u)&=\mathbb E_Q[q_\mu(u)],\\
    C_Q(u,v)&=\mathbb E_Q\big[(q_\mu(u)-q_{\bar\mu}(u))(q_\mu(v)-q_{\bar\mu}(v))\big].
  \end{aligned}
  \label{eq:covariance-cible}
\end{equation}

The representative of the mean curve in \eqref{eq:covariance-cible} is nondecreasing, $I$-valued and, by bounded convergence, left-continuous, so it is the quantile function of a unique measure in $\mathcal P(I)$. This measure is the Wasserstein barycenter of $Q$. Indeed, for every $\nu\in\mathcal P(I)$,
\[
  \mathbb E_Q\big[W_2^2(\mu,\nu)\big]
  =\mathbb E_Q\|q_\mu-q_\nu\|_2^2
  =\mathbb E_Q\|q_\mu-\mathbb E_Q[q_\mu]\|_2^2
        +\|q_\nu-\mathbb E_Q[q_\mu]\|_2^2.
\]
Only the last term depends on $\nu$, and it vanishes if and only if $q_\nu=\mathbb E_Q[q_\mu]$, which, by injectivity of the quantile embedding, holds for exactly one $\nu$, denoted $\bar\mu$. Thus the expectation of the random quantile function is the quantile function of the unique Wasserstein barycenter \citep[see, e.g.,][]{BGKL2018}, which justifies the notation $q_{\bar\mu}$ in \eqref{eq:covariance-cible}.

In practice, the barycenter provides a natural reference distribution when individual distributions differ. In flow cytometry, this reference can be constructed for each marker and cell population by averaging quantiles across control samples \citep{VanGassen2020}. Similarly, \citet{Raban2026} uses the Wasserstein barycenter of individual rating distributions to define a common rating scale.

The covariance kernel, in turn, can reveal how individual distributions vary around their barycenter. For example, in a study of soil erosion, \citet{Qiu2026} identify shifts in location and changes in dispersion as the two main modes of variation of log-erosion quantile curves.

For a class $\mathcal Q$ of population distributions, our goal is to control the minimax risks
\begin{equation}
  \begin{aligned}
    R^{\mathrm{bar}}_{n,m}(\mathcal Q)
      &=\inf_{\widehat q}\;\sup_{Q\in\mathcal Q}\mathbb E_Q\big[\|\widehat q-q_{\bar\mu}\|_2\big],\\
    R^{\mathrm{cov}}_{n,m}(\mathcal Q)
      &=\inf_{\widehat C}\;\sup_{Q\in\mathcal Q}\mathbb E_Q\big[\|\widehat C-C_Q\|_2\big].
  \end{aligned}
  \label{eq:risque-minimax}
\end{equation}
The infima range over measurable estimators based on the observed blocks, with values in $L^2(I)$ and $L^2(I^2)$, respectively. Next, we consider two classes of population distributions $Q$.
\begin{itemize}
\item The unrestricted class $\mathcal Q_{\mathrm{lib}}$ consists of all population distributions on $\mathcal P(I)$, i.e.,
\[
  \mathcal Q_{\mathrm{lib}} = \mathcal P(\mathcal P(I)).
\]
Imposing so little structure on individual distributions can allow researchers to model situations in which atoms arise naturally. In a finite point cloud, for instance, each distinct distance from a given anchor contributes an atom to its local distance distribution \citep{MemoliNeedham2022}. Our two-level sampling model arises by drawing $n$ anchors and $m$ additional points per anchor, all independently and uniformly with replacement, and recording the corresponding distances.
\item For $\alpha>0$, $0<a_*<1$, and $M_f>1$, let
\[
  K_\alpha(a_*,M_f)=\{\mu\in\mathcal P(I): d\mu=f_\mu\,dx,\ f_\mu\in C^\alpha(I),\ f_\mu\ge a_*,\ \|f_\mu\|_{C^\alpha}\le M_f\},
\]
which is a Borel set in $\mathcal P(I)$, and consider the class with regular densities
\begin{equation}
  \mathcal D_\alpha(a_*,M_f)=\{Q\in\mathcal Q_{\mathrm{lib}}: Q(K_\alpha(a_*,M_f))=1\}.
  \label{eq:classe-densites}
\end{equation}
Under \eqref{eq:classe-densites}, for $Q$-almost every $\mu$, the quantile $q_\mu$ extends to an $a_*^{-1}$-Lipschitz function on $I$ whose $C^{1+\alpha}$ norm is bounded in terms of $\alpha$, $a_*$, and $M_f$ (see Lemma~\ref{lem:quantile-regularity}).
\end{itemize}

The next section gives the minimax rates for these two classes as functions of $n$ and $m$.

\section{Minimax rates and sampling regimes}
\label{sec:minimax-rates}

This section states the finite-sample minimax rates for both targets on the two classes defined in Section~\ref{sec:cadre} and describes the resulting sampling regimes. As a benchmark, suppose that the individual distributions $\mu_i$ are observed directly. Then $q_1,\ldots,q_n$ form an i.i.d.\ sample of curves in $L^2(I)$, so the sample mean has expected $L^2$ error at most $(4n)^{-1/2}$, and Lemma~\ref{lem:emp-cov-bounded} gives a bound of the same order for the empirically centered covariance. This parametric rate cannot be improved, even over $\mathcal D_\alpha(a_*,M_f)$, and observing $m$ draws per individual instead of $\mu_i$ can only increase the minimax risks. The following theorem quantifies this loss and determines when the minimax rate is slower than $n^{-1/2}$. Below, $a_{n,m}\asymp b_{n,m}$ means that $0<c\,b_{n,m}\le a_{n,m}\le C\,b_{n,m}$, with constants $0<c\le C<\infty$ independent of $n$ and $m$.

\begin{theorem}[Minimax rates for the barycenter and covariance]
\label{thm:minimax-rates}
Fix $\alpha>0$, $0<a_*<1$, and $M_f>1$ for the regular class $\mathcal D_\alpha(a_*,M_f)$. Under the sampling model \eqref{eq:sampling-model}, for all $n\ge 2$ and $m\ge 1$, the minimax estimation risks satisfy
\begin{gather}
 R^{\mathrm{bar}}_{n,m}(\mathcal Q_{\mathrm{lib}})
 \asymp n^{-1/2}+m^{-1/2}+\{m\log(2n)\}^{-1/4}
 \asymp R^{\mathrm{cov}}_{n,m}(\mathcal Q_{\mathrm{lib}}),
 \label{eq:rate-unrestricted}\\
 R^{\mathrm{bar}}_{n,m}(\mathcal D_\alpha(a_*,M_f))
 \asymp n^{-1/2}+m^{-(1+\alpha)}+\{m\log(2n)\}^{-(1+\alpha)/2}
 \asymp R^{\mathrm{cov}}_{n,m}(\mathcal D_\alpha(a_*,M_f)).
 \label{eq:rate-regular}
\end{gather}
The constants are universal in \eqref{eq:rate-unrestricted} and depend at most on $\alpha,a_*,M_f$ in \eqref{eq:rate-regular}.
\end{theorem}

The three terms in each bound correspond to different limits on precision.
\begin{itemize}
\item \emph{Parametric dense regime ($n^{-1/2}$).} It corresponds to the full observation of the $q_i$.
\item \emph{Nonidentifiability at fixed $m$ ($m^{-1/2}$ and $m^{-(1+\alpha)}$).} In each class, populations with different barycenters or different covariance kernels can induce exactly the same distribution for a block of $m$ measurements. Sampling more individuals cannot resolve this ambiguity (Section~\ref{sec:lower-bounds}).
\item \emph{Nearly indistinguishable populations ($\{m\log(2n)\}^{-1/4}$ and $\{m\log(2n)\}^{-(1+\alpha)/2}$).} Even when two populations induce different block distributions, the difference can be too small to detect from $n$ individuals. Section~\ref{sec:lower-bounds} constructs pairs of populations that induce two distributions of a latent individual parameter sharing their first $N-1$ moments, so that distinguishing them requires a number of individuals exponential in $N$.
\end{itemize}

Table~\ref{tab:sampling-regimes} and Figure~\ref{fig:phase-diagrams} summarize which of the three terms dominates the right-hand sides of \eqref{eq:rate-unrestricted} and \eqref{eq:rate-regular} as $(n,m)$ varies. Since the risks are equivalent to these rates only up to constant factors, the boundaries between regimes should be read as orders of magnitude. On $\mathcal D_\alpha(a_*,M_f)$, the intermediate range is a nondegenerate interval if and only if $n^{1/(2+2\alpha)}>\log(2n)$; otherwise, the dominant term transitions directly from $m^{-(1+\alpha)}$ to $n^{-1/2}$ at $m=n^{1/(2+2\alpha)}$. In particular, the balanced design $m=n$ (dashed line in Figure~\ref{fig:phase-diagrams}) lies in the intermediate regime on $\mathcal Q_{\mathrm{lib}}$ and in the dense regime on every $\mathcal D_\alpha(a_*,M_f)$.

\begin{table}[t]
\centering
\caption{Dominant terms in the minimax bounds of Theorem~\ref{thm:minimax-rates}. Boundaries are determined up to constant factors. For regular densities, the intermediate range can be empty.}
\label{tab:sampling-regimes}
\smallskip
\small
\renewcommand{\arraystretch}{1.28}
\begin{tabular}{@{}l l l l@{}}
\toprule
Class & Regime & Range of the block size $m$ & Order of either risk\\
\midrule
 & Sparse       & $m\le\log(2n)$                                  & $m^{-1/2}$\\
\smash{\begin{tabular}[c]{@{}l@{}}\emph{Unrestricted}\\ $\mathcal Q_{\mathrm{lib}}$\end{tabular}}
 & Intermediate & $\log(2n)\le m\le n^2/\log(2n)$                 & $\{m\log(2n)\}^{-1/4}$\\
 & Dense        & $m\ge n^2/\log(2n)$                             & $n^{-1/2}$\\
\midrule
 & Sparse       & $m\le\min\!\left\{\log(2n),\,n^{1/(2+2\alpha)}\right\}$ & $m^{-(1+\alpha)}$\\
\smash{\begin{tabular}[c]{@{}l@{}}\emph{Regular densities}\\ $\mathcal D_\alpha(a_*,M_f)$\end{tabular}}
 & Intermediate & $\log(2n)\le m\le n^{1/(1+\alpha)}/\log(2n)$    & $\{m\log(2n)\}^{-(1+\alpha)/2}$\\
 & Dense        & $m\ge\max\!\left\{n^{1/(2+2\alpha)},\,n^{1/(1+\alpha)}/\log(2n)\right\}$ & $n^{-1/2}$\\
\bottomrule
\end{tabular}
\end{table}

\paragraph{Wasserstein barycenter.}
To our knowledge, the phase transitions of the minimax risks in \eqref{eq:risque-minimax} as $m$ varies with $n$ had not previously been characterized. Under absolutely continuous individual distributions and mild integrability conditions, \citet{BGKL2018} establish that $n$ alone determines the minimax rate when $m$ is sufficiently large, while leaving open how the minimax risk depends on $m$ outside this regime. For the non-smoothed empirical barycenter, their general upper bounds yield $O(n^{-1/2})$ expected $L^2(I)$ error for $m\ge n$; in the special case where the population barycenter is uniform on $I$, this empirical threshold drops to $m\ge\sqrt n$ (Remark~3.1).

Theorem~\ref{thm:minimax-rates} resolves this open minimax question on the two compactly supported classes considered here, with matching finite-sample bounds that pinpoint the transitions between sparse, intermediate, and dense sampling. Over $\mathcal D_\alpha(a_*,M_f)$, the estimator of Section~\ref{sec:estimators} attains $O(n^{-1/2})$ expected error uniformly as soon as $m\ge\max\{n^{1/(2+2\alpha)},\allowbreak\,n^{1/(1+\alpha)}/\log(2n)\}$ (Table~\ref{tab:sampling-regimes}), without assuming that the population barycenter is uniform. For large $n$, this threshold is $\sqrt n/\log(2n)$ when $\alpha=1$ (weaker than $m\ge\sqrt n$ in Remark~3.1 of Bigot et al.\ for the empirical barycenter when the barycenter is uniform) and polynomially smaller than $\sqrt n$ when $\alpha>1$. Moreover, in the sparse regime, the non-smoothed empirical barycenter of Bigot et al.\ fails to achieve the minimax rate on either class: its worst-case risk is at least of order $m^{-1}$ against $m^{-(1+\alpha)}$ on $\mathcal D_\alpha(a_*,M_f)$ for every $\alpha>0$ (Section~\ref{sec:comparison}), and at least of order $m^{-1/4}$ against $m^{-1/2}$ on $\mathcal Q_{\mathrm{lib}}$ (Appendix~\ref{sec:proofs-comparison}).

\paragraph{Quantile covariance.}
For compactly supported one-dimensional densities, specializing the multi-density framework of \citet{PM2019b} to a single density per individual ($p=1$) recovers $C_Q$ as their quantile covariance surface; they reconstruct each $q_{\mu_i}$ from a boundary-corrected kernel density estimate and take the sample covariance of the reconstructed curves. More generally, for any density estimator supported on the individual compact intervals with uniform expected $W_2$ error $O(b_m)$, they obtain an asymptotic $O_{\mathbb P}(n^{-1}+b_m^2)$ bound on the integrated squared error of this covariance surface as $n,m\to\infty$, that is, $O_{\mathbb P}(n^{-1/2}+b_m)$ on our scale.

For random distributions on $\mathbb R^d$ under fourth-moment conditions, \citet[Theorems~3.3--3.4]{GBC2026} derive a non-asymptotic bound on the expected Hilbert--Schmidt error (our $L^2(I^2)$ kernel norm) of order $n^{-1/2}$ plus an embedding reconstruction error (for instance, from reconstructing each $q_{\mu_i}$), together with an $n^{-1/2}$ minimax lower bound that matches in the dense regime. After centering, their linearized optimal transport embedding with the uniform distribution on $I$ as reference yields the covariance kernel $C_Q$ studied here. Their bounds give the parametric rate under sufficiently dense sampling, when the reconstruction error is $O(n^{-1/2})$. Theorem~\ref{thm:minimax-rates} gives the sharp dependence on $m$ in the sparse and intermediate regimes for both classes, completing the minimax analysis of the within-individual sampling error that had been left open. Section~\ref{sec:comparison} and Appendix~\ref{sec:proofs-comparison} show that, in the sparse regime, both the sample covariance of empirical quantiles (corresponding to the empirical linearized optimal transport approach of Gachon et al.) and the boundary-corrected kernel-based covariance estimator of Petersen and M\"uller fail to achieve the minimax rate on $\mathcal D_\alpha(a_*,M_f)$ for every $\alpha>0$: each has worst-case risk at least of order $m^{-1}$, whereas the minimax rate is $m^{-(1+\alpha)}$; on $\mathcal Q_{\mathrm{lib}}$, the empirical procedure has worst-case risk at least of order $m^{-1/4}$ against the minimax rate $m^{-1/2}$ (Appendix~\ref{sec:proofs-comparison}).

\paragraph{Functional data on a common grid.}
As noted in Section~\ref{sec:introduction}, for curves of smoothness $r$ observed on a common regular grid of $m$ points, the squared $L^2$ bounds of \citet{CaiYuan2011} for the mean (in probability) and \citet[Appendix~A.4]{BPRR2026} for the covariance kernel (in expectation) both take the form $n^{-1}+m^{-2r}$, giving in $L^2$ norm a direct transition between a discretization term $m^{-r}$ and $n^{-1/2}$. Our nonidentifiability terms match this discretization term: $m^{-(1+\alpha)}$ corresponds to $r=1+\alpha$, the smoothness of the quantile functions in $\mathcal D_\alpha(a_*,M_f)$, and $m^{-1/2}$ to bounded monotone functions. Two-level sampling of distributions, however, also opens an intermediate regime, because the information on high-degree components of the quantile functions decays rapidly with the degree; Section~\ref{sec:estimators} develops this structure.

\medskip
The next section constructs the estimators that achieve the rates in Theorem~\ref{thm:minimax-rates} and derives finite-sample upper bounds on their risk.

\section{Debiased projection estimators and upper bounds}
\label{sec:estimators}

A natural strategy for estimating $q_{\bar\mu}$ and $C_Q$ is a two-step plug-in approach: first reconstruct each latent quantile function $q_i$ from its $m$ observations, and then compute the empirical mean or covariance of the reconstructed curves \citep[see, e.g.,][]{BGKL2018,PM2019b,GBC2026}. However, our ultimate targets are the population quantities $q_{\bar\mu}$ and $C_Q$, rather than the individual curves $q_i$ themselves. Instead of striving to estimate each $q_i$ as accurately as possible, we target only a well-chosen approximation $\tilde q_i$ of $q_i$, and exploit this flexibility to derive a construction directly tailored to the barycenter and covariance.

\subsection{Bias decompositions for both targets}

Consider an intermediate functional target $\tilde q_i\in L^2(I)$ determined solely by $\mu_i$, together with an estimator $\widehat q_i\in L^2(I)$ built from the $i$-th block $\mathbf X_i$. The same measurable rules define these curves for every individual, and we assume that both have finite second moments in $L^2(I)$. For $n\ge 2$, natural sample-level estimators of $q_{\bar\mu}$ and $C_Q$ are the empirical mean $\widehat q = n^{-1}\sum_{i=1}^n \widehat q_i$ and the empirical covariance $\widehat C = (n-1)^{-1}\sum_{i=1}^n (\widehat q_i-\widehat q)^{\otimes 2}$. Since the pairs $(\tilde q_i,\widehat q_i)$ are i.i.d., $\mathbb E_Q[\widehat C]=\mathrm{Cov}(\widehat q_i)$. Conditioning on $\mu_i$ and adding and subtracting $\tilde q_i$ (or its covariance) separates the bias of each estimator into explicit components:
\begin{align}
  \mathbb E_Q[\widehat q] - q_{\bar\mu}
  &= \underbrace{\mathbb E_Q[\tilde q_i] - q_{\bar\mu}}_{\text{(I}_q\text{) approximation bias}}
   + \underbrace{\mathbb E_Q\big[\mathbb E[\widehat q_i\mid\mu_i] - \tilde q_i\big]}_{\text{(II}_q\text{) conditional estimation bias}},
  \label{eq:bias-mean}\\[6pt]
  \begin{split}
  \mathbb E_Q[\widehat C] - C_Q
  &= \underbrace{\mathrm{Cov}(\tilde q_i) - C_Q}_{\text{(I}_C\text{) approximation bias}}
   + \underbrace{\mathrm{Cov}\big(\mathbb E[\widehat q_i\mid\mu_i]\big) - \mathrm{Cov}(\tilde q_i)}_{\text{(II}_C\text{) conditional estimation bias}}\\
  &\quad + \underbrace{\mathbb E_Q\big[\mathrm{Cov}(\widehat q_i\mid\mu_i)\big]}_{\text{(III}_C\text{) within-individual sampling covariance}}.
  \end{split}
  \label{eq:bias-cov}
\end{align}
Equations \eqref{eq:bias-mean}--\eqref{eq:bias-cov} organize the entire construction:
\begin{itemize}
  \item \emph{Shared building block (cancelling $(\mathrm{II}_q)$ and $(\mathrm{II}_C)$).} Both conditional estimation biases vanish as soon as $\mathbb E[\widehat q_i\mid\mu_i]=\tilde q_i$. We achieve this by taking $\tilde q_i$ to be an orthogonal projection onto a finite-dimensional subspace whose coefficients admit conditionally unbiased order-statistic estimators.
  \item \emph{Within-individual sampling covariance (term $(\mathrm{III}_C)$).} This term arises in \eqref{eq:bias-cov} because both factors of the covariance are estimated from the same block. To eliminate it, we split each block into two disjoint halves and form the cross-covariance of their estimates.
\end{itemize}
Concretely, we take the intermediate target to be an orthogonal projection
\[
  \tilde q_i = \sum_{j=0}^K \langle q_i,\psi_j\rangle\,\psi_j
\]
onto the span of a fixed orthonormal family $\{\psi_j\}_{j=0}^K$ to be chosen. Cancelling $(\mathrm{II}_q)$ and $(\mathrm{II}_C)$ therefore reduces to determining which directions $\psi_j$ allow the coordinates $\langle q_i,\psi_j\rangle$ to be estimated unbiasedly by linear combinations of the order statistics, and choosing the orthonormal family $\{\psi_j\}_{j=0}^K$ so that the corresponding weights are explicit.

\subsection{Accessible linear functionals and Bernstein--Durrmeyer inversion}

Consider a generic sample $\mathbf Z=(Z_1,\ldots,Z_M)$ of $M\ge 1$ i.i.d.\ observations drawn from a distribution $\mu\in\mathcal P(I)$, with order statistics $Z_{(1)}\le\cdots\le Z_{(M)}$. Conditionally on $\mu$, the quantile representation $Z_{(l)}\overset{d}{=}q_\mu(U_{(l)})$ holds, where $U_{(l)}$ is the $l$-th order statistic of $M$ i.i.d.\ $\mathrm{Uniform}(0,1)$ variables. Its $\mathrm{Beta}(l,M-l+1)$ density is $\beta_{l,M}(u)=M\binom{M-1}{l-1}u^{l-1}(1-u)^{M-l}$, with $\beta_{1,1}=1$. This gives
\begin{equation}
  \mathbb E\big[Z_{(l)}\mid\mu\big]
  = \int_0^1 q_\mu(u)\,\beta_{l,M}(u)\,du
  = \langle q_\mu,\beta_{l,M}\rangle,
  \qquad 1\le l\le M.
  \label{eq:order-stat-mean}
\end{equation}
By \eqref{eq:order-stat-mean} and linearity, any linear combination $\sum_{l=1}^M w_{jl}Z_{(l)}$ has conditional expectation $\langle q_\mu,\sum_{l=1}^M w_{jl}\beta_{l,M}\rangle$, which depends on $q_\mu$ only through its projection onto $V_{M-1}=\mathrm{span}\{\beta_{1,M},\allowbreak\ldots,\allowbreak\beta_{M,M}\}$. Since $\{\beta_{l,M}/M\}_{l=1}^M$ is the Bernstein basis of degree $M-1$, $V_{M-1}$ is the space of polynomials of degree at most $M-1$ on $I$. For any $\psi_j\in V_{M-1}$, choosing weights such that $\sum_{l=1}^M w_{jl}\beta_{l,M}=\psi_j$ therefore yields a conditionally unbiased estimator of $\langle q_\mu,\psi_j\rangle$ for every $\mu$.

Solving $\sum_{l=1}^M w_{jl}\beta_{l,M}=\psi_j$ directly is inconvenient because the beta densities $\beta_{l,M}$ are not orthogonal. Consider instead the integral operator $A_M\colon L^2(I)\to L^2(I)$ with range $V_{M-1}$ defined by
\begin{equation}
  A_M f = \frac{1}{M}\sum_{l=1}^M \langle f,\beta_{l,M}\rangle\,\beta_{l,M}.
  \label{eq:bernstein-durrmeyer}
\end{equation}
This is the Bernstein--Durrmeyer operator of degree $M-1$, introduced by \citet{Durrmeyer1967}; see \citet{Derriennic1981}. It is self-adjoint and positive semidefinite, and its restriction to $V_{M-1}$ is strictly positive (since $\langle f,A_M f\rangle=M^{-1}\sum_{l=1}^M\langle f,\beta_{l,M}\rangle^2>0$ for every nonzero $f\in V_{M-1}$) and hence invertible. Denoting by $A_M^{-1}$ the inverse of this restriction, applying $A_M$ to $A_M^{-1}\psi_j$ yields, for every $\psi_j\in V_{M-1}$,
\begin{equation}
  \psi_j = A_M(A_M^{-1}\psi_j) = \sum_{l=1}^M \underbrace{\frac{\langle A_M^{-1}\psi_j,\beta_{l,M}\rangle}{M}}_{w_{jl}}\,\beta_{l,M}.
  \label{eq:AM-inversion}
\end{equation}
Computing the weights $w_{jl}$ thus reduces to inverting $A_M$ on $V_{M-1}$ (which will also yield the exact operator norm of the weight matrix in the variance analysis of Section~\ref{subsec:fixed-K}). We have the following result.

\begin{lemma}[{Spectrum of $A_M$; \citealp[Theorem~III.3]{Derriennic1981}}]
\label{lem:spectrum-AM}
Let $P_j$ be the $j$-th Legendre polynomial normalized by $P_j(1)=1$, and set
\[
  \varphi_j(u) = \sqrt{2j+1}\,P_j(2u-1), \qquad j\ge 0.
\]
Then $\{\varphi_j\}_{j\ge 0}$ is an orthonormal basis of $L^2(I)$ and, for $0\le j\le M-1$,
\begin{equation}
  A_M\varphi_j = \lambda_{j,M}\varphi_j,
  \qquad
  \lambda_{j,M} = \prod_{a=1}^j \frac{M-a}{M+a}
  \quad (\lambda_{0,M}=1),
  \label{eq:spectrum-AM}
\end{equation}
while $A_M\varphi_j=0$ for $j\ge M$. The eigenvalues $\lambda_{j,M}$ are strictly positive and strictly decreasing for $0\le j\le M-1$.
\end{lemma}

The shifted Legendre polynomials $\varphi_j$ diagonalize $A_M$, so we use them as our projection basis ($\psi_j=\varphi_j$). For $0\le j\le M-1$, \eqref{eq:spectrum-AM} immediately yields $A_M^{-1}\varphi_j=\lambda_{j,M}^{-1}\varphi_j$; substituting this into \eqref{eq:AM-inversion} gives the closed-form weights
\begin{equation}
  w_{jl}^{(M)} = \frac{\langle \varphi_j,\beta_{l,M}\rangle}{M\lambda_{j,M}},
  \qquad 0\le j\le M-1,\quad 1\le l\le M,
  \label{eq:spectral-weights}
\end{equation}
which satisfy $\sum_{l=1}^M w_{jl}^{(M)}\beta_{l,M}=\varphi_j$. By \eqref{eq:order-stat-mean} and linearity, $\mathbb E\big[\sum_{l=1}^M w_{jl}^{(M)}Z_{(l)}\mid\mu\big] = \langle q_\mu,\varphi_j\rangle$. In a binomial mixture with $M-1$ trials, \citet{LK2026} use the same Legendre--Hahn inversion to estimate coefficients of the mixing density from counts; here the weights act on order statistics to estimate coefficients of a quantile.

As $\lambda_{j,M}$ decreases with $j$, the norm of the weight vector in \eqref{eq:spectral-weights} grows. This increases the variance bound for higher degrees (Section~\ref{subsec:fixed-K}), although the actual variance need not increase with $j$. We therefore truncate the projection at a degree $0\le K\le M-1$, letting $\Pi_K q = \sum_{j=0}^K \langle q,\varphi_j\rangle\varphi_j$ denote the $L^2(I)$-orthogonal projection onto $V_K=\mathrm{span}\{\varphi_0,\ldots,\varphi_K\}$. For any sample $\mathbf Z=(Z_1,\ldots,Z_M)$ from $\mu$, we define the generic projected curve estimator
\begin{equation}
  \widehat q_{\mathbf Z,K} = \sum_{j=0}^K\left(\sum_{l=1}^M w_{jl}^{(M)}Z_{(l)}\right)\varphi_j,
  \label{eq:proj-curve-est}
\end{equation}
which satisfies $\mathbb E[\widehat q_{\mathbf Z,K}\mid\mu]=\Pi_K q_\mu$ by \eqref{eq:order-stat-mean} and \eqref{eq:spectral-weights}.

\subsection{Barycenter and cross-Legendre covariance estimators}

We now instantiate the building block \eqref{eq:proj-curve-est} for each of our two targets \eqref{eq:covariance-cible}, writing $\tilde q_i=\Pi_K q_i$. Let $\Pi_{K,K}$ denote the $L^2(I^2)$-orthogonal projection onto the polynomials of degree at most $K$ in each variable. In particular, $\Pi_{K,K}(a\otimes b)=(\Pi_K a)\otimes(\Pi_K b)$. Thus the projected covariance kernel is $C_{Q,K}=\Pi_{K,K}C_Q=\mathrm{Cov}(\tilde q_i)$.

\paragraph{Wasserstein barycenter.}
Applying \eqref{eq:proj-curve-est} to each full block $\mathbf X_i$ of size $M=m$, we estimate the barycenter quantile for $0\le K\le m-1$ by
\begin{equation}
  \widehat q_{\bar\mu,K} = \frac{1}{n}\sum_{i=1}^n \widehat q_{\mathbf X_i,K}.
  \label{eq:bary-est}
\end{equation}

\begin{remark}[Projection onto the set of quantiles]
\label{rem:quantile-proj}
The polynomial curve $\widehat q_{\bar\mu,K}$ need not be nondecreasing or $I$-valued. Let $\mathcal G_\uparrow$ denote the closed convex subset of $L^2(I)$ consisting of functions that admit a nondecreasing representative taking values in $I$, and let $\Pi_{\mathcal G_\uparrow}$ denote the metric projection onto this set. The left-continuous nondecreasing representative of $\Pi_{\mathcal G_\uparrow}\widehat q_{\bar\mu,K}$ on $(0,1)$ is the quantile of a unique distribution $\widehat\mu_K$. Unbiasedness for $\Pi_K q_{\bar\mu}$ concerns the polynomial estimate before this projection. Since $q_{\bar\mu}\in\mathcal G_\uparrow$, the projection cannot increase the error:
\[
  W_2(\widehat\mu_K,\bar\mu)
  = \|\Pi_{\mathcal G_\uparrow}\widehat q_{\bar\mu,K} - q_{\bar\mu}\|_2
  \le \|\widehat q_{\bar\mu,K} - q_{\bar\mu}\|_2.
\]
\end{remark}

\paragraph{Quantile covariance kernel.}
To remove term $(\mathrm{III}_C)$ in \eqref{eq:bias-cov}, split each block by observation index before sorting. For $m\ge 4$, let $\mathbf X_i^{(1)}$ contain the first $\lfloor m/2\rfloor$ observations and $\mathbf X_i^{(2)}$ the next $\lfloor m/2\rfloor$; when $m$ is odd, only the last observation is omitted from the covariance estimator. For $0\le K\le \lfloor m/2\rfloor-1$, let $\widehat q_{\bar\mu,K}^{(s)}=n^{-1}\sum_{j=1}^n \widehat q_{\mathbf X_j^{(s)},K}$ ($s\in\{1,2\}$) denote the sample means of the two half-block estimators. The symmetrized cross-Legendre estimator of $C_Q$ is
\begin{equation}
  \begin{aligned}
    \widehat C_{Q,K} = \frac{1}{2(n-1)}\sum_{i=1}^n \Big[
      &\big(\widehat q_{\mathbf X_i^{(1)},K}-\widehat q_{\bar\mu,K}^{(1)}\big)
       \otimes\big(\widehat q_{\mathbf X_i^{(2)},K}-\widehat q_{\bar\mu,K}^{(2)}\big)\\
    {}+{} &\big(\widehat q_{\mathbf X_i^{(2)},K}-\widehat q_{\bar\mu,K}^{(2)}\big)
       \otimes\big(\widehat q_{\mathbf X_i^{(1)},K}-\widehat q_{\bar\mu,K}^{(1)}\big)\Big].
  \end{aligned}
  \label{eq:cov-est}
\end{equation}
The kernel is symmetric but need not be positive semidefinite; the loss in \eqref{eq:risque-minimax} imposes no such constraint.

\begin{proposition}[Unbiasedness for the truncated projections]
\label{prop:unbiasedness}
For any $Q\in\mathcal Q_{\mathrm{lib}}$ and $n\ge 2$:
\begin{enumerate}
  \item For $m\ge 1$ and $0\le K\le m-1$, the barycenter estimator \eqref{eq:bary-est} satisfies $\mathbb E_Q[\widehat q_{\bar\mu,K}] = \Pi_K q_{\bar\mu}$.
  \item For $m\ge 4$ and $0\le K\le \lfloor m/2\rfloor-1$, the cross-Legendre estimator \eqref{eq:cov-est} satisfies $\mathbb E_Q[\widehat C_{Q,K}]=C_{Q,K}=\Pi_{K,K}C_Q=\mathrm{Cov}(\Pi_K q_i)$.
\end{enumerate}
\end{proposition}

\begin{proof}
Given $\mu_1,\ldots,\mu_n$, each full-block estimate has mean $\tilde q_i=\Pi_K q_i$ by \eqref{eq:proj-curve-est}. Averaging and then taking expectations gives $\mathbb E_Q[\widehat q_{\bar\mu,K}]=\Pi_K q_{\bar\mu}$. For the covariance, the family of first halves is independent of the family of second halves conditional on $\mu_1,\ldots,\mu_n$. In \eqref{eq:cov-est}, each centered factor for individual $i$ has conditional mean $\tilde q_i-n^{-1}\sum_{j=1}^n\tilde q_j$. Since each factor uses only its own family, the conditional expectation of either tensor product is the tensor square of this mean. Thus the conditional expectation of $\widehat C_{Q,K}$ is the sample covariance of the $\tilde q_i$. These curves are i.i.d., so its expectation is $C_{Q,K}$.
\end{proof}

In particular, the biases of $\widehat q_{\bar\mu,K}$ and $\widehat C_{Q,K}$ reduce to the approximation biases $(\mathrm{I}_q)=(\Pi_K-I_d)q_{\bar\mu}$ and $(\mathrm{I}_C)=C_{Q,K}-C_Q$ in \eqref{eq:bias-mean}--\eqref{eq:bias-cov}, where $I_d$ denotes the identity on $L^2(I)$.

\begin{remark}[L-moments and combinatorial weights]
\label{rem:comb-weights}
The coordinate $\langle q_\mu,\varphi_j\rangle$ is $\sqrt{2j+1}$ times the population L-moment of order $j+1$, and its estimator $\sum_{l=1}^M w_{jl}^{(M)}Z_{(l)}$ is the same factor times the corresponding unbiased sample L-moment \citep{Hosking1990}. As verified in Appendix~\ref{sec:spectral-proofs}, the weights \eqref{eq:spectral-weights} admit the quadrature-free combinatorial expression
\begin{equation}
  w_{jl}^{(M)}
  = \frac{\sqrt{2j+1}}{(j+1)\binom{M}{j+1}}
    \sum_{a=0}^j (-1)^{j-a}\binom{j}{a}\binom{l-1}{a}\binom{M-l}{j-a},
  \label{eq:comb-weights}
\end{equation}
with the convention that invalid binomial coefficients vanish.
\end{remark}

The next subsection derives finite-sample risk bounds at fixed degree $K$ and selects $K$ by balancing the projection bias against the variance amplification controlled by $\lambda_{K,M}^{-1}$.

\subsection{Fixed-degree risk bounds and truncation degree selection}
\label{subsec:fixed-K}

To analyze the estimation risk of $\widehat q_{\bar\mu,K}$ and $\widehat C_{Q,K}$ at a fixed truncation degree $K$, we introduce the oracle estimators computed directly from the latent projected curves $\tilde q_i=\Pi_K q_i$:
\[
  \widehat q^{\mathrm{or}}_{\bar\mu,K} = \frac{1}{n}\sum_{i=1}^n \tilde q_i,
  \qquad
  \widehat C^{\mathrm{or}}_{Q,K} = \frac{1}{n-1}\sum_{i=1}^n \big(\tilde q_i - \widehat q^{\mathrm{or}}_{\bar\mu,K}\big)^{\otimes 2}.
\]
Adding and subtracting $\Pi_K q_{\bar\mu}$ and $\widehat q^{\mathrm{or}}_{\bar\mu,K}$ for the barycenter (respectively $C_{Q,K}$ and $\widehat C^{\mathrm{or}}_{Q,K}$ for the covariance) splits each estimation error into three components, mirroring \eqref{eq:bias-mean}--\eqref{eq:bias-cov}:
\begin{align}
  \widehat q_{\bar\mu,K} - q_{\bar\mu}
  &= \underbrace{(\Pi_K - I_d)q_{\bar\mu}}_{\text{(I}_q\text{) approximation bias}}
   + \underbrace{\widehat q^{\mathrm{or}}_{\bar\mu,K} - \Pi_K q_{\bar\mu}}_{\text{between-individual fluctuation}}
   + \underbrace{\widehat q_{\bar\mu,K} - \widehat q^{\mathrm{or}}_{\bar\mu,K}}_{\text{within-individual noise}},
  \label{eq:error-decomp-mean}\\[6pt]
  \widehat C_{Q,K} - C_Q
  &= \underbrace{C_{Q,K} - C_Q}_{\text{(I}_C\text{) approximation bias}}
   + \underbrace{\widehat C^{\mathrm{or}}_{Q,K} - C_{Q,K}}_{\text{between-individual fluctuation}}
   + \underbrace{\widehat C_{Q,K} - \widehat C^{\mathrm{or}}_{Q,K}}_{\text{within-individual noise}}.
  \label{eq:error-decomp-cov}
\end{align}
The conditional expectations computed in the proof of Proposition~\ref{prop:unbiasedness} are precisely the two oracles: given $\mu_1,\ldots,\mu_n$, both within-individual noise terms have mean zero. The between-individual fluctuations involve only the bounded latent curves $\|\tilde q_i\|_2\le 1$, so their expected norms are bounded by a constant times $n^{-1/2}$ uniformly in $K$ and $m$. It remains to control the deterministic approximation biases $(\mathrm{I}_q)$ and $(\mathrm{I}_C)$ and the within-individual noise. For the latter, the next proposition quantifies how the inverse eigenvalues amplify a bound on the order-statistic variances.

\begin{proposition}[Fixed-degree risk bounds]
\label{prop:fixed-K-risk}
Let $Q\in\mathcal Q_{\mathrm{lib}}$ and $n\ge 2$. For an integer $M\ge 2$, suppose $v_M\ge 0$ is a deterministic constant satisfying
\begin{equation}
  \frac{1}{M}\sum_{l=1}^M \mathrm{Var}\big(Z_{(l)}\mid\mu\big) \le v_M
  \qquad Q\text{-almost surely},
  \label{eq:rank-var-cond}
\end{equation}
where, conditionally on $\mu$, the entries of $\mathbf Z=(Z_1,\ldots,Z_M)$ are i.i.d.\ with distribution $\mu$.
\begin{enumerate}
  \item For $m\ge 2$ and $1\le K\le\lfloor m/2\rfloor$, taking $M=m$ in \eqref{eq:rank-var-cond}, the barycenter estimator \eqref{eq:bary-est} satisfies
  \begin{equation}
    \mathbb E_Q\big[\|\widehat q_{\bar\mu,K} - q_{\bar\mu}\|_2\big]
    \le \|(I_d-\Pi_K)q_{\bar\mu}\|_2 + \frac{1}{\sqrt n}\left(1 + v_m e^{4K^2/m}\right)^{1/2}.
    \label{eq:fixed-K-bary}
  \end{equation}
  \item For $m\ge 4$ even and $1\le K\le\lfloor m/4\rfloor$, taking $M=m/2$ in \eqref{eq:rank-var-cond}, the cross-Legendre covariance estimator \eqref{eq:cov-est} satisfies
  \begin{equation}
    \mathbb E_Q\big[\|\widehat C_{Q,K} - C_Q\|_2\big]
    \lesssim \|C_Q - C_{Q,K}\|_2 + \frac{1}{\sqrt n}\left(1 + v_{m/2} e^{8K^2/m}\right),
    \label{eq:fixed-K-cov}
  \end{equation}
  up to a universal constant.
\end{enumerate}
\end{proposition}

\begin{proof}[Proof sketch]
\mbox{}
\begin{itemize}
  \item \emph{Individual projection noise.} For a generic sample $\mathbf Z=(Z_1,\ldots,Z_M)$ from $\mu$, write $\varepsilon_{\mathbf Z} = \widehat q_{\mathbf Z,K}-\Pi_K q_\mu$ and let $W=(w_{jl}^{(M)})_{0\le j\le K,\,1\le l\le M}$ be the weight matrix from \eqref{eq:spectral-weights}. By \eqref{eq:bernstein-durrmeyer} and Lemma~\ref{lem:spectrum-AM},
  \[
    \begin{aligned}
      (WW^\top)_{jk}
      &= \frac{1}{M^2\lambda_{j,M}\lambda_{k,M}}\sum_{l=1}^M \langle\varphi_j,\beta_{l,M}\rangle\langle\varphi_k,\beta_{l,M}\rangle\\
      &= \frac{1}{M\lambda_{j,M}\lambda_{k,M}}\langle\varphi_j,A_M\varphi_k\rangle
       = \frac{1}{M\lambda_{j,M}}\mathbf 1_{\{j=k\}},
    \end{aligned}
  \]
  so $\|W\|_{\mathrm{op}}^2 = (M\lambda_{K,M})^{-1}$. By orthonormality of $\{\varphi_j\}$ and \eqref{eq:rank-var-cond}, this yields
  \[
    \mathbb E\big[\|\varepsilon_{\mathbf Z}\|_2^2\mid\mu\big]
    \le \|W\|_{\mathrm{op}}^2 \sum_{l=1}^M \mathrm{Var}\big(Z_{(l)}\mid\mu\big)
    \le \frac{v_M}{\lambda_{K,M}},
  \]
  controlling all $K+1$ coordinates simultaneously without losing a factor of $K$, despite the dependence among order statistics. Lemma~\ref{lem:inverse-spectrum} bounds the resulting amplification:
  \begin{equation}
    \lambda_{K,M}^{-1} \le \exp\!\left(\frac{4K^2}{M}\right),
    \qquad 1\le K\le\lfloor M/2\rfloor.
    \label{eq:lambda-inv-bound}
  \end{equation}
  \item \emph{Barycenter.} The three terms in \eqref{eq:error-decomp-mean} are mutually orthogonal in $L^2$ expectation. Combining $\mathbb E_Q[\|\widehat q^{\mathrm{or}}_{\bar\mu,K}-\Pi_K q_{\bar\mu}\|_2^2]\le 1/n$ with the individual noise bound above for $M=m$ and \eqref{eq:lambda-inv-bound} directly gives \eqref{eq:fixed-K-bary}.
  \item \emph{Covariance.} In \eqref{eq:error-decomp-cov}, the oracle fluctuation $\widehat C^{\mathrm{or}}_{Q,K}-C_{Q,K}$ has expected norm $O(n^{-1/2})$ since $\|\tilde q_i\|_2\le 1$ (Lemma~\ref{lem:emp-cov-bounded}). Expanding the within-individual noise $\widehat C_{Q,K}-\widehat C^{\mathrm{or}}_{Q,K}$ in terms of the half-block errors $\varepsilon_i^{(s)}=\widehat q_{\mathbf X_i^{(s)},K}-\tilde q_i$ produces mixed terms and cross-products $\varepsilon_i^{(1)}\otimes\varepsilon_i^{(2)}$. Conditional on $\mu_i$, independence of the two halves centers each cross-product. Its conditional expected squared norm is the product of the two conditional second moments, hence is at most $(v_{m/2}/\lambda_{K,m/2})^2$. Averaging over $n$ individuals, absorbing the mixed term via $\sqrt x\le(1+x)/2$, and applying \eqref{eq:lambda-inv-bound} with $M=m/2$ yields \eqref{eq:fixed-K-cov}.
\end{itemize}
The complete proof is given in Appendix~\ref{sec:proofs-upper}.
\end{proof}

Specializing Proposition~\ref{prop:fixed-K-risk} to the classes $\mathcal Q_{\mathrm{lib}}$ and $\mathcal D_\alpha(a_*,M_f)$ and choosing the truncation degree $K$ yields the upper bounds of Theorem~\ref{thm:minimax-rates}.

\begin{corollary}[Choice of $K$ and minimax upper bounds]
\label{cor:upper-bounds}
Fix $n\ge 2$ and an even $m\ge 4$. Set $b=1/2$ on $\mathcal Q_{\mathrm{lib}}$ and $b=1+\alpha$ on $\mathcal D_\alpha(a_*,M_f)$. There exist a constant $\kappa>0$ (universal on $\mathcal Q_{\mathrm{lib}}$, depending only on $\alpha$ on $\mathcal D_\alpha(a_*,M_f)$), a universal constant $c>0$, and a constant $c_{\alpha,a_*,M_f}>0$ depending only on $\alpha,a_*,M_f$ such that, with the truncation degree
\begin{equation}
  K = \max\!\Big\{1,\,\Big\lfloor \kappa\min\!\big\{m,\,\sqrt{m\log(2n)},\,n^{1/(2b)}\big\}\Big\rfloor\Big\},
  \label{eq:choice-K}
\end{equation}
we have, for every $Q\in\mathcal Q_{\mathrm{lib}}$,
\[
  \max\!\big\{\mathbb E_Q\|\widehat q_{\bar\mu,K} - q_{\bar\mu}\|_2,\,\mathbb E_Q\|\widehat C_{Q,K} - C_Q\|_2\big\}
  \le c\big(n^{-1/2} + m^{-1/2} + \{m\log(2n)\}^{-1/4}\big),
\]
and for every $Q\in\mathcal D_\alpha(a_*,M_f)$,
\[
  \begin{aligned}
    &\max\!\big\{\mathbb E_Q\|\widehat q_{\bar\mu,K} - q_{\bar\mu}\|_2,\,\mathbb E_Q\|\widehat C_{Q,K} - C_Q\|_2\big\}\\
    &\qquad \le c_{\alpha,a_*,M_f}\big(n^{-1/2} + m^{-(1+\alpha)} + \{m\log(2n)\}^{-(1+\alpha)/2}\big).
  \end{aligned}
\]
\end{corollary}

\begin{proof}[Proof sketch]
\mbox{}
\begin{itemize}
  \item \emph{Class-specific bounds.} Both approximation biases $(\mathrm{I}_q)$ and $(\mathrm{I}_C)$ are governed by the individual projection error $\varepsilon_K = (\mathbb E_Q\|(I_d-\Pi_K)q_\mu\|_2^2)^{1/2}$ (Lemma~\ref{lem:bias-transfer}):
  \begin{itemize}
    \item \emph{On $\mathcal Q_{\mathrm{lib}}$:} monotonicity and boundedness of $q_\mu$ yield $\varepsilon_K\lesssim K^{-1/2}$ (Lemma~\ref{lem:approx-monotone}). Because $q_\mu$ may jump, order statistics need not have $O(M^{-1})$ variance; instead, bounding the average rank variance by the expected $L^1$ distance between the empirical and true distribution functions gives $v_M=1/(2\sqrt M)$ (Lemma~\ref{lem:rank-var-free}).
    \item \emph{On $\mathcal D_\alpha(a_*,M_f)$:} uniform $C^{1+\alpha}(I)$ regularity yields $\varepsilon_K\lesssim K^{-(1+\alpha)}$ (Lemmas~\ref{lem:quantile-regularity} and~\ref{lem:approx-smooth}). Moreover, since $q_\mu$ is $a_*^{-1}$-Lipschitz, the quantile representation $Z_{(l)}\overset{d}{=}q_\mu(U_{(l)})$ transfers the $O(M^{-1})$ variance of uniform order statistics directly to $Z_{(l)}$, giving $v_M=1/[6a_*^2(M+1)]$ (Lemma~\ref{lem:rank-var-regular}).
  \end{itemize}
  Substituting these bounds into Proposition~\ref{prop:fixed-K-risk} (using $(1+x)^{1/2}\le 1+x$ in \eqref{eq:fixed-K-bary}) gives the unified bound, valid for $1\le K\le\lfloor m/4\rfloor$,
  \begin{equation}
    \max\!\Big\{\mathbb E_Q\big[\|\widehat q_{\bar\mu,K} - q_{\bar\mu}\|_2\big],\,\mathbb E_Q\big[\|\widehat C_{Q,K} - C_Q\|_2\big]\Big\}
    \lesssim K^{-b} + n^{-1/2} + \frac{e^{8K^2/m}}{\sqrt n\,m^\gamma},
    \label{eq:unified-fixed-K}
  \end{equation}
  with $(b,\gamma)=(1/2,1/2)$ on $\mathcal Q_{\mathrm{lib}}$ and $(b,\gamma)=(1+\alpha,1)$ on $\mathcal D_\alpha(a_*,M_f)$.
  \item \emph{Degree selection.} To minimize the trade-off \eqref{eq:unified-fixed-K} over $1\le K\le\lfloor m/4\rfloor$, we choose $K$ as large as possible to shrink the bias $K^{-b}$, subject to the three caps appearing in \eqref{eq:choice-K}: (i) $K\le\lfloor m/4\rfloor$ keeps $K$ in the range of \eqref{eq:unified-fixed-K}; (ii) keeping $K\le 1+\kappa\sqrt{m\log(2n)}$ with $\kappa$ small turns the exponential factor $e^{8K^2/m}$ into a small power of $n$ that is absorbed by $n^{-1/2}m^{-\gamma}$, so the noise term stays bounded by $O(n^{-1/2}+m^{-b})$ (whereas larger $K$ makes it blow up); and (iii) increasing $K$ beyond $n^{1/(2b)}$ brings no further gain because $K^{-b}$ is already below the $n^{-1/2}$ floor. Setting $K$ at the minimum of these three scales in \eqref{eq:choice-K} therefore controls the noise term and yields $K^{-b}\lesssim m^{-b}+\{m\log(2n)\}^{-b/2}+n^{-1/2}$, attaining the minimum order of \eqref{eq:unified-fixed-K} (Lemma~\ref{lem:degree-selection}).
\end{itemize}
The complete proof is given in Appendix~\ref{sec:proofs-upper}.
\end{proof}

The remaining block sizes ($m\ge 5$ odd, using $m-1$ in \eqref{eq:choice-K} for $\widehat C_{Q,K}$, and $1\le m\le 3$) are handled in Appendix~\ref{sec:proofs-upper} and complete the upper bounds of Theorem~\ref{thm:minimax-rates}.

\begin{remark}[Comparison with functional data on a common grid]
\label{rem:fda-common-grid}
The construction above clarifies the parallel with common-grid functional data noted at the end of Section~\ref{sec:minimax-rates}, as well as the origin of the intermediate regime.
\begin{itemize}
  \item \emph{Shared $m$-dimensional bottleneck.} With functional data on a common grid of $m$ points, each curve contributes a vector of $m$ evaluations in $\mathbb R^m$, so all replications can be represented in the same $m$-dimensional space; values between grid points are not observed, though they can be approximated under smoothness assumptions. Here, by \eqref{eq:order-stat-mean}, the conditional means of the $m$ order statistics determine the projection of $q_i$ onto the same $m$-dimensional space $V_{m-1}=\mathrm{span}\{\beta_{1,m},\ldots,\beta_{m,m}\}$ for every individual, so accessing $q_i$ through linear combinations of the order statistics makes estimation insensitive to the component of $q_i$ orthogonal to $V_{m-1}$. In both settings, increasing $n$ improves the precision of population averages in the same coordinates without adding new ones. This explains the appearance of a population-sampling term ($n^{-1/2}$) and a fixed-$m$ approximation term ($m^{-1/2}$ or $m^{-(1+\alpha)}$).
  \item \emph{Overlapping observations and the intermediate regime.} Grid evaluations are localized at $m$ distinct points, so recovering the $m$-dimensional approximation does not require inverting a severely ill-conditioned smoothing operator. By contrast, the beta densities $\beta_{l,m}$ overlap and smooth $q_i$ through the Bernstein--Durrmeyer operator $A_m$. Recovering higher-degree components within $V_{m-1}$ therefore requires inverting $A_m$, whose inverse eigenvalues in \eqref{eq:spectrum-AM} grow exponentially in $K^2/m$ (bounded by \eqref{eq:lambda-inv-bound}). Unless $n$ is large enough to absorb this amplification, the estimator cannot exploit all $m$ dimensions of $V_{m-1}$ and must truncate at $K\asymp\sqrt{m\log(2n)}$, producing the intermediate regime absent from the common-grid $L^2$ bounds cited in Section~\ref{sec:minimax-rates}.
\end{itemize}
\end{remark}

\section{Limits of reconstruction-based procedures}
\label{sec:comparison}

Existing procedures for estimating $q_{\bar\mu}$ and $C_Q$ typically rely on first reconstructing each individual quantile function $q_i$ from its block $\mathbf X_i$ and then taking the sample mean or sample covariance of the reconstructed curves. In particular, ordering the observations of block $i$ as $X_{i,(1)}\le\cdots\le X_{i,(m)}$ and letting $\widehat q_i^{\mathrm{emp}}(u) = X_{i,(\lceil mu\rceil)}$ ($u\in(0,1)$) denote the empirical quantile function of individual $i$, the non-smoothed empirical Wasserstein barycenter studied by \citet{BGKL2018} and the empirically centered version of the one-dimensional empirical linearized optimal transport covariance of \citet{GBC2026} (with the uniform distribution on $I$ as reference) are
\begin{equation}
  \widehat q_{\bar\mu}^{\mathrm{emp}} = \frac{1}{n}\sum_{i=1}^n \widehat q_i^{\mathrm{emp}},
  \qquad
  \widehat C_{\mathrm{emp}} = \frac{1}{n-1}\sum_{i=1}^n \big(\widehat q_i^{\mathrm{emp}} - \widehat q_{\bar\mu}^{\mathrm{emp}}\big)^{\otimes 2},
  \label{eq:emp-estimators}
\end{equation}
for $n\ge 2$ and $m\ge 1$. Under the centered-embedding convention of \citet{GBC2026}, when $q_{\bar\mu}$ is known, their formula specializes to the population-centered oracle variant $\widehat C_{\mathrm{emp}}^Q = n^{-1}\sum_{i=1}^n (\widehat q_i^{\mathrm{emp}} - q_{\bar\mu})^{\otimes 2}$.

In the bias decompositions \eqref{eq:bias-mean}--\eqref{eq:bias-cov} (with $\tilde q_i=q_i$), the reconstruction-based estimators \eqref{eq:emp-estimators} leave uncorrected the terms that our construction in Section~\ref{sec:estimators} was designed to eliminate: $\widehat q_{\bar\mu}^{\mathrm{emp}}$ retains a conditional estimation bias $(\mathrm{II}_q)$ because $\mathbb E[\widehat q_i^{\mathrm{emp}}\mid\mu_i]\ne q_i$, and $\widehat C_{\mathrm{emp}}$ retains both the conditional estimation bias $(\mathrm{II}_C)$ and the within-individual sampling covariance $(\mathrm{III}_C)$. A single deterministic population suffices to expose the detrimental effect of $(\mathrm{II}_q)$ on the barycenter and of $(\mathrm{III}_C)$ on the covariance across every regular class $\mathcal D_\alpha(a_*,M_f)$, leading to the following suboptimality result.

\begin{proposition}[Suboptimality of empirical reconstruction on $\mathcal D_\alpha(a_*,M_f)$]
\label{prop:subopt-uniform}
Fix $\alpha>0$, $0<a_*<1$, and $M_f>1$. There exists a constant $C_{\alpha,a_*,M_f}>0$ such that, for all $n\ge 2$ and $m\ge 4$ in the sparse regime $m\le\min\{\log(2n),\,n^{1/(2+2\alpha)}\}$, the Legendre estimators of Section~\ref{sec:estimators} (with the odd-$m$ rule of Section~\ref{subsec:fixed-K}) and the empirical reconstruction estimators \eqref{eq:emp-estimators} satisfy
\begin{equation}
  \begin{aligned}
    \frac{\sup_{Q\in\mathcal D_\alpha(a_*,M_f)} \mathbb E_Q\big[\|\widehat q_{\bar\mu,K} - q_{\bar\mu}\|_2\big]}
         {\sup_{Q\in\mathcal D_\alpha(a_*,M_f)} \mathbb E_Q\big[\|\widehat q_{\bar\mu}^{\mathrm{emp}} - q_{\bar\mu}\|_2\big]}
    &\le C_{\alpha,a_*,M_f}\,m^{-\alpha},\\[4pt]
    \frac{\sup_{Q\in\mathcal D_\alpha(a_*,M_f)} \mathbb E_Q\big[\|\widehat C_{Q,K} - C_Q\|_2\big]}
         {\sup_{Q\in\mathcal D_\alpha(a_*,M_f)} \mathbb E_Q\big[\|\widehat C_{\mathrm{emp}} - C_Q\|_2\big]}
    &\le C_{\alpha,a_*,M_f}\,m^{-\alpha}.
  \end{aligned}
  \label{eq:subopt-uniform}
\end{equation}
More precisely, for all $n\ge 2$ and $m\ge 1$ (without regime restriction), the empirical risks in the denominators are bounded below by $[6m(m+1)]^{-1/2}$ and $(12m)^{-1}$, respectively; the same covariance bounds hold for $\widehat C_{\mathrm{emp}}^Q$.
\end{proposition}

\begin{proof}
We first establish the two lower bounds for all $n\ge 2$ and $m\ge 1$ on the deterministic population $Q=\delta_{\mathrm{Unif}(I)}$, whose constant density $f\equiv 1$ belongs to $\mathcal D_\alpha(a_*,M_f)$ for every $\alpha>0$, $0<a_*<1$, and $M_f>1$. Every individual has latent quantile $q_i(u)=u$, so $q_{\bar\mu}(u)=u$ and $C_Q=0$.
\begin{itemize}
  \item \emph{Empirical barycenter.} On each interval $I_j=((j-1)/m,j/m]$, the $j$-th uniform order statistic $X_{i,(j)}\sim\mathrm{Beta}(j,m+1-j)$ has expectation $j/(m+1)$, hence $\mathbb E_Q[\widehat q_{\bar\mu}^{\mathrm{emp}}(u)]=j/(m+1)$. Setting $a_j=\frac{j}{m+1}-\frac{j-1}{m}=\frac{m+1-j}{m(m+1)}$ and $b_j=\frac{j}{m}-\frac{j}{m+1}=\frac{j}{m(m+1)}$, Jensen's inequality gives
  \[
    \begin{aligned}
      \mathbb E_Q\big[\|\widehat q_{\bar\mu}^{\mathrm{emp}} - q_{\bar\mu}\|_2\big]
      &\ge \|\mathbb E_Q[\widehat q_{\bar\mu}^{\mathrm{emp}}] - q_{\bar\mu}\|_2
       = \left(\sum_{j=1}^m\int_{(j-1)/m}^{j/m}\left(\frac{j}{m+1}-u\right)^2 du\right)^{1/2}\\
      &= \left(\sum_{j=1}^m\frac{a_j^3+b_j^3}{3}\right)^{1/2}
       = \left(\frac{2}{3m^3(m+1)^3}\sum_{j=1}^m j^3\right)^{1/2}
       = \frac{1}{\sqrt{6m(m+1)}},
    \end{aligned}
  \]
  whose square recovers the squared-bias term in \citet[Theorem~3.1]{BGKL2018}.
  \item \emph{Empirical covariance.} Let $\mathbf 1(u)\equiv 1$, so $\|\mathbf 1\otimes\mathbf 1\|_2=1$ and $\langle \widehat q_i^{\mathrm{emp}},\mathbf 1\rangle$ equals the $i$-th block average $\bar X_i=m^{-1}\sum_{j=1}^m X_{i,(j)}$. Letting $\bar X=n^{-1}\sum_{i=1}^n \bar X_i$, we have $\langle \widehat C_{\mathrm{emp}},\mathbf 1\otimes\mathbf 1\rangle = (n-1)^{-1}\sum_{i=1}^n (\bar X_i-\bar X)^2 \ge 0$. Since $C_Q=0$, Cauchy--Schwarz yields
  \[
    \mathbb E_Q\big[\|\widehat C_{\mathrm{emp}} - C_Q\|_2\big]
    \ge \mathbb E_Q\big[\langle \widehat C_{\mathrm{emp}},\mathbf 1\otimes\mathbf 1\rangle\big]
    = \mathrm{Var}_Q(\bar X_1)
    = \frac{1}{12m}.
  \]
  For the population-centered estimator $\widehat C_{\mathrm{emp}}^Q$, the same projection gives $n^{-1}\sum_{i=1}^n (\bar X_i-1/2)^2$, whose expectation is again $\mathrm{Var}_Q(\bar X_1)=1/(12m)$.
\end{itemize}
Combining these lower bounds with Corollary~\ref{cor:upper-bounds} yields \eqref{eq:subopt-uniform}. Indeed, both denominators are at least $(12m)^{-1}$ (since $[6m(m+1)]^{-1/2}\ge (12m)^{-1}$ for all $m\ge 1$), whereas in the sparse regime $m\le\min\{\log(2n),\,n^{1/(2+2\alpha)}\}$ (Table~\ref{tab:sampling-regimes}) each term in the resulting upper bound of Corollary~\ref{cor:upper-bounds} (extended to odd $m\ge 5$ as in Section~\ref{subsec:fixed-K}) is bounded up to a constant factor by $m^{-(1+\alpha)}$, so both numerators are $O_{\alpha,a_*,M_f}(m^{-(1+\alpha)})$.
\end{proof}

In particular, as $m\to\infty$ in the sparse regime, both empirical reconstruction estimators are strictly minimax suboptimal on every regular class $\mathcal D_\alpha(a_*,M_f)$, regardless of how large $n$ is.

\paragraph{Why simple fixes do not close the gap.}
Natural modifications of reconstruction-based procedures do not overcome the obstructions above; Appendix~\ref{sec:proofs-comparison} establishes three complementary rate-suboptimality results showing that both ingredients of our construction (unbiased Legendre projection and block splitting) are helpful:
\begin{itemize}
  \item \emph{Block splitting alone is not enough (Proposition~\ref{prop:subopt-crossed}).} Applying our half-block splitting directly to empirical quantiles eliminates the within-individual sampling covariance $(\mathrm{III}_C)$, but leaves the conditional estimation bias $(\mathrm{II}_C)$ intact: on $\mathcal D_\alpha(a_*,M_f)$, the worst-case risk of the crossed empirical covariance is at least of order $m^{-1}$ for every $\alpha>0$.
  \item \emph{Preliminary density smoothing does not remove the bottleneck (Proposition~\ref{prop:subopt-pm}).} Replacing empirical quantiles with quantiles of the boundary-corrected kernel density estimates of \citet{PM2019b} leaves the same within-individual sampling covariance $(\mathrm{III}_C)$, keeping the worst-case covariance risk on $\mathcal D_\alpha(a_*,M_f)$ at least of order $m^{-1}$ for every $\alpha>0$.
  \item \emph{The gap persists without smoothness (Proposition~\ref{prop:subopt-free}).} On the unrestricted class $\mathcal Q_{\mathrm{lib}}$, the empirical barycenter and all empirical covariance variants (including the crossed version) have worst-case risks at least of order $m^{-1/4}$, missing the $m^{-1/2}$ sparse minimax rate as well as the intermediate-regime improvement.
\end{itemize}

\medskip
Having shown that the estimators of Section~\ref{sec:estimators} achieve the upper bounds in Theorem~\ref{thm:minimax-rates} and improve strictly on these reconstruction-based procedures, we next establish matching minimax lower bounds showing that no estimator can improve on these rates.

\section{Minimax lower bounds}
\label{sec:lower-bounds}

Section~\ref{sec:estimators} showed that linear combinations of order statistics only access polynomial coordinates of degree less than $m$ and suffer exponential variance amplification at high degrees. We now show that these limitations reflect intrinsic barriers of the full block distribution, valid for any estimator. The mechanism exploits a fundamental asymmetry between two-level sampling and the quantile representation: because the block distribution is polynomial of degree $m$ in an affine perturbation of the individual laws, moment matching hides the perturbation in the observed data, whereas the nonlinearity of $\mu\mapsto q_\mu$ allows both targets to remain separated. Section~\ref{subsec:lb-engine} formalizes this strategy as a general reduction lemma, Section~\ref{subsec:lb-instantiations} instantiates it on $\mathcal D_\alpha(a_*,M_f)$ and $\mathcal Q_{\mathrm{lib}}$, and the parametric $n^{-1/2}$ term completes Theorem~\ref{thm:minimax-rates}.

\subsection{General moment-matching strategy and sign coupling}
\label{subsec:lb-engine}

For a population distribution $Q$, let $P_{Q,m}$ denote the distribution on $I^m$ of a single observed block $\mathbf X_1$, so that the full dataset $(\mathbf X_1,\ldots,\mathbf X_n)$ has distribution $P_{Q,m}^{\otimes n}$. Let $d_{\mathrm{TV}}(P_0,P_1)=\sup_A|P_0(A)-P_1(A)|$ be the total variation distance. By Le Cam's two-point method \citep[Section~2.2]{Tsybakov2009}, any pair $Q_0,Q_1\in\mathcal Q$ with barycenters $q_{\bar\mu_0},q_{\bar\mu_1}$ and covariances $C_{Q_0},C_{Q_1}$ lower bounds the minimax risks \eqref{eq:risque-minimax} by
\begin{equation}
  \begin{aligned}
    R^{\mathrm{bar}}_{n,m}(\mathcal Q)
      &\ge \frac{1}{2}\|q_{\bar\mu_0}-q_{\bar\mu_1}\|_2\,\big(1 - d_{\mathrm{TV}}(P_{Q_0,m}^{\otimes n}, P_{Q_1,m}^{\otimes n})\big),\\
    R^{\mathrm{cov}}_{n,m}(\mathcal Q)
      &\ge \frac{1}{2}\|C_{Q_0}-C_{Q_1}\|_2\,\big(1 - d_{\mathrm{TV}}(P_{Q_0,m}^{\otimes n}, P_{Q_1,m}^{\otimes n})\big).
  \end{aligned}
  \label{eq:le-cam}
\end{equation}
The following lemma distills a general moment-matching strategy that turns separation in a conditionally affine family into both $m$-dependent lower-bound terms simultaneously; while stated here for $q_{\bar\mu}$ and $C_Q$, the same reduction adapts directly to other population targets or other representations of $\mu$ under two-level sampling \eqref{eq:sampling-model}.

\begin{lemma}[Affine moment-matching engine]
\label{lem:lb-engine}
Fix $b>0$, $a_0>0$, $B>0$, and $c_0>0$. Suppose that for the target under consideration (barycenter or covariance), for every even integer $N\ge 4$ and every $0<a\le a_0$, there exist two population distributions $Q_0,Q_1\in\mathcal Q$ (built from an affine family that may depend on $N$ and $a$, with uniform constants $a_0,B,c_0$) satisfying:
\begin{enumerate}
  \item \emph{Conditionally affine individual family.} Under both $Q_0$ and $Q_1$, a random individual distribution is generated as $\mu_{S,T}$, where an auxiliary random variable $S$ has the same distribution under $Q_0$ and $Q_1$, and conditional on $S$ the family $(\mu_{S,t})_{|t|\le a}$ satisfies
  \begin{equation}
    d\mu_{S,t}=(1+t\zeta_S)\,d\mu_{S,0},
    \qquad
    1+t\zeta_S\ge 0,
    \quad
    \mathbb E_{\mu_{S,0}}[\zeta_S]=0,
    \quad
    \mathbb E_{\mu_{S,0}}[\zeta_S^2]\le B.
    \label{eq:prop-affine}
  \end{equation}
  \item \emph{Moment matching.} Conditional on $S$, the distributions $\pi_{0,S}$ and $\pi_{1,S}$ of $T$ under $Q_0$ and $Q_1$ are supported on $[-a,a]$ and share all moments up to degree $N-1$:
  \begin{equation}
    \mathbb E_{\pi_{0,S}}\big[T^k\big] = \mathbb E_{\pi_{1,S}}\big[T^k\big],
    \qquad k=1,\ldots,N-1.
    \label{eq:prop-moments}
  \end{equation}
  \item \emph{Target separation.} The population targets satisfy
  \begin{equation}
    \|q_{\bar\mu_0}-q_{\bar\mu_1}\|_2 \ge c_0\left(\frac{a}{N}\right)^b
    \qquad
    \left(\text{respectively, } \|C_{Q_0}-C_{Q_1}\|_2 \ge c_0\left(\frac{a}{N}\right)^b\right).
    \label{eq:prop-sep}
  \end{equation}
\end{enumerate}
Then, for all $n\ge 2$ and $m\ge 1$,
\begin{gather*}
  R^{\mathrm{bar}}_{n,m}(\mathcal Q)
  \ge c\big(m^{-b} + \{m\log(2n)\}^{-b/2}\big)\\
  \big(\text{respectively, }
  R^{\mathrm{cov}}_{n,m}(\mathcal Q)
  \ge c\big(m^{-b} + \{m\log(2n)\}^{-b/2}\big)\big),
\end{gather*}
for a constant $c>0$ depending only on $(b,a_0,B,c_0)$.
\end{lemma}

\begin{proof}[Proof sketch]
Conditional on $S$, by \eqref{eq:prop-affine} (Assumption~1) the block likelihood ratio relative to $\mu_{S,0}^{\otimes m}$ is $L_{e,S}(x_1,\ldots,x_m)=\mathbb E_{\pi_{e,S}}\big[\prod_{j=1}^m(1+T\zeta_S(x_j))\big]$ ($e\in\{0,1\}$), where the product inside the expectation is a polynomial of degree at most $m$ in $T$. Expanding this product over subsets $E\subset\{1,\ldots,m\}$ and taking expectations cancels every term with $|E|<N$ in the difference $L_{0,S}-L_{1,S}$ by \eqref{eq:prop-moments} (Assumption~2) (with $|E|=0$ cancelling because $\pi_{0,S}$ and $\pi_{1,S}$ are probability distributions). By orthogonality of centered score products under $\mu_{S,0}^{\otimes m}$ and $\mathbb E_{\mu_{S,0}}[\zeta_S^2]\le B$,
\begin{equation}
  \begin{aligned}
    \mathbb E_{\mu_{S,0}^{\otimes m}}\big[(L_{0,S}-L_{1,S})^2\big]
    &= \sum_{k=N}^m \binom{m}{k}\big(\mathbb E_{\mu_{S,0}}[\zeta_S^2]\big)^k
      \big(\mathbb E_{\pi_{0,S}}[T^k]-\mathbb E_{\pi_{1,S}}[T^k]\big)^2\\
    &\le 4\sum_{k=N}^m \left(\frac{emBa^2}{k}\right)^k,
  \end{aligned}
  \label{eq:affine-chi2}
\end{equation}
which bounds the conditional total variation via Cauchy--Schwarz. Averaging over $S$ and using subadditivity over the $n$ blocks in \eqref{eq:le-cam} yields both terms:
\begin{itemize}
  \item \emph{Fixed-$m$ barrier ($m^{-b}$).} For $N>m$, the sum in \eqref{eq:affine-chi2} is empty, so $P_{Q_0,m}=P_{Q_1,m}$ for all $n$; taking $a=a_0$ and $N\asymp m$ gives $m^{-b}$ by \eqref{eq:prop-sep}.
  \item \emph{Finite-$n$ barrier ($\{m\log(2n)\}^{-b/2}$).} Taking $N\asymp\log(2n)$ and $ma^2\le(16eB)^{-1}N$ makes \eqref{eq:affine-chi2} decay geometrically in $16^{-k}$, giving $d_{\mathrm{TV}}(P_{Q_0,m}^{\otimes n},P_{Q_1,m}^{\otimes n})\le 2n\cdot 4^{-N}\le 1/4$. For $m\ge N$, choosing $a\asymp\sqrt{N/m}$ gives $\{m\log(2n)\}^{-b/2}$; for $m<N$, the fixed-$m$ bound already dominates up to a constant factor.
\end{itemize}
This moment-matching $\chi^2$ mechanism parallels the binomial-mixture lower-bound arguments in the population-learning literature \citep[see, e.g.,][]{TKV2017,VKVK2019}, here formulated for general conditionally affine families. The complete proof is given in Appendix~\ref{sec:proofs-lower}.
\end{proof}

\paragraph{Sign coupling: from barycenter to covariance.}
In our two constructions below, the auxiliary variable $S$ transfers each barycenter contrast to the covariance at the same rate. For the barycenter, one fixes $S=+1$ and contrasts $T\sim\pi_+$ against $T\sim\pi_-$. For the covariance, one lets $S\in\{-1,1\}$ be a uniform sign shifting the quantile by a constant amplitude on a region of $(0,1)$ disjoint from the region affected by $T$ (so each quantile level depends on at most one of $S$ or $T$), and couples $S$ to $T$ by setting $(T\mid S=+1)\sim\pi_+$, $(T\mid S=-1)\sim\pi_-$ under $Q_0$ and swapping the two conditional distributions under $Q_1$. Because the two regions are separated, preserving the marginals of $S$ and $T$ keeps the population barycenter identical under $Q_0$ and $Q_1$, while the covariance difference between the two regions is linear (rather than quadratic) in the fixed-sign barycenter contrast, preserving the exponent $b$.

\subsection{Lower-bound constructions on both classes}
\label{subsec:lb-instantiations}

We now instantiate Lemma~\ref{lem:lb-engine} on each class; the complete constructions and proofs are given in Appendix~\ref{sec:proofs-lower}, and Figure~\ref{fig:lb-constructions} summarizes both barycenter constructions.

\paragraph{Regular densities ($b=1+\alpha$).}
To apply Lemma~\ref{lem:lb-engine} on $\mathcal D_\alpha(a_*,M_f)$ with $b=1+\alpha$, we exploit the contrast between an affine density perturbation and the nonlinear quantile map. Starting from a smooth quantile $q_h$ oscillating with spatial period $2h$ and amplitude of order $h^{1+\alpha}$ (the largest amplitude keeping the density uniformly bounded in $C^\alpha(I)$), we add an affine perturbation proportional to $t$ to the distribution function so that the quantile becomes $q_h(v-t)$ on a fixed-length subinterval of $(0,1)$. Because the parameter enters the density affinely, when $T$ is drawn at random the observed block distribution depends only on the moments of $T$. Choosing two discrete distributions $\pi_+$ and $\pi_-$ on $[-a,a]$ supported on alternating points of a uniform grid of spacing $h=2a/N$ and sharing all moments up to degree $N-1$ keeps the observations indistinguishable (for $N>m$, or exponentially close at smaller $a$), yet shifts the oscillation by half a period between $\pi_+$ and $\pi_-$ so that the two averages reinforce with opposite signs (Figure~\ref{fig:lb-constructions}, left). On this fixed-length subinterval, the two averages differ by a sinusoid of amplitude $\asymp h^{1+\alpha}$. This gives a lower bound of order $(a/N)^{1+\alpha}$ on the global $L^2$ barycenter separation, and the sign coupling above gives a lower bound of the same order for the covariance.

\begin{proposition}[Finite-$m$ lower bounds on $\mathcal D_\alpha(a_*,M_f)$]
\label{prop:lb-regular}
Fix $\alpha>0$, $0<a_*<1$, and $M_f>1$. For all $n\ge 2$ and $m\ge 1$,
\[
  \min\!\big\{R^{\mathrm{bar}}_{n,m}(\mathcal D_\alpha(a_*,M_f)),\,R^{\mathrm{cov}}_{n,m}(\mathcal D_\alpha(a_*,M_f))\big\}
  \gtrsim_{\alpha,a_*,M_f} m^{-(1+\alpha)} + \{m\log(2n)\}^{-(1+\alpha)/2}.
\]
\end{proposition}

\paragraph{Unrestricted class ($b=1/2$).}
Without smoothness constraints, individual distributions may have atoms, allowing a sharper quantile response to the parameter. Shifting mass $t$ between two fixed atoms yields an affine family of discrete distributions whose quantile has a jump of constant height at threshold $1/2+t$. Drawing $T$ at random turns this jump into the cumulative distribution function of $T$, so the barycenter contrast between $T\sim\pi_+$ and $T\sim\pi_-$ is proportional to $\pi_+((-\infty,v-1/2))-\pi_-((-\infty,v-1/2))$. On $[-a,a]$, one can build two discrete distributions $\pi_+$ and $\pi_-$ sharing all moments up to degree $N-1$ while concentrating most of their mass at $-h$ and $+h$ respectively (at resolution $h\asymp a/N$, with small balancing weights further out to enforce moment matching). Again, moment matching hides the difference in the observed blocks, whereas the two barycenters differ by a constant height across an interval of width $2h$ (Figure~\ref{fig:lb-constructions}, right). This plateau gives a lower bound of order $\sqrt{h}\asymp(a/N)^{1/2}$ on the global $L^2$ barycenter separation; the same sign coupling transfers this lower bound to the covariance.

\begin{proposition}[Finite-$m$ lower bounds on $\mathcal Q_{\mathrm{lib}}$]
\label{prop:lb-unrestricted}
For all $n\ge 2$ and $m\ge 1$,
\[
  \min\!\big\{R^{\mathrm{bar}}_{n,m}(\mathcal Q_{\mathrm{lib}}),\,R^{\mathrm{cov}}_{n,m}(\mathcal Q_{\mathrm{lib}})\big\}
  \gtrsim m^{-1/2} + \{m\log(2n)\}^{-1/4},
\]
up to a universal constant.
\end{proposition}

\begin{remark}[Moment nonidentifiability and parametric relaxations]
\label{rem:pswg}
For one-dimensional Wasserstein barycenters under sparse sampling, \citet{PSWG2026} establish qualitative nonidentifiability of the barycenter from full blocks at bounded block size, and show that at any fixed threshold $x\in I$, the threshold count $\sum_{j=1}^m\mathbf 1_{\{X_{ij}\le x\}}$ identifies at most the first $m$ moments of the distribution of $F_\mu(x)\in[0,1]$ under $Q$. To restore identifiability at fixed $m$, they impose an external parametric specification on the distribution of $F_\mu(x)$ under $Q$ (such as a nondegenerate Beta family $F_\mu(x)\sim\mathrm{Beta}(a_x,b_x)$, which is determined by its first two moments and therefore identified at such thresholds as soon as $m\ge 2$). Plugging the estimated marginal laws into their marginal-constructed barycenter estimator yields pointwise consistency and asymptotic normality for the barycenter quantile at a fixed level $u\in(0,1)$ as $n\to\infty$ under their regularity conditions. In our nonparametric classes $\mathcal Q_{\mathrm{lib}}$ and $\mathcal D_\alpha(a_*,M_f)$, no such parametric structure on the distribution of $F_\mu(x)$ is assumed, and Propositions~\ref{prop:lb-regular}--\ref{prop:lb-unrestricted} quantify the resulting finite-sample $L^2$ minimax barrier in $(n,m)$ for both the barycenter and the quantile covariance kernel.
\end{remark}

\begin{figure}[t]
\centering
\definecolor{curvePlus}{RGB}{28,78,148}
\definecolor{curveMinus}{RGB}{184,54,42}
\definecolor{gapFill}{RGB}{224,212,238}
\definecolor{compFill}{RGB}{246,222,218}
\begin{tikzpicture}[>=Stealth, font=\small]
  \def\W{6.0}
  \def\H{4.15}
  \def\SH{0.88}

  \node[draw=black!20, fill=black!3, rounded corners=3pt,
        inner xsep=8pt, inner ysep=4pt, font=\footnotesize]
    at (6.925, 8.97)
    {Affine individual law $d\mu_T = (1 + T\zeta)\,d\mu_0$, with $T\sim\pi_+$ under $Q_0$ vs.\ $T\sim\pi_-$ under $Q_1$};

  \node[font=\normalsize\bfseries, anchor=south] at (0.50*\W, 8.10) {Regular densities $\mathcal D_\alpha(a_*,M_f)$};
  \node[font=\footnotesize, black!70, anchor=south] at (0.50*\W, 7.67) {alternating grid, spacing $h = 2a/N$};
  \node[font=\normalsize\bfseries, anchor=south] at (7.85 + 0.50*\W, 8.10) {Unrestricted class $\mathcal Q_{\mathrm{lib}}$};
  \node[font=\footnotesize, black!70, anchor=south] at (7.85 + 0.50*\W, 7.67) {main mass at $\pm h$ ($h \propto a/N$)};

  \begin{scope}[xshift=0cm, yshift=6.63cm]
    \draw[->, line width=0.65pt, black!80] (0,0) -- (\W+0.26,0) node[right, font=\footnotesize] {$t$};
    \draw (0.08*\W, 0.06) -- (0.08*\W, -0.06) node[below, font=\footnotesize] {$-a$};
    \draw (0.50*\W, 0.06) -- (0.50*\W, -0.06) node[below, font=\footnotesize] {$0$};
    \draw (0.92*\W, 0.06) -- (0.92*\W, -0.06) node[below, font=\footnotesize] {$a$};
    \node[left, font=\footnotesize, text=curvePlus] at (-0.06, 0.50*\SH) {$\pi_+$};
    \node[left, font=\footnotesize, text=curveMinus] at (-0.06, -0.50*\SH) {$\pi_-$};
    \foreach \pos/\ht in {0.08/0.06, 0.29/0.40, 0.50/0.95, 0.71/0.40, 0.92/0.06} {
      \draw[curvePlus, line width=1.25pt] (\pos*\W, 0) -- (\pos*\W, \ht*\SH);
      \fill[curvePlus] (\pos*\W, \ht*\SH) circle (1.7pt);
    }
    \foreach \pos/\ht in {0.185/0.14, 0.395/0.76, 0.605/0.76, 0.815/0.14} {
      \draw[curveMinus, line width=1.25pt] (\pos*\W, 0) -- (\pos*\W, -\ht*\SH);
      \fill[curveMinus] (\pos*\W, -\ht*\SH) circle (1.7pt);
    }
  \end{scope}

  \begin{scope}[xshift=7.85cm, yshift=6.63cm]
    \draw[->, line width=0.65pt, black!80] (0,0) -- (\W+0.26,0) node[right, font=\footnotesize] {$t$};
    \draw (0.08*\W, 0.06) -- (0.08*\W, -0.06) node[below, font=\footnotesize] {$-a$};
    \draw (0.50*\W, 0.06) -- (0.50*\W, -0.06) node[below, font=\footnotesize] {$0$};
    \draw (0.92*\W, 0.06) -- (0.92*\W, -0.06) node[below, xshift=4pt, font=\footnotesize] {$a$};
    \node[left, font=\footnotesize, text=curvePlus] at (-0.06, 0.50*\SH) {$\pi_+$};
    \node[left, font=\footnotesize, text=curveMinus] at (-0.06, -0.50*\SH) {$\pi_-$};
    \foreach \pos/\ht in {0.0968/0.1167, 0.4244/0.9500, 0.7604/0.4565} {
      \draw[curvePlus, line width=1.25pt] (\pos*\W, 0) -- (\pos*\W, \ht*\SH);
      \fill[curvePlus] (\pos*\W, \ht*\SH) circle (1.7pt);
    }
    \foreach \pos/\ht in {0.2396/0.4565, 0.5756/0.9500, 0.9032/0.1167} {
      \draw[curveMinus, line width=1.25pt] (\pos*\W, 0) -- (\pos*\W, -\ht*\SH);
      \fill[curveMinus] (\pos*\W, -\ht*\SH) circle (1.7pt);
    }
    \draw[curvePlus] (0.4244*\W, 0.05) -- (0.4244*\W, -0.06) node[below, xshift=-2pt, font=\footnotesize, text=curvePlus] {$-h$};
    \draw[curveMinus] (0.5756*\W, -0.05) -- (0.5756*\W, 0.06) node[above, font=\footnotesize, text=curveMinus] {$+h$};
  \end{scope}

  \node[draw=black!25, fill=black!4, rounded corners=3pt,
        inner xsep=6pt, inner ysep=4pt, font=\footnotesize]
    at (6.925, 5.23)
    {$\mathbb E_{\pi_+}[T^k]=\mathbb E_{\pi_-}[T^k]$ for $1\le k<N$ $\;\Longrightarrow\;$ $P_{Q_0,m}=P_{Q_1,m}$ when $N>m$, yet separated barycenters:};

  \begin{scope}[xshift=0cm, yshift=0cm]
    \draw[black!30, dotted, line width=0.7pt] (0,0) -- (\W,\H);
    \fill[gapFill, opacity=0.92]
      plot[domain=0.35:0.95, samples=140] ({\x*\W}, {(\x + 0.045*(sin(180*(\x-0.35)/0.60))^2*abs(sin(3*180*(\x-0.35)/0.60)))*\H})
      -- plot[domain=0.95:0.35, samples=140] ({\x*\W}, {(\x - 0.045*(sin(180*(\x-0.35)/0.60))^2*abs(sin(3*180*(\x-0.35)/0.60)))*\H})
      -- cycle;
    \draw[curvePlus, line width=1.25pt]
      (0,0) -- (0.35*\W, 0.35*\H)
      -- plot[domain=0.35:0.95, samples=140] ({\x*\W}, {(\x + 0.045*(sin(180*(\x-0.35)/0.60))^2*sin(3*180*(\x-0.35)/0.60))*\H})
      -- (\W, \H);
    \draw[curveMinus, dashed, line width=1.25pt]
      (0,0) -- (0.35*\W, 0.35*\H)
      -- plot[domain=0.35:0.95, samples=140] ({\x*\W}, {(\x - 0.045*(sin(180*(\x-0.35)/0.60))^2*sin(3*180*(\x-0.35)/0.60))*\H})
      -- (\W, \H);
    \node[anchor=west, font=\footnotesize, black!80] at (0.68*\W, 0.54*\H) {gap $\asymp h^{1+\alpha}$};
    \draw[->, line width=0.75pt] (0,0) -- (\W+0.26,0) node[right, font=\small] {$u$};
    \draw[->, line width=0.75pt] (0,0) -- (0,\H+0.36) node[left, font=\small] {$q(u)$};
    \draw (\W, 0.07) -- (\W, -0.07) node[below, font=\footnotesize] {$1$};
    \draw (0.07, \H) -- (-0.07, \H) node[left, font=\footnotesize] {$1$};
    \node[below left, font=\footnotesize] at (0,0) {$0$};
  \end{scope}

  \begin{scope}[xshift=7.85cm, yshift=0cm]
    \fill[gapFill, opacity=0.90] (0.2696*\W, 0.5000*\H) rectangle (0.3512*\W, 0.5192*\H);
    \fill[compFill, opacity=0.90] (0.3512*\W, 0.5192*\H) rectangle (0.4568*\W, 0.5749*\H);
    \fill[gapFill, opacity=0.95] (0.4568*\W, 0.5749*\H) rectangle (0.5432*\W, 0.6751*\H);
    \fill[compFill, opacity=0.90] (0.5432*\W, 0.6751*\H) rectangle (0.6488*\W, 0.7308*\H);
    \fill[gapFill, opacity=0.90] (0.6488*\W, 0.7308*\H) rectangle (0.7304*\W, 0.7500*\H);
    \draw[black!55, line width=1.15pt] (0, 0.25*\H) -- (0.25*\W, 0.25*\H);
    \draw[black!45, dotted, line width=0.7pt] (0.25*\W, 0.25*\H) -- (0.25*\W, 0.50*\H);
    \draw[curvePlus, line width=1.25pt]
      (0.25*\W, 0.5000*\H) -- (0.2696*\W, 0.5000*\H)
      (0.2696*\W, 0.5192*\H) -- (0.4568*\W, 0.5192*\H)
      (0.4568*\W, 0.6751*\H) -- (0.6488*\W, 0.6751*\H)
      (0.6488*\W, 0.7500*\H) -- (\W, 0.7500*\H);
    \draw[curvePlus, dotted, line width=0.65pt]
      (0.2696*\W, 0.5000*\H) -- (0.2696*\W, 0.5192*\H)
      (0.4568*\W, 0.5192*\H) -- (0.4568*\W, 0.6751*\H)
      (0.6488*\W, 0.6751*\H) -- (0.6488*\W, 0.7500*\H);
    \draw[curveMinus, dashed, line width=1.25pt]
      (0.25*\W, 0.5000*\H) -- (0.3512*\W, 0.5000*\H)
      (0.3512*\W, 0.5749*\H) -- (0.5432*\W, 0.5749*\H)
      (0.5432*\W, 0.7308*\H) -- (0.7304*\W, 0.7308*\H)
      (0.7304*\W, 0.7500*\H) -- (\W, 0.7500*\H);
    \draw[curveMinus, dotted, line width=0.65pt]
      (0.3512*\W, 0.5000*\H) -- (0.3512*\W, 0.5749*\H)
      (0.5432*\W, 0.5749*\H) -- (0.5432*\W, 0.7308*\H)
      (0.7304*\W, 0.7308*\H) -- (0.7304*\W, 0.7500*\H);
    \draw[black!75, line width=0.6pt]
      (0.4568*\W, 0.44*\H) -- (0.4568*\W, 0.40*\H) -- (0.5432*\W, 0.40*\H) -- (0.5432*\W, 0.44*\H);
    \node[below=1.5pt, font=\footnotesize, black!80] at (0.50*\W, 0.40*\H) {width $2h$};
    \draw[->, line width=0.75pt] (0,0) -- (\W+0.26,0) node[right, font=\small] {$u$};
    \draw[->, line width=0.75pt] (0,0) -- (0,\H+0.36) node[left, font=\small] {$q(u)$};
    \draw (0.25*\W, 0.07) -- (0.25*\W, -0.07) node[below, font=\footnotesize] {$\tfrac{1}{4}$};
    \draw (0.50*\W, 0.07) -- (0.50*\W, -0.07) node[below, font=\footnotesize] {$\tfrac{1}{2}$};
    \draw (\W, 0.07) -- (\W, -0.07) node[below, font=\footnotesize] {$1$};
    \draw (0.07, 0.25*\H) -- (-0.07, 0.25*\H) node[left, font=\footnotesize] {$\tfrac{1}{4}$};
    \draw (0.07, 0.50*\H) -- (-0.07, 0.50*\H) node[left, font=\footnotesize] {$\tfrac{1}{2}$};
    \draw (0.07, 0.75*\H) -- (-0.07, 0.75*\H) node[left, font=\footnotesize] {$\tfrac{3}{4}$};
    \draw (0.07, \H) -- (-0.07, \H) node[left, font=\footnotesize] {$1$};
    \node[below left, font=\footnotesize] at (0,0) {$0$};
  \end{scope}

  \begin{scope}[yshift=-0.82cm]
    \draw[curvePlus, line width=1.3pt] (3.45, 0) -- (4.10, 0);
    \node[right, font=\small, text=curvePlus] at (4.16, 0) {$q_{\bar\mu_0}$ ($T\sim\pi_+$)};
    \draw[curveMinus, dashed, line width=1.3pt] (7.35, 0) -- (8.00, 0);
    \node[right, font=\small, text=curveMinus] at (8.06, 0) {$q_{\bar\mu_1}$ ($T\sim\pi_-$)};
  \end{scope}
\end{tikzpicture}
\caption[Lower-bound constructions: moment matching and barycenter separation]{Schematic illustration of the two lower-bound barycenter constructions (scales schematic; $h\propto a/N$). Top: discrete mixing laws $\pi_+$ (upward stems) and $\pi_-$ (downward stems) of $T$ on $[-a,a]$ matching all moments up to degree $N-1$. Bottom: resulting population barycenters $q_{\bar\mu_0}$ (solid) and $q_{\bar\mu_1}$ (dashed) on $[0,1]$, separated by opposite-phase oscillations of period $2h$ and amplitude $\asymp h^{1+\alpha}$ on $\mathcal D_\alpha(a_*,M_f)$ (left), and by a central cumulative gap of constant height across $(1/2-h,1/2+h)$ (width $2h$) compensated by smaller outer steps preserving $\int_0^1 q_{\bar\mu_0}=\int_0^1 q_{\bar\mu_1}$ on $\mathcal Q_{\mathrm{lib}}$ (right). Coupling $T$ to an auxiliary sign $S$ on a disjoint quantile region transfers the same separation to the covariance.}
\label{fig:lb-constructions}
\end{figure}
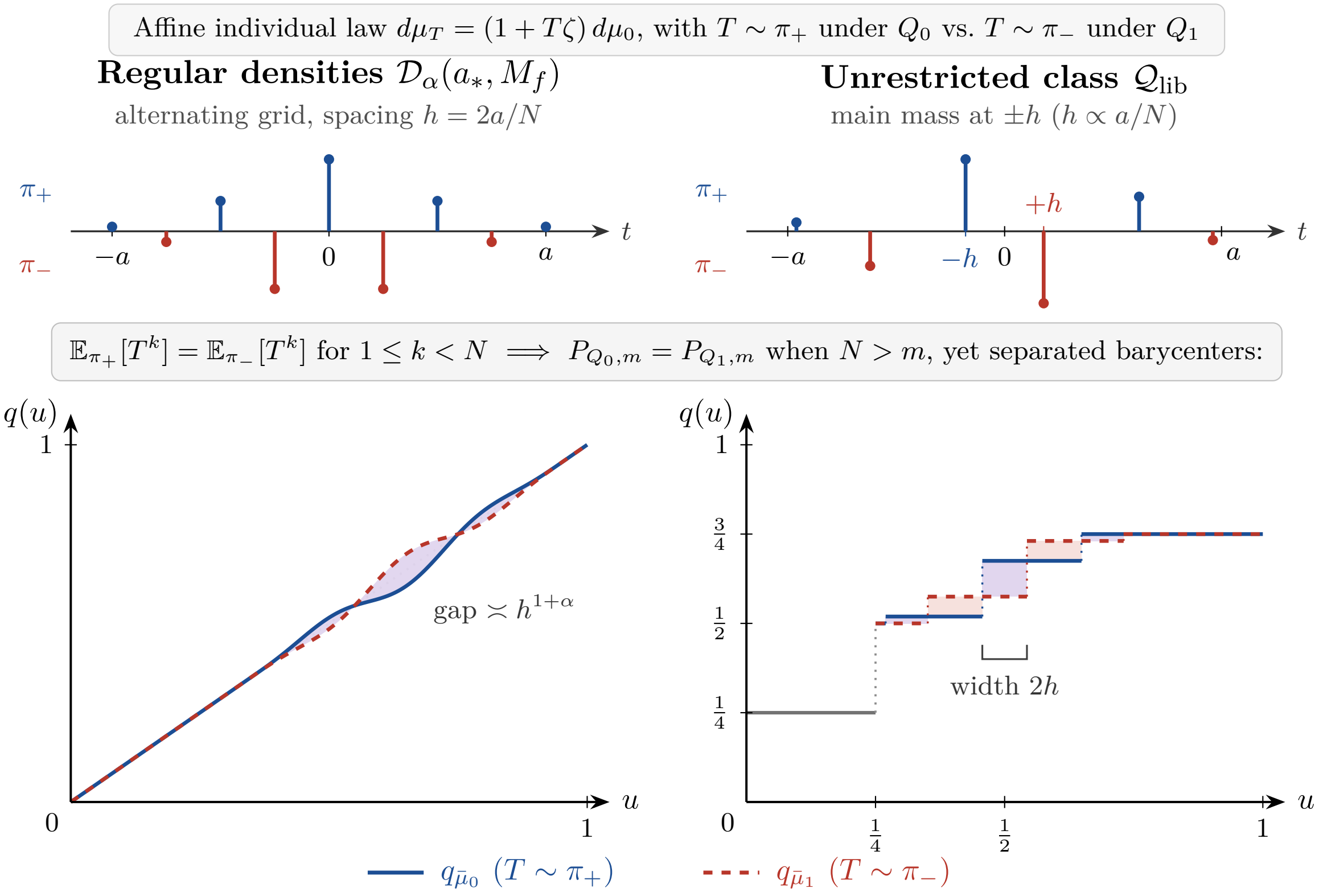

\begin{remark}[Role of nonlinearity: contrast with linear embeddings]
\label{rem:kme-contrast}
The sparse and intermediate regimes in Theorem~\ref{thm:minimax-rates} arise specifically because $\mu\mapsto q_\mu$ is nonlinear, so moment matching on $T$ can leave the observed block distributions identical or nearly indistinguishable while still separating the quantile targets. By contrast, for any integral linear embedding $\Phi(\mu)=\int\phi\,d\mu$ (such as a kernel mean embedding), $\Phi(\mu_{S,t})$ is affine in $t$ in every family \eqref{eq:prop-affine}, so matching the first two moments of $T$ conditional on $S$ eliminates any separation in both the mean and covariance. On the upper-bound side, while the bound of \citet{GBC2026} for the plug-in covariance contains an $m$-dependent reconstruction term, empirical integral embeddings are already conditionally unbiased; applying the half-block splitting of Section~\ref{sec:estimators} (as in \eqref{eq:cov-est}) cancels the within-individual sampling covariance and attains $O(n^{-1/2})$ expected Hilbert--Schmidt error uniformly for every $m\ge 2$ on any class with uniformly bounded fourth moments of the latent and empirical embeddings. Conversely, the two-point mixture argument of Proposition~\ref{prop:lb-n} (applied to any two admissible distributions with distinct embeddings) yields a matching $n^{-1/2}$ minimax lower bound on any such class containing those mixtures \citep[cf.][]{GBC2026}. Thus, unlike the quantile embedding (one-dimensional linearized optimal transport), integral linear embeddings under uniform fourth-moment control exhibit no fixed-$m$ or intermediate minimax barrier once $m\ge 2$.
\end{remark}

\paragraph{Parametric lower bounds and completion of Theorem~\ref{thm:minimax-rates}.}
The parametric term $n^{-1/2}$ persists even when the latent distributions $\mu_1,\ldots,\mu_n$ are observed directly; analogous $n^{-1/2}$ lower bounds, sharp in the dense regime, appear in \citet[Theorem~3.4]{BGKL2018} for the barycenter and \citet[Theorem~3.4]{GBC2026} for covariance embeddings.

\begin{proposition}[Parametric ($n^{-1/2}$) lower bounds]
\label{prop:lb-n}
For all $n\ge 2$ and $m\ge 1$,
\[
  \min\!\big\{R^{\mathrm{bar}}_{n,m}(\mathcal Q_{\mathrm{lib}}),\,R^{\mathrm{cov}}_{n,m}(\mathcal Q_{\mathrm{lib}})\big\}
  \gtrsim n^{-1/2},
\]
up to a universal constant, and for every $\alpha>0$, $0<a_*<1$, and $M_f>1$,
\[
  \min\!\big\{R^{\mathrm{bar}}_{n,m}(\mathcal D_\alpha(a_*,M_f)),\,R^{\mathrm{cov}}_{n,m}(\mathcal D_\alpha(a_*,M_f))\big\}
  \gtrsim_{\alpha,a_*,M_f} n^{-1/2}.
\]
\end{proposition}

Proved in Appendix~\ref{sec:proofs-lower} by comparing two two-point mixtures whose mixing weights differ by order $n^{-1/2}$, Proposition~\ref{prop:lb-n} combines with Propositions~\ref{prop:lb-regular} and \ref{prop:lb-unrestricted} to lower bound the sum of the three rate terms up to a constant factor. Together with Corollary~\ref{cor:upper-bounds} and Appendix~\ref{sec:proofs-upper}, this completes the proof of Theorem~\ref{thm:minimax-rates}.

\section{Discussion}
\label{sec:discussion}

Our results give a complete non-asymptotic minimax description of two-level sampling of random distributions on $I=[0,1]$, uniformly in the number $n$ of individuals and the block size $m$, for both the Wasserstein barycenter $q_{\bar\mu}$ and the full quantile covariance kernel $C_Q$. Across both the unrestricted class $\mathcal Q_{\mathrm{lib}}$ and the regular classes $\mathcal D_\alpha(a_*,M_f)$, the minimax rates in Theorem~\ref{thm:minimax-rates} share a single structure: up to constant factors, both risks equal $n^{-1/2}$ plus the worst-case $L^2(I)$ error of best polynomial approximation over the quantile functions of the class at a degree of order $\min\{m,\{m\log(2n)\}^{1/2}\}$ (which scales as $k^{-1/2}$ at degree $k$ for bounded nondecreasing functions and as $k^{-(1+\alpha)}$ for $C^{1+\alpha}(I)$ quantile functions). Nonidentifiability at fixed block size caps the accessible polynomial degree at order $m$, while inverting the smoothing induced by the order statistics amplifies estimation noise exponentially in $k^2/m$ at degree $k$, capping the usable degree at order $\{m\log(2n)\}^{1/2}$. Across all three regimes, estimating the full covariance kernel $C_Q$ achieves the same minimax rate as the barycenter: on the upper-bound side, half-block splitting removes the shared within-individual sampling covariance without losing unbiasedness of the projected coordinates; on the lower-bound side, sign coupling alters the dependence between quantile levels without changing the barycenter (or even the marginal distribution of $q_\mu(u)$ at any level $u$), subjecting both targets to the same moment-matching barrier.

This structure highlights a central consequence of the nonlinearity of the quantile map $\mu\mapsto q_\mu$, which acts in two closely related ways. First, unlike classical functional data observed at $m$ known random design points \citep{CaiYuan2011} (or linear summaries of a distribution), pooling observations across individuals under two-level sampling identifies the mixture distribution $\int\mu\,Q(d\mu)$, whose quantile function generally differs from $q_{\bar\mu}$. Second, as shown in Remark~\ref{rem:kme-contrast}, the sparse and intermediate barriers do not arise from two-level sampling alone, since linear embeddings such as kernel mean embeddings with a bounded kernel already achieve the $n^{-1/2}$ rate for both mean and covariance as soon as $m\ge 2$. Together, these two viewpoints show that choosing between quantiles and linear embeddings is not merely a matter of geometric interpretation: it balances interpretability in quantile coordinates against statistical sensitivity to the block size $m$.

Three natural directions remain open for future work.
\begin{itemize}
  \item \emph{Adaptive choice of the projection dimension.} Our estimators select the dimension of the projection space (equivalently, the degree $K$) using knowledge of the class and of the smoothness parameter $\alpha$. Developing practical, data-driven selection rules (for instance via Lepski-type balancing; see also \citealp{LK2026}) that adapt automatically across both the unrestricted and regular classes without prior knowledge of $\alpha$ is a natural next step.
  \item \emph{Downstream spectral inference (quantile FPCA).} For any fixed simple eigenvalue of $C_Q$ with a uniformly positive spectral gap, the perturbation inequality of \citet[Lemma~4.3]{Bosq2000} (applied to $\widehat C_{Q,K}$, or its positive-semidefinite projection) yields an upper bound of the same order for the expected $L^2$ error of the corresponding eigenfunction, up to sign. Establishing matching minimax lower bounds for eigenfunctions (in particular capturing the sharp dependence on the spectral gap and on the eigenfunction rank) remains open; under comparable spectral-gap conditions, one could combine our two-hypothesis moment-matching constructions with small rotations within a common two-dimensional invariant subspace spanned by eigenfunctions with distinct eigenvalues, in the spirit of \citet{BPRR2026}.
  \item \emph{Beyond compact one-dimensional support and bounded-away densities.} Even on a compact interval, relaxing the uniform lower bound $f_\mu\ge a_*$ allows densities that vanish at the boundary of their support, causing $q_\mu'$ to blow up near $0$ and $1$. This occurs, for instance, when comparing two geometric objects via their pairwise distance distributions \citep{WPTM2024}. Considering a similar setting with $n$ random objects instead of two, where $m$ independent pairs of points are subsampled from each object (e.g., to avoid the quadratic cost of computing all pairwise distances on large objects), leads directly to our two-level sampling framework. Similarly, lifting the compact-support assumption on $\mathbb R$ introduces additional challenges in controlling extreme order statistics and approximating potentially unbounded quantile functions near the endpoints of $(0,1)$. In dimension $d\ge 2$, optimal transport maps from a common reference generally fail to preserve pairwise Wasserstein distances in $L^2$; extending the debiased projection construction and deriving dimension-dependent minimax rates therefore raise distinct geometric and statistical challenges.
\end{itemize}

\section*{Development of the results and\\ Human-AI collaboration statement}

This work originated in spring~2026 from noticing a structural link between the two-term (estimation and approximation) upper bound of \citet{GBC2026} and the lower-bound mechanisms for discretely observed functional data in \citet{BPRR2026}. Building on this connection, our first result was a minimax lower bound of order $m^{-b}$ for the $m$-dependent term. Seeking a matching upper bound then revealed that direct empirical reconstruction is biased and led us to target polynomial approximations of the quantile functions instead; a first upper bound in the unrestricted setting, obtained via Bernstein-basis projections and Jackson-type approximation, featured an additional intermediate term of order $\{m\log(2n)\}^{-1/4}$ whose inevitability was initially unclear. During these initial steps, ChatGPT~5.5 was used mainly for literature search; AI assistance with the mathematical proofs began at the next stage: starting from our fixed-$m$ lower-bound construction, we proposed relaxing exact moment matching to nearly equal moments to test whether it could yield a matching lower bound, and worked jointly with GPT~5.6 to verify and adapt the construction to the intermediate regime. The resulting understanding of the unrestricted problem then clarified the underlying operator to be inverted and pointed naturally to the shifted Legendre basis in place of Bernstein polynomials; once this structure was identified, GPT~6.2 was used to assist with the technical derivations needed to extend our results to Legendre projections and to the regular density classes.

At the writing stage, GPT~6.3 and Claude~Fable~5.2 were used for critical reading, language polishing, and assistance with the figures. Throughout the project, however, substantial human effort was devoted to checking every proof, statement, and reference, and to writing an article by humans for humans (conveying our own perspective on the statistical mechanisms at play and presenting the arguments in a deliberately progressive and readable manner). We hope this goal has been achieved, and we assume full responsibility for all contents of the paper.

\section*{Acknowledgments}

The authors acknowledge the support of the French Agence Nationale de la Recherche (ANR) under reference ANR-24-CE40-2439 (FUNMathStat project).

\begingroup
\small
\setlength{\bibsep}{3.5pt plus 0.5pt}
\raggedright
\bibliographystyle{plainnat}
\bibliography{references}
\endgroup

\clearpage
\appendix
\section{Proofs for Section~\ref{sec:estimators}}
\label{sec:proofs-upper}

This appendix contains the proofs deferred from Section~\ref{sec:estimators}, together with the technical lemmas on regularity, approximation, order-statistic variance, and degree selection used to derive Corollary~\ref{cor:upper-bounds}.

\subsection{Bernstein--Durrmeyer spectrum and combinatorial weights}
\label{sec:spectral-proofs}

For $M\ge 1$ and $1\le l\le M$, recall the beta densities $\beta_{l,M}(u)=M\binom{M-1}{l-1}u^{l-1}(1-u)^{M-l}$ ($\beta_{1,1}=1$), the rank-mean identity for a sample $\mathbf Z=(Z_1,\ldots,Z_M)$ of $M$ i.i.d.\ observations from $\mu\in\mathcal P(I)$,
\begin{equation*}
  \mathbb E\big[Z_{(l)}\mid\mu\big]
  = \int_0^1 q_\mu(u)\,\beta_{l,M}(u)\,du
  = \langle q_\mu,\beta_{l,M}\rangle,
  \qquad 1\le l\le M,
  \tag{\ref*{eq:order-stat-mean}}
\end{equation*}
and the Bernstein--Durrmeyer operator $A_M\colon L^2(I)\to L^2(I)$ of degree $M-1$,
\begin{equation*}
  A_M f = \frac{1}{M}\sum_{l=1}^M \langle f,\beta_{l,M}\rangle\,\beta_{l,M}.
  \tag{\ref*{eq:bernstein-durrmeyer}}
\end{equation*}

\begin{restated}{Lemma}{lem:spectrum-AM}{Spectrum of $A_M$; \citealp[Theorem~III.3]{Derriennic1981}}
Let $P_j$ be the $j$-th Legendre polynomial normalized by $P_j(1)=1$, and set
\[
  \varphi_j(u) = \sqrt{2j+1}\,P_j(2u-1), \qquad j\ge 0.
\]
Then $\{\varphi_j\}_{j\ge 0}$ is an orthonormal basis of $L^2(I)$ and, for $0\le j\le M-1$,
\begin{equation*}
  A_M\varphi_j = \lambda_{j,M}\varphi_j,
  \qquad
  \lambda_{j,M} = \prod_{a=1}^j \frac{M-a}{M+a}
  \quad (\lambda_{0,M}=1),
  \tag{\ref*{eq:spectrum-AM}}
\end{equation*}
while $A_M\varphi_j=0$ for $j\ge M$. The eigenvalues $\lambda_{j,M}$ are strictly positive and strictly decreasing for $0\le j\le M-1$.
\end{restated}

\begin{proof}[Proof of Lemma~\ref{lem:spectrum-AM}]
Writing $B_{r,N}(u)=\binom{N}{r}u^r(1-u)^{N-r}$, the operator \eqref{eq:bernstein-durrmeyer} takes the form
\[
  (A_M f)(u) = M\sum_{r=0}^{M-1} B_{r,M-1}(u)\int_0^1 B_{r,M-1}(t)f(t)\,dt,
\]
which is the Bernstein--Durrmeyer operator of degree $M-1$ \citep{Derriennic1981}. We verify the eigenstructure directly. For $0\le j\le M-1$ and $1\le l\le M$, the beta integral gives
\[
  \langle t^j,\beta_{l,M}\rangle
  = \frac{M!}{(l-1)!(M-l)!}\frac{(l+j-1)!(M-l)!}{(M+j)!}
  = \frac{l(l+1)\cdots(l+j-1)}{(M+1)(M+2)\cdots(M+j)},
\]
where empty products equal $1$. Setting $r=l-1$ and letting $S\sim\mathrm{Bin}(M-1,u)$, we have $\beta_{r+1,M}(u)=M\,\mathbb P(S=r)$, hence
\[
  (A_M t^j)(u)
  = \frac{\mathbb E\big[(S+1)(S+2)\cdots(S+j)\big]}{(M+1)(M+2)\cdots(M+j)}.
\]
Expanding $(S+1)\cdots(S+j)$ in the falling-factorial basis $S(S-1)\cdots(S-k+1)$ yields a leading term $S(S-1)\cdots(S-j+1)$ with coefficient $1$, plus lower-degree falling factorials. Using the binomial factorial moments $\mathbb E[S(S-1)\cdots(S-k+1)]=(M-1)\cdots(M-k)u^k$, we see that $A_M(t^j)$ is a polynomial of degree $j$ whose leading coefficient is
\[
  \frac{(M-1)(M-2)\cdots(M-j)}{(M+1)(M+2)\cdots(M+j)}
  = \prod_{a=1}^j \frac{M-a}{M+a} = \lambda_{j,M}.
\]
Thus $A_M$ preserves $V_j$ for each $0\le j\le M-1$ and scales its leading coefficient by $\lambda_{j,M}$. Moreover, $A_M$ is self-adjoint since
\[
  \langle f,A_M g\rangle
  = \frac{1}{M}\sum_{l=1}^M \langle f,\beta_{l,M}\rangle\langle g,\beta_{l,M}\rangle.
\]
Hence, for every $k<j$, we have $\langle A_M\varphi_j,\varphi_k\rangle = \langle\varphi_j,A_M\varphi_k\rangle = 0$ because $A_M\varphi_k\in V_k\perp\varphi_j$. Since $A_M\varphi_j\in V_j$, it follows that $A_M\varphi_j=\lambda_{j,M}\varphi_j$.

For $0\le j\le M-2$, the ratio $\lambda_{j+1,M}/\lambda_{j,M}=(M-j-1)/(M+j+1)$ lies in $(0,1)$, so the eigenvalues are strictly positive and strictly decreasing. Finally, for $j\ge M$, orthogonality gives $\langle\varphi_j,\beta_{l,M}\rangle=0$ for all $1\le l\le M$, so $A_M\varphi_j=0$.
\end{proof}

\begin{lemma}[Bound on the inverse eigenvalues of $A_M$]
\label{lem:inverse-spectrum}
For every $M\ge 2$ and $1\le K\le\lfloor M/2\rfloor$, the eigenvalue in \eqref{eq:spectrum-AM} satisfies $\lambda_{K,M}^{-1}\le\exp(4K^2/M)$.
\end{lemma}

\begin{proof}
For $0\le x\le 1/2$, we have $\log((1+x)/(1-x))=\int_0^x 2/(1-t^2)\,dt\le 4x$. Applying this inequality with $x=a/M$ to each factor in \eqref{eq:spectrum-AM} gives
\[
  \log\lambda_{K,M}^{-1}
  = \sum_{a=1}^K \log\frac{1+a/M}{1-a/M}
  \le \frac{4}{M}\sum_{a=1}^K a
  = \frac{2K(K+1)}{M}
  \le \frac{4K^2}{M}. \qedhere
\]
\end{proof}

Recall the spectral weights ($0\le j\le M-1$, $1\le l\le M$)
\begin{equation*}
  w_{jl}^{(M)} = \frac{\langle \varphi_j,\beta_{l,M}\rangle}{M\lambda_{j,M}},
  \tag{\ref*{eq:spectral-weights}}
\end{equation*}
and the quadrature-free combinatorial expression of Remark~\ref{rem:comb-weights},
\begin{equation*}
  w_{jl}^{(M)}
  = \frac{\sqrt{2j+1}}{(j+1)\binom{M}{j+1}}
    \sum_{a=0}^j (-1)^{j-a}\binom{j}{a}\binom{l-1}{a}\binom{M-l}{j-a},
  \tag{\ref*{eq:comb-weights}}
\end{equation*}
with the convention that invalid binomial coefficients vanish.

\begin{proof}[Proof of the combinatorial weight formula \eqref{eq:comb-weights} in Remark~\ref{rem:comb-weights}]
Fix $0\le j\le M-1$. For a subsample of size $j+1$, define the symmetric kernel
\[
  h_j(x_1,\ldots,x_{j+1})
  = \frac{\sqrt{2j+1}}{j+1}\sum_{a=0}^j (-1)^{j-a}\binom{j}{a}x_{(a+1)}.
\]
For $X_1,\ldots,X_{j+1}\overset{\mathrm{i.i.d.}}{\sim}\mu\in\mathcal P(I)$, applying \eqref{eq:order-stat-mean} with sample size $j+1$ gives
\[
  \mathbb E_\mu\big[h_j(X_1,\ldots,X_{j+1})\big]
  = \int_0^1 q_\mu(u)\,\sqrt{2j+1}\sum_{a=0}^j (-1)^{j-a}\binom{j}{a}^2 u^a(1-u)^{j-a}\,du.
\]
By Rodrigues' formula $P_j(2u-1)=\frac{1}{j!}\frac{d^j}{du^j}[u^j(u-1)^j]$ and the Leibniz rule,
\[
  P_j(2u-1)
  = \frac{1}{j!}\sum_{a=0}^j \binom{j}{a}\frac{d^{j-a}}{du^{j-a}}(u^j)\,\frac{d^a}{du^a}\big((u-1)^j\big)
  = \sum_{a=0}^j (-1)^{j-a}\binom{j}{a}^2 u^a(1-u)^{j-a},
\]
so $\mathbb E_\mu[h_j(X_1,\ldots,X_{j+1})]=\langle q_\mu,\varphi_j\rangle$ for every $\mu\in\mathcal P(I)$, including distributions with atoms.

Averaging $h_j$ over all $\binom{M}{j+1}$ subsets of $\mathbf Z=(Z_1,\ldots,Z_M)$ of size $j+1$ gives a U-statistic $U_j(\mathbf Z)$ satisfying $\mathbb E[U_j(\mathbf Z)\mid\mu]=\langle q_\mu,\varphi_j\rangle$. Counting subsets of size $j+1$ in which $Z_{(l)}$ occupies rank $a+1$ (choosing $a$ observations among the $l-1$ preceding indices and $j-a$ among the $M-l$ following indices, breaking ties by index) shows that
\[
  U_j(\mathbf Z) = \sum_{l=1}^M \tilde w_{jl}^{(M)} Z_{(l)},
\]
where $\tilde w_{jl}^{(M)}$ denotes the right-hand side of \eqref{eq:comb-weights}.

By \eqref{eq:order-stat-mean} and \eqref{eq:spectral-weights}, the polynomials $\sum_{l=1}^M \tilde w_{jl}^{(M)}\beta_{l,M}$ and $\sum_{l=1}^M w_{jl}^{(M)}\beta_{l,M}$ in $V_{M-1}$ have the same integral against $q_\mu$ for every $\mu\in\mathcal P(I)$. Evaluating on Bernoulli distributions $\mu_t=t\delta_0+(1-t)\delta_1$ ($q_{\mu_t}=\mathbf 1_{(t,1]}$, $t\in(0,1)$) implies that these two polynomials coincide identically. Since $\{\beta_{l,M}\}_{l=1}^M$ is a basis of $V_{M-1}$, we obtain $\tilde w_{jl}^{(M)}=w_{jl}^{(M)}$ for all $l$.
\end{proof}

\subsection{Proof of the fixed-degree risk bounds}

We first record a standard finite-sample bound for the empirical covariance of bounded curves.

\begin{lemma}[Empirical covariance of bounded curves]
\label{lem:emp-cov-bounded}
Let $Y_1,\ldots,Y_n$ be i.i.d.\ random elements in $L^2(I)$ with $\|Y_i\|_2\le 1$ almost surely, covariance kernel $C_Y=\mathrm{Cov}(Y_1)$, and sample mean $\bar Y=n^{-1}\sum_{i=1}^n Y_i$. Then, for all $n\ge 2$,
\[
  \mathbb E\left[\left\|\frac{1}{n-1}\sum_{i=1}^n (Y_i-\bar Y)^{\otimes 2} - C_Y\right\|_2\right]
  \lesssim n^{-1/2},
\]
up to a universal constant.
\end{lemma}

\begin{proof}
Set $a=\mathbb E[Y_1]$, $A=\mathbb E[Y_1^{\otimes 2}]$, and $A_n=n^{-1}\sum_{i=1}^n Y_i^{\otimes 2}$. Since $\|Y_1\|_2\le 1$, we have $\|Y_1^{\otimes 2}\|_2=\|Y_1\|_2^2\le 1$, $\|a\|_2\le 1$, $\|\bar Y\|_2\le 1$, and $\|C_Y\|_2\le\mathbb E\|Y_1-a\|_2^2\le 1$. By independence and centering,
\[
  \mathbb E\|A_n-A\|_2^2 = \frac{1}{n}\mathbb E\|Y_1^{\otimes 2}-A\|_2^2 \le \frac{1}{n},
  \qquad
  \mathbb E\|\bar Y-a\|_2^2 = \frac{1}{n}\mathbb E\|Y_1-a\|_2^2 \le \frac{1}{n}.
\]
Using $\bar Y^{\otimes 2}-a^{\otimes 2}=(\bar Y-a)\otimes\bar Y + a\otimes(\bar Y-a)$, we obtain $\|\bar Y^{\otimes 2}-a^{\otimes 2}\|_2\le 2\|\bar Y-a\|_2$.

Because the empirical covariance equals $\frac{n}{n-1}(A_n-\bar Y^{\otimes 2})$ and $C_Y=A-a^{\otimes 2}$, we can write
\[
  \frac{1}{n-1}\sum_{i=1}^n (Y_i-\bar Y)^{\otimes 2} - C_Y
  = \frac{n}{n-1}(A_n-A) + \frac{n}{n-1}(a^{\otimes 2}-\bar Y^{\otimes 2}) + \frac{1}{n-1}C_Y.
\]
Taking expectations, applying the triangle inequality and Cauchy--Schwarz gives an upper bound of $\frac{3n}{(n-1)\sqrt n}+\frac{1}{n-1}\lesssim n^{-1/2}$ for all $n\ge 2$.
\end{proof}

Recall from Section~\ref{sec:estimators} the generic projected curve estimator $\widehat q_{\mathbf Z,K}=\sum_{j=0}^K(\sum_{l=1}^M w_{jl}^{(M)}Z_{(l)})\varphi_j$ \eqref{eq:proj-curve-est}, the barycenter estimator
\begin{equation*}
  \widehat q_{\bar\mu,K} = \frac{1}{n}\sum_{i=1}^n \widehat q_{\mathbf X_i,K},
  \tag{\ref*{eq:bary-est}}
\end{equation*}
and, for $m\ge 4$ with each block split by observation index into disjoint halves $\mathbf X_i^{(1)},\mathbf X_i^{(2)}$ of size $\lfloor m/2\rfloor$ and half-block means $\widehat q_{\bar\mu,K}^{(s)}=n^{-1}\sum_{j=1}^n \widehat q_{\mathbf X_j^{(s)},K}$, the symmetrized cross-Legendre covariance estimator
\begin{equation*}
  \begin{aligned}
    \widehat C_{Q,K} = \frac{1}{2(n-1)}\sum_{i=1}^n \Big[
      &\big(\widehat q_{\mathbf X_i^{(1)},K}-\widehat q_{\bar\mu,K}^{(1)}\big)
       \otimes\big(\widehat q_{\mathbf X_i^{(2)},K}-\widehat q_{\bar\mu,K}^{(2)}\big)\\
    {}+{} &\big(\widehat q_{\mathbf X_i^{(2)},K}-\widehat q_{\bar\mu,K}^{(2)}\big)
       \otimes\big(\widehat q_{\mathbf X_i^{(1)},K}-\widehat q_{\bar\mu,K}^{(1)}\big)\Big].
  \end{aligned}
  \tag{\ref*{eq:cov-est}}
\end{equation*}

\begin{restated}{Proposition}{prop:fixed-K-risk}{Fixed-degree risk bounds}
Let $Q\in\mathcal Q_{\mathrm{lib}}$ and $n\ge 2$. For an integer $M\ge 2$, suppose $v_M\ge 0$ is a deterministic constant satisfying
\begin{equation*}
  \frac{1}{M}\sum_{l=1}^M \mathrm{Var}\big(Z_{(l)}\mid\mu\big) \le v_M
  \qquad Q\text{-almost surely},
  \tag{\ref*{eq:rank-var-cond}}
\end{equation*}
where, conditionally on $\mu$, the entries of $\mathbf Z=(Z_1,\ldots,Z_M)$ are i.i.d.\ with distribution $\mu$.
\begin{enumerate}
  \item For $m\ge 2$ and $1\le K\le\lfloor m/2\rfloor$, taking $M=m$ in \eqref{eq:rank-var-cond}, the barycenter estimator \eqref{eq:bary-est} satisfies
  \begin{equation*}
    \mathbb E_Q\big[\|\widehat q_{\bar\mu,K} - q_{\bar\mu}\|_2\big]
    \le \|(I_d-\Pi_K)q_{\bar\mu}\|_2 + \frac{1}{\sqrt n}\left(1 + v_m e^{4K^2/m}\right)^{1/2}.
    \tag{\ref*{eq:fixed-K-bary}}
  \end{equation*}
  \item For $m\ge 4$ even and $1\le K\le\lfloor m/4\rfloor$, taking $M=m/2$ in \eqref{eq:rank-var-cond}, the cross-Legendre covariance estimator \eqref{eq:cov-est} satisfies
  \begin{equation*}
    \mathbb E_Q\big[\|\widehat C_{Q,K} - C_Q\|_2\big]
    \lesssim \|C_Q - C_{Q,K}\|_2 + \frac{1}{\sqrt n}\left(1 + v_{m/2} e^{8K^2/m}\right),
    \tag{\ref*{eq:fixed-K-cov}}
  \end{equation*}
  up to a universal constant.
\end{enumerate}
\end{restated}

\begin{proof}[Proof of Proposition~\ref{prop:fixed-K-risk}]
We begin with the common coordinate-error bound. For any $M\ge 2$, $1\le K\le\lfloor M/2\rfloor$, and a sample $\mathbf Z=(Z_1,\ldots,Z_M)$ of $M$ i.i.d.\ observations from $\mu$, set $\varepsilon_{\mathbf Z}=\widehat q_{\mathbf Z,K}-\Pi_K q_\mu$ and let $W=(w_{jl}^{(M)})_{0\le j\le K,\,1\le l\le M}$ be the weight matrix from \eqref{eq:spectral-weights}. By \eqref{eq:bernstein-durrmeyer} and Lemma~\ref{lem:spectrum-AM},
\[
  \begin{aligned}
    (WW^\top)_{jk}
    &= \frac{1}{M^2\lambda_{j,M}\lambda_{k,M}}\sum_{l=1}^M \langle\varphi_j,\beta_{l,M}\rangle\langle\varphi_k,\beta_{l,M}\rangle\\
    &= \frac{1}{M\lambda_{j,M}\lambda_{k,M}}\langle\varphi_j,A_M\varphi_k\rangle
     = \frac{1}{M\lambda_{j,M}}\mathbf 1_{\{j=k\}}.
  \end{aligned}
\]
Because the eigenvalues $\lambda_{j,M}$ decrease with $j$, the operator norm of $W$ satisfies $\|W\|_{\mathrm{op}}^2=(M\lambda_{K,M})^{-1}$. Letting $\delta_{\mathbf Z}\in\mathbb R^M$ be the centered order-statistic vector with coordinates $Z_{(l)}-\mathbb E[Z_{(l)}\mid\mu]$, orthonormality of $\{\varphi_j\}$ yields
\[
  \|\varepsilon_{\mathbf Z}\|_2^2
  = \|W\delta_{\mathbf Z}\|_{\mathbb R^{K+1}}^2
  \le \frac{1}{M\lambda_{K,M}}\|\delta_{\mathbf Z}\|_{\mathbb R^M}^2.
\]
Taking conditional expectation given $\mu$ and applying \eqref{eq:rank-var-cond} gives
\begin{equation}
  \mathbb E\big[\|\varepsilon_{\mathbf Z}\|_2^2\mid\mu\big]
  \le \frac{v_M}{\lambda_{K,M}}
  \qquad Q\text{-almost surely}.
  \label{eq:coord-err-bound}
\end{equation}

\emph{Part 1 (barycenter).}
Apply \eqref{eq:coord-err-bound} with $M=m$ to each full block $\mathbf X_i$, writing $\varepsilon_i=\widehat q_{\mathbf X_i,K}-\Pi_K q_i$. Since $\mathbb E[\varepsilon_i\mid\mu_i]=0$ and individuals are independent, the projection bias $(\Pi_K-I_d)q_{\bar\mu}$, the between-individual fluctuation $n^{-1}\sum_{i=1}^n \Pi_K(q_i-q_{\bar\mu})$, and the within-individual noise $n^{-1}\sum_{i=1}^n \varepsilon_i$ are mutually orthogonal in expectation, giving
\[
  \mathbb E_Q\big[\|\widehat q_{\bar\mu,K} - q_{\bar\mu}\|_2^2\big]
  = \|(I_d-\Pi_K)q_{\bar\mu}\|_2^2
    + \frac{1}{n}\mathbb E_Q\big[\|\Pi_K(q_1-q_{\bar\mu})\|_2^2\big]
    + \frac{1}{n}\mathbb E_Q\big[\|\varepsilon_1\|_2^2\big].
\]
Since $\|\Pi_K(q_1-q_{\bar\mu})\|_2\le \|q_1-q_{\bar\mu}\|_2\le 1$, substituting \eqref{eq:coord-err-bound}, taking square roots (via Cauchy--Schwarz and $\sqrt{a+b}\le\sqrt a+\sqrt b$), and applying Lemma~\ref{lem:inverse-spectrum} yields \eqref{eq:fixed-K-bary}.

\emph{Part 2 (covariance).}
Let $m\ge 4$ be even, $M=m/2$, and $1\le K\le\lfloor m/4\rfloor=\lfloor M/2\rfloor$. Write $\tilde q_i=\Pi_K q_i$ and $\bar{\tilde q}=\widehat q^{\mathrm{or}}_{\bar\mu,K}=n^{-1}\sum_{i=1}^n\tilde q_i$, and recall the oracle empirical covariance $\widehat C^{\mathrm{or}}_{Q,K}=(n-1)^{-1}\sum_{i=1}^n(\tilde q_i-\bar{\tilde q})^{\otimes 2}$ from \eqref{eq:error-decomp-cov}. By the triangle inequality,
\begin{equation}
  \mathbb E_Q\big[\|\widehat C_{Q,K} - C_Q\|_2\big]
  \le \|C_Q - C_{Q,K}\|_2
    + \mathbb E_Q\big[\|\widehat C^{\mathrm{or}}_{Q,K} - C_{Q,K}\|_2\big]
    + \mathbb E_Q\big[\|\widehat C_{Q,K} - \widehat C^{\mathrm{or}}_{Q,K}\|_2\big].
  \label{eq:cov-tri}
\end{equation}
Since $\Pi_K$ is a contraction, $\|\tilde q_i\|_2\le\|q_i\|_2\le 1$, so Lemma~\ref{lem:emp-cov-bounded} gives $\mathbb E_Q[\|\widehat C^{\mathrm{or}}_{Q,K}-C_{Q,K}\|_2]\lesssim n^{-1/2}$.

To bound the last term in \eqref{eq:cov-tri}, set $\varepsilon_i^{(s)}=\widehat q_{\mathbf X_i^{(s)},K}-\tilde q_i$ and $\bar\varepsilon^{(s)}=n^{-1}\sum_{i=1}^n\varepsilon_i^{(s)}$ for $s\in\{1,2\}$. By \eqref{eq:coord-err-bound},
\[
  \mathbb E\big[\|\varepsilon_i^{(s)}\|_2^2\mid\mu_i\big]
  \le \sigma_{m,K}^2 := \frac{v_{m/2}}{\lambda_{K,m/2}}.
\]
Writing each centered half-block estimate in \eqref{eq:cov-est} as $(\tilde q_i-\bar{\tilde q})+(\varepsilon_i^{(s)}-\bar\varepsilon^{(s)})$, the identity $\sum_{i=1}^n(\tilde q_i-\bar{\tilde q})=0$ cancels $\bar\varepsilon^{(s)}$ in the mixed terms, while the pure-error sum rewrites as
\[
  \sum_{i=1}^n\big(\varepsilon_i^{(1)}-\bar\varepsilon^{(1)}\big)\otimes\big(\varepsilon_i^{(2)}-\bar\varepsilon^{(2)}\big)
  = \sum_{i=1}^n\varepsilon_i^{(1)}\otimes\varepsilon_i^{(2)} - n\,\bar\varepsilon^{(1)}\otimes\bar\varepsilon^{(2)}.
\]
Since symmetrization does not increase the $L^2(I^2)$ norm, the triangle inequality yields
\begin{equation}
  \begin{aligned}
    \|\widehat C_{Q,K} - \widehat C^{\mathrm{or}}_{Q,K}\|_2
    &\le \sum_{s=1}^2 \left\|\frac{1}{n-1}\sum_{i=1}^n (\tilde q_i-\bar{\tilde q})\otimes\varepsilon_i^{(s)}\right\|_2 \\
    &\quad + \left\|\frac{1}{n-1}\sum_{i=1}^n \varepsilon_i^{(1)}\otimes\varepsilon_i^{(2)}\right\|_2
      + \frac{n}{n-1}\|\bar\varepsilon^{(1)}\|_2\|\bar\varepsilon^{(2)}\|_2.
  \end{aligned}
  \label{eq:cov-noise-decomp}
\end{equation}
We bound each term in \eqref{eq:cov-noise-decomp} conditionally on $\mu_1,\ldots,\mu_n$:
\begin{itemize}
  \item \emph{Mixed terms.} Conditionally on $\mu_1,\ldots,\mu_n$, the errors $\varepsilon_1^{(s)},\ldots,\varepsilon_n^{(s)}$ are independent and centered, so cross terms vanish and
  \[
    \mathbb E\left[\left\|\frac{1}{n-1}\sum_{i=1}^n (\tilde q_i-\bar{\tilde q})\otimes\varepsilon_i^{(s)}\right\|_2^2 \;\middle|\; \mu_1,\ldots,\mu_n\right]
    \le \frac{\sigma_{m,K}^2}{(n-1)^2}\sum_{i=1}^n \|\tilde q_i-\bar{\tilde q}\|_2^2
    \le \frac{n\sigma_{m,K}^2}{(n-1)^2},
  \]
  using $\sum_{i=1}^n\|\tilde q_i-\bar{\tilde q}\|_2^2\le\sum_{i=1}^n\|\tilde q_i\|_2^2\le n$. Cauchy--Schwarz yields an expected norm of at most $\sqrt n\,\sigma_{m,K}/(n-1)$.
  \item \emph{Cross-error sum.} By conditional independence of $\mathbf X_i^{(1)}$ and $\mathbf X_i^{(2)}$ given $\mu_i$, we have $\mathbb E[\varepsilon_i^{(1)}\otimes\varepsilon_i^{(2)}\mid\mu_i]=0$ and
  \[
    \mathbb E\big[\|\varepsilon_i^{(1)}\otimes\varepsilon_i^{(2)}\|_2^2\mid\mu_i\big]
    = \mathbb E\big[\|\varepsilon_i^{(1)}\|_2^2\mid\mu_i\big]\,\mathbb E\big[\|\varepsilon_i^{(2)}\|_2^2\mid\mu_i\big]
    \le \sigma_{m,K}^4.
  \]
  Independence across individuals therefore gives
  \[
    \mathbb E_Q\left[\left\|\frac{1}{n-1}\sum_{i=1}^n \varepsilon_i^{(1)}\otimes\varepsilon_i^{(2)}\right\|_2\right]
    \le \frac{\sqrt n}{n-1}\sigma_{m,K}^2.
  \]
  \item \emph{Product of averages.} Independence and centering across individuals give $\mathbb E_Q[\|\bar\varepsilon^{(s)}\|_2^2]\le \sigma_{m,K}^2/n$, so Cauchy--Schwarz yields
  \[
    \frac{n}{n-1}\mathbb E_Q\big[\|\bar\varepsilon^{(1)}\|_2\|\bar\varepsilon^{(2)}\|_2\big]
    \le \frac{\sigma_{m,K}^2}{n-1}.
  \]
\end{itemize}
Combining these bounds in \eqref{eq:cov-noise-decomp} and \eqref{eq:cov-tri} gives
\[
  \mathbb E_Q\big[\|\widehat C_{Q,K} - C_Q\|_2\big]
  \lesssim \|C_Q - C_{Q,K}\|_2 + \frac{1}{\sqrt n}\big(1 + \sigma_{m,K} + \sigma_{m,K}^2\big).
\]
Using $\sigma_{m,K}\le (1+\sigma_{m,K}^2)/2$ and $\lambda_{K,m/2}^{-1}\le e^{8K^2/m}$ from Lemma~\ref{lem:inverse-spectrum} yields \eqref{eq:fixed-K-cov}.
\end{proof}

\subsection{Regularity, approximation, and order-statistic variance lemmas}

\begin{lemma}[Approximation bias transfer to both targets]
\label{lem:bias-transfer}
For every $Q\in\mathcal Q_{\mathrm{lib}}$ and $K\ge 0$, setting $\varepsilon_K^2 = \mathbb E_Q[\|(I_d-\Pi_K)q_\mu\|_2^2]$, we have
\[
  \|(I_d-\Pi_K)q_{\bar\mu}\|_2 \le \varepsilon_K,
  \qquad
  \|C_Q - C_{Q,K}\|_2 \le 2\varepsilon_K.
\]
\end{lemma}

\begin{proof}
By linearity and continuity of $I_d-\Pi_K$ on $L^2(I)$, we have $(I_d-\Pi_K)q_{\bar\mu}=\mathbb E_Q[(I_d-\Pi_K)q_\mu]$, so Jensen's inequality gives $\|(I_d-\Pi_K)q_{\bar\mu}\|_2^2\le \varepsilon_K^2$.

For the covariance, put $a=q_\mu-q_{\bar\mu}$ and $b=\Pi_K a$. Using $a^{\otimes 2}-b^{\otimes 2}=(a-b)\otimes a + b\otimes(a-b)$, $\|b\|_2\le\|a\|_2$, and Cauchy--Schwarz,
\[
  \|C_Q - C_{Q,K}\|_2
  = \big\|\mathbb E_Q[a^{\otimes 2}-b^{\otimes 2}]\big\|_2
  \le 2\,\big(\mathbb E_Q\|(I_d-\Pi_K)a\|_2^2\big)^{1/2}\big(\mathbb E_Q\|a\|_2^2\big)^{1/2}.
\]
Because $\mathbb E_Q\|a\|_2^2 = \mathbb E_Q\|q_\mu\|_2^2 - \|q_{\bar\mu}\|_2^2\le 1$ and $\mathbb E_Q\|(I_d-\Pi_K)a\|_2^2 = \mathbb E_Q\|(I_d-\Pi_K)q_\mu\|_2^2 - \|(I_d-\Pi_K)q_{\bar\mu}\|_2^2\le\varepsilon_K^2$, we conclude that $\|C_Q-C_{Q,K}\|_2\le 2\varepsilon_K$.
\end{proof}

\begin{lemma}[Polynomial approximation of monotone quantiles]
\label{lem:approx-monotone}
For every nondecreasing function $q\colon I\to I$ and every integer $K\ge 1$,
\[
  \|q - \Pi_K q\|_2^2 \le \frac{1}{\pi K}.
\]
\end{lemma}

\begin{proof}
Define $g(\theta)=q((1+\cos\theta)/2)$ for $\theta\in[0,\pi]$ and let $a_j=\frac{2}{\pi}\int_0^\pi g(\theta)\cos(j\theta)\,d\theta$ for $j\ge 0$. Since $\cos(j\theta)$ is a polynomial of degree $j$ in $\cos\theta=2u-1$, the partial sum $p_K(u)=\frac{a_0}{2}+\sum_{j=1}^K a_j\cos(j\theta)$ belongs to $V_K$. With $u=(1+\cos\theta)/2$, we have $du=-\frac{1}{2}\sin\theta\,d\theta$. Reversing the integration limits, bounding $\sin\theta\le 1$, and applying Parseval's identity for the cosine series on $[0,\pi]$ gives
\[
  \|q - \Pi_K q\|_2^2
  \le \|q - p_K\|_2^2
  \le \frac{1}{2}\int_0^\pi \left(g(\theta)-\frac{a_0}{2}-\sum_{j=1}^K a_j\cos(j\theta)\right)^2 d\theta
  = \frac{\pi}{4}\sum_{j>K} a_j^2.
\]
Because $q$ is nondecreasing with values in $I$, $g$ is nonincreasing with values in $I$. Writing $g(\theta)=\int_0^1 \mathbf 1_{\{g(\theta)>t\}}\,dt$, each superlevel set $\{\theta\in[0,\pi] : g(\theta)>t\}$ is an interval with left endpoint $0$ (possibly empty) of some length $\theta_t\in[0,\pi]$. Hence, for every $j\ge 1$,
\[
  \left|\int_0^\pi \mathbf 1_{\{g(\theta)>t\}}\cos(j\theta)\,d\theta\right|
  = \frac{|\sin(j\theta_t)|}{j}
  \le \frac{1}{j},
\]
and Fubini's theorem gives $|a_j|\le 2/(\pi j)$.

Substituting this bound into the Parseval inequality yields
\[
  \|q - \Pi_K q\|_2^2
  \le \frac{1}{\pi}\sum_{j=K+1}^\infty \frac{1}{j^2}
  \le \frac{1}{\pi}\int_K^\infty x^{-2}\,dx
  = \frac{1}{\pi K}. \qedhere
\]
\end{proof}

\begin{lemma}[Regularity of individual quantile functions]
\label{lem:quantile-regularity}
Let $f$ be a probability density on $I$ satisfying $f\ge a_*>0$ and $\|f\|_{C^\alpha}\le M_f$ for $\alpha>0$. Its quantile function $q$ extends to $I$, is $a_*^{-1}$-Lipschitz, and satisfies
\[
  \|q\|_{C^{1+\alpha}}\le C(\alpha,a_*,M_f).
\]
\end{lemma}

\begin{proof}
Let $F(x)=\int_0^x f(t)\,dt$. For $x<y$ in $I$, we have $F(y)-F(x)\ge a_*(y-x)$. Thus $F$ maps $I$ increasingly onto $I$, and $q=F^{-1}$ extends to an $a_*^{-1}$-Lipschitz function on $I$. Applying the mean value theorem to $F$ between $q(u)$ and $q(u+h)$ and letting $h$ tend to zero gives
\[
  q'(u)=\frac{1}{f(q(u))}.
\]
The same argument with one-sided increments applies at the endpoints. Hence $q\in C^1(I)$.

Set $k=\lfloor\alpha\rfloor$. For $1\le j\le k$, if $q\in C^j(I)$, then $f\circ q$ and its reciprocal are in $C^j(I)$, so the formula for $q'$ gives $q\in C^{j+1}(I)$. The product and chain rules, with $q'=1/(f\circ q)$ substituted at each step, express $q^{(j)}$ for $1\le j\le k+1$ as finite sums of products of factors $f^{(\ell)}\circ q$ for $\ell\le j-1$ and inverse powers of $f\circ q$. The coefficients depend only on $j$. Since $\|f^{(\ell)}\|_\infty\le M_f$, $f\circ q\ge a_*$, and $\|q\|_\infty\le1$, these expressions give the uniform $C^{k+1}$ bound. This proves the claimed bound for integer $\alpha$.

If $\alpha=k+\beta$ with $0<\beta<1$, then each ingredient in the formula for $q^{(k+1)}$ is $\beta$-H\"older on $I$:
\begin{itemize}
  \item $f^{(k)}\circ q$ has $\beta$-H\"older seminorm at most $M_f a_*^{-\beta}$;
  \item for $\ell<k$, the factors $f^{(\ell)}\circ q$ are $M_f a_*^{-1}$-Lipschitz and hence $\beta$-H\"older;
  \item the inverse powers of $f\circ q$ are $\beta$-H\"older because the maps $t\mapsto t^{-p}$ are Lipschitz on $[a_*,M_f]$.
\end{itemize}
Products and sums of these bounded $\beta$-H\"older factors give a uniform bound on the $\beta$-H\"older seminorm of $q^{(k+1)}$.
\end{proof}

\begin{lemma}[Polynomial approximation of regular functions]
\label{lem:approx-smooth}
For every $s>0$, $h\in C^s(I)$, and integer $K\ge 1$,
\[
  \|h - \Pi_K h\|_2 \lesssim_s K^{-s}\|h\|_{C^s}.
\]
Consequently, uniformly over $Q\in\mathcal D_\alpha(a_*,M_f)$ and for every integer $K\ge 1$,
\[
  \max\big\{\|(I_d-\Pi_K)q_{\bar\mu}\|_2,\,\|C_Q - C_{Q,K}\|_2\big\} \lesssim_{\alpha,a_*,M_f} K^{-(1+\alpha)}.
\]
\end{lemma}

\begin{proof}
Write $k=\lfloor s\rfloor$. For $K\ge\max\{1,2k\}$, Jackson's inequalities for algebraic polynomial approximation on $I$ \citep[Chapter~7]{DeVoreLorentz1993} give
\[
  \|h - \Pi_K h\|_2
  \le \inf_{\deg p\le K}\|h - p\|_\infty
  \lesssim_k K^{-k}\omega\big(h^{(k)},1/K\big),
\]
where $\omega(g,\delta)=\sup_{|x-y|\le\delta}|g(x)-g(y)|$. If $s=k+\beta$ with $0<\beta<1$, then $\omega(h^{(k)},1/K)\le \|h\|_{C^s}K^{-\beta}$; if $s=k$ is an integer, then $\omega(h^{(k)},1/K)\le 2\|h^{(k)}\|_\infty\le 2\|h\|_{C^k}$.

For $1\le K<2k$, the zero polynomial gives $\|h-\Pi_K h\|_2\le\|h\|_\infty\le (2k)^s K^{-s}\|h\|_{C^s}$. Combining this estimate with Lemma~\ref{lem:quantile-regularity} (with $s=1+\alpha$) and Lemma~\ref{lem:bias-transfer} yields the uniform bias bound on $\mathcal D_\alpha(a_*,M_f)$.
\end{proof}

\begin{lemma}[Average rank variance on $\mathcal Q_{\mathrm{lib}}$]
\label{lem:rank-var-free}
For every $\mu\in\mathcal P(I)$ and every sample $\mathbf Z=(Z_1,\ldots,Z_M)$ of $M\ge 1$ i.i.d.\ observations from $\mu$,
\[
  \frac{1}{M}\sum_{l=1}^M \mathrm{Var}\big(Z_{(l)}\mid\mu\big) \le \frac{1}{2\sqrt M}.
\]
\end{lemma}

\begin{proof}
Let $\mu^{\mathrm{emp}}=M^{-1}\sum_{j=1}^M\delta_{Z_j}$ be the empirical distribution of $\mathbf Z$. For $0<u<1$ and $x\in I$, its quantile and distribution functions are
\[
  q_{\mu^{\mathrm{emp}}}(u)=Z_{(\lceil Mu\rceil)},\qquad
  F_{\mu^{\mathrm{emp}}}(x)=\frac{1}{M}\sum_{j=1}^M\mathbf 1_{\{Z_j\le x\}}.
\]
For each $u\in((l-1)/M,l/M]$, since a variance is bounded by the mean squared deviation around the deterministic value $q_\mu(u)$, integrating over $u$ and summing over $l$ yields
\[
  \frac{1}{M}\sum_{l=1}^M \mathrm{Var}\big(Z_{(l)}\mid\mu\big)
  \le \mathbb E\left[\int_0^1 \big|q_{\mu^{\mathrm{emp}}}(u)-q_\mu(u)\big|^2\,du \;\middle|\; \mu\right]
  \le \mathbb E\left[\int_0^1 \big|q_{\mu^{\mathrm{emp}}}(u)-q_\mu(u)\big|\,du \;\middle|\; \mu\right],
\]
using $|q_{\mu^{\mathrm{emp}}}-q_\mu|\le 1$. By the equivalence $q_\mu(u)\le x\iff u\le F_\mu(x)$ (and likewise $q_{\mu^{\mathrm{emp}}}(u)\le x\iff u\le F_{\mu^{\mathrm{emp}}}(x)$) for $u\in(0,1)$ and $x\in I$, writing $|a-b|=\int_0^1|\mathbf 1_{\{a\le x\}}-\mathbf 1_{\{b\le x\}}|\,dx$ and applying Tonelli's theorem gives the classical one-dimensional transport identity
\[
  \int_0^1 \big|q_{\mu^{\mathrm{emp}}}(u)-q_\mu(u)\big|\,du
  = \int_0^1 \big|F_{\mu^{\mathrm{emp}}}(x)-F_\mu(x)\big|\,dx,
\]
which holds even when $\mu$ has atoms.

Since $M F_{\mu^{\mathrm{emp}}}(x)\sim\mathrm{Bin}(M,F_\mu(x))$ conditionally on $\mu$, Cauchy--Schwarz gives
\[
  \mathbb E\big[\big|F_{\mu^{\mathrm{emp}}}(x)-F_\mu(x)\big|\mid\mu\big]
  \le \left\{\frac{F_\mu(x)(1-F_\mu(x))}{M}\right\}^{1/2}
  \le \frac{1}{2\sqrt M}.
\]
Integrating over $x\in I$ concludes the proof.
\end{proof}

\begin{lemma}[Average rank variance on $\mathcal D_\alpha(a_*,M_f)$]
\label{lem:rank-var-regular}
If $\mu\in\mathcal P(I)$ has a density $f_\mu\ge a_*>0$ on $I$, then for a sample $\mathbf Z=(Z_1,\ldots,Z_M)$ of $M\ge 1$ i.i.d.\ observations from $\mu$,
\[
  \frac{1}{M}\sum_{l=1}^M \mathrm{Var}\big(Z_{(l)}\mid\mu\big)
  \le \frac{1}{6a_*^2(M+1)}.
\]
\end{lemma}

\begin{proof}
Since $f_\mu\ge a_*$, we have $F_\mu(y)-F_\mu(x)=\int_x^y f_\mu(t)\,dt\ge a_*(y-x)$ for $0\le x\le y\le 1$, so $q_\mu=F_\mu^{-1}$ is $a_*^{-1}$-Lipschitz on $I$. Letting $U_{(l)}'$ be an independent copy of $U_{(l)}\sim\mathrm{Beta}(l,M-l+1)$,
\[
  \mathrm{Var}\big(Z_{(l)}\mid\mu\big)
  = \frac{1}{2}\mathbb E\big[\big|q_\mu(U_{(l)})-q_\mu(U_{(l)}')\big|^2\big]
  \le \frac{1}{2a_*^2}\mathbb E\big[\big|U_{(l)}-U_{(l)}'\big|^2\big]
  = a_*^{-2}\mathrm{Var}(U_{(l)}).
\]
Because
\[
  \mathrm{Var}(U_{(l)}) = \frac{l(M+1-l)}{(M+1)^2(M+2)}
  \qquad\text{and}\qquad
  \sum_{l=1}^M l(M+1-l) = \frac{M(M+1)(M+2)}{6},
\]
averaging over $l=1,\ldots,M$ gives the claimed bound.
\end{proof}

\subsection{Degree selection and proof of Corollary~\ref{cor:upper-bounds}}

\begin{lemma}[Degree selection with exponential amplification]
\label{lem:degree-selection}
Fix $b,\gamma>0$ and choose $\kappa>0$ such that $\kappa\le 1/4$ and $16\kappa^2\le\min\{1/8,\gamma/(2b)\}$. For any $n\ge 2$ and $m\ge 4$, set
\[
  K = \max\!\Big\{1,\,\Big\lfloor \kappa\min\!\big\{m,\,\sqrt{m\log(2n)},\,n^{1/(2b)}\big\}\Big\rfloor\Big\}.
\]
Then $1\le K\le\lfloor m/4\rfloor$, and
\[
  K^{-b} + n^{-1/2} + \frac{e^{8K^2/m}}{\sqrt n\,m^\gamma}
  \asymp_{b,\gamma,\kappa} n^{-1/2} + m^{-b} + \{m\log(2n)\}^{-b/2}.
\]
Moreover, this expression is the order of the minimum of $K^{-b}+n^{-1/2}+e^{8K^2/m}/(\sqrt n\,m^\gamma)$ over all integers $1\le K\le\lfloor m/4\rfloor$.
\end{lemma}

\begin{proof}
\emph{Upper bound.}
Since $m\ge 4$ and $\kappa\le 1/4$, we have $1\le K\le\lfloor m/4\rfloor$. Write
\[
  R = \kappa\min\!\big\{m,\,\sqrt{m\log(2n)},\,n^{1/(2b)}\big\}.
\]
Then $K\ge R/2$ in all cases (if $R\ge 2$, $\lfloor R\rfloor\ge R/2$; if $R<2$, $K=1>R/2$), whence
\[
  K^{-b} \le (2/\kappa)^b\big(m^{-b} + \{m\log(2n)\}^{-b/2} + n^{-1/2}\big).
\]

On the other hand, $K\le 1+\kappa\sqrt{m\log(2n)}$ and $(x+y)^2\le 2x^2+2y^2$ give, using $m\ge 4$,
\[
  \frac{8K^2}{m}
  \le \frac{16}{m} + 16\kappa^2\log(2n)
  \le 4 + 16\kappa^2\log(2n),
\]
and therefore
\[
  \frac{e^{8K^2/m}}{\sqrt n\,m^\gamma}
  \le e^4 2^{16\kappa^2}\,m^{-\gamma}n^{-1/2+16\kappa^2}.
\]
We separate two cases:
\begin{itemize}
  \item If $m\ge n^{1/(2b)}$, then $m^{-\gamma}n^{-1/2+16\kappa^2}\le n^{-1/2-\gamma/(2b)+16\kappa^2}\le n^{-1/2}$ since $16\kappa^2\le\gamma/(2b)$.
  \item If $m<n^{1/(2b)}$, then $n>m^{2b}$ and $-1/2+16\kappa^2<0$ (as $16\kappa^2\le 1/8$), so $m^{-\gamma}n^{-1/2+16\kappa^2}\le m^{-b-\gamma+32b\kappa^2}\le m^{-b}$.
\end{itemize}
This proves the upper bound.

\emph{Lower bound.}
For every admissible $1\le K\le\lfloor m/4\rfloor$, the quantity $K^{-b}+n^{-1/2}+e^{8K^2/m}/(\sqrt n\,m^\gamma)$ is at least $n^{-1/2}$ and at least $m^{-b}$. Pick $D\ge 1$ such that $8D^2\ge 1/2+\gamma/b$.

If $\{m\log(2n)\}^{-b/2}\le n^{-1/2}$, the third term is already dominated by $n^{-1/2}$. Otherwise, $m\log(2n)<n^{1/b}$, and since $\log(2n)>1$ we have $m^\gamma\le n^{\gamma/b}$. Then:
\begin{itemize}
  \item if $K\le D\sqrt{m\log(2n)}$, we have $K^{-b}\ge D^{-b}\{m\log(2n)\}^{-b/2}$;
  \item if $K>D\sqrt{m\log(2n)}$, we have
  \[
    \frac{e^{8K^2/m}}{\sqrt n\,m^\gamma}
    \ge \frac{(2n)^{8D^2}}{n^{1/2+\gamma/b}}
    \ge 1
    \ge \{m\log(2n)\}^{-b/2}.
  \]
\end{itemize}
Thus the bound is at least a positive constant times the sum of all three terms.
\end{proof}

\begin{restated}{Corollary}{cor:upper-bounds}{Choice of $K$ and minimax upper bounds}
Fix $n\ge 2$ and an even $m\ge 4$. Set $b=1/2$ on $\mathcal Q_{\mathrm{lib}}$ and $b=1+\alpha$ on $\mathcal D_\alpha(a_*,M_f)$. There exist a constant $\kappa>0$ (universal on $\mathcal Q_{\mathrm{lib}}$, depending only on $\alpha$ on $\mathcal D_\alpha(a_*,M_f)$), a universal constant $c>0$, and a constant $c_{\alpha,a_*,M_f}>0$ depending only on $\alpha,a_*,M_f$ such that, with the truncation degree
\begin{equation*}
  K = \max\!\Big\{1,\,\Big\lfloor \kappa\min\!\big\{m,\,\sqrt{m\log(2n)},\,n^{1/(2b)}\big\}\Big\rfloor\Big\},
  \tag{\ref*{eq:choice-K}}
\end{equation*}
we have, for every $Q\in\mathcal Q_{\mathrm{lib}}$,
\[
  \max\!\big\{\mathbb E_Q\|\widehat q_{\bar\mu,K} - q_{\bar\mu}\|_2,\,\mathbb E_Q\|\widehat C_{Q,K} - C_Q\|_2\big\}
  \le c\big(n^{-1/2} + m^{-1/2} + \{m\log(2n)\}^{-1/4}\big),
\]
and for every $Q\in\mathcal D_\alpha(a_*,M_f)$,
\[
  \begin{aligned}
    &\max\!\big\{\mathbb E_Q\|\widehat q_{\bar\mu,K} - q_{\bar\mu}\|_2,\,\mathbb E_Q\|\widehat C_{Q,K} - C_Q\|_2\big\}\\
    &\qquad \le c_{\alpha,a_*,M_f}\big(n^{-1/2} + m^{-(1+\alpha)} + \{m\log(2n)\}^{-(1+\alpha)/2}\big).
  \end{aligned}
\]
\end{restated}

\begin{proof}[Proof of Corollary~\ref{cor:upper-bounds}]
Fix $n\ge 2$. Suppose first that $m\ge 4$ is even and $1\le K\le\lfloor m/4\rfloor$. We first verify the unified fixed-degree envelope
\begin{equation*}
  \max\!\Big\{\mathbb E_Q\big[\|\widehat q_{\bar\mu,K} - q_{\bar\mu}\|_2\big],\,\mathbb E_Q\big[\|\widehat C_{Q,K} - C_Q\|_2\big]\Big\}
  \lesssim K^{-b} + n^{-1/2} + \frac{e^{8K^2/m}}{\sqrt n\,m^\gamma},
  \tag{\ref*{eq:unified-fixed-K}}
\end{equation*}
on each class:
\begin{itemize}
  \item \emph{On $\mathcal Q_{\mathrm{lib}}$:} Lemmas~\ref{lem:bias-transfer} and \ref{lem:approx-monotone} give $\|(I_d-\Pi_K)q_{\bar\mu}\|_2\le(\pi K)^{-1/2}$ and $\|C_Q-C_{Q,K}\|_2\le 2(\pi K)^{-1/2}$. By Lemma~\ref{lem:rank-var-free} we may take $v_m=(2\sqrt m)^{-1}$ for the full block and $v_{m/2}=(2m)^{-1/2}$ for the half-block. Substituting into Proposition~\ref{prop:fixed-K-risk} (using $(1+x)^{1/2}\le 1+x$ and $e^{4K^2/m}\le e^{8K^2/m}$ in \eqref{eq:fixed-K-bary}) gives \eqref{eq:unified-fixed-K} with $(b,\gamma)=(1/2,1/2)$ and a universal constant.
  \item \emph{On $\mathcal D_\alpha(a_*,M_f)$:} Lemma~\ref{lem:approx-smooth} bounds both approximation biases by a constant times $K^{-(1+\alpha)}$. By Lemma~\ref{lem:rank-var-regular} we may take $v_M=1/[6a_*^2(M+1)]$ for $M=m$ and $M=m/2$. Substituting into Proposition~\ref{prop:fixed-K-risk} as above yields \eqref{eq:unified-fixed-K} with $(b,\gamma)=(1+\alpha,1)$ and constants depending only on $\alpha,a_*,M_f$.
\end{itemize}
For each class, fix $\kappa=\tfrac14\sqrt{\min\{1/8,\gamma/(2b)\}}$. This choice satisfies the conditions of Lemma~\ref{lem:degree-selection}, so applying that lemma to \eqref{eq:unified-fixed-K} yields the two stated rates.

The remaining block sizes are handled as follows:
\begin{itemize}
  \item \emph{Odd $m\ge 5$.} The barycenter uses all $m$ observations and the degree in \eqref{eq:choice-K}, since \eqref{eq:fixed-K-bary} has no parity condition. For the covariance estimator, omit the last observation by index and use $m-1$ both in the even-size bound and in \eqref{eq:choice-K}. Since $m-1\ge \tfrac45 m$, the resulting rate differs by at most a factor depending only on $b$.
  \item \emph{Small blocks ($1\le m\le 3$).} Take the constant barycenter estimator (\eqref{eq:bary-est} at $K=0$) and the zero kernel,
  \[
    \widehat q_{\bar\mu,0} \equiv \frac{1}{nm}\sum_{i=1}^n\sum_{j=1}^m X_{ij},
    \qquad
    \widehat C \equiv 0.
  \]
  Since $0\le\widehat q_{\bar\mu,0}\le 1$, $0\le q_{\bar\mu}\le 1$, and $\|C_Q\|_2\le\mathbb E_Q\|q_\mu-q_{\bar\mu}\|_2^2\le 1$, we have $\|\widehat q_{\bar\mu,0}-q_{\bar\mu}\|_2\le 1\le 3^b m^{-b}$ and $\|\widehat C-C_Q\|_2\le 1\le 3^b m^{-b}$.
\end{itemize}
Combining all cases yields the upper bounds in Theorem~\ref{thm:minimax-rates}.
\end{proof}

\section{Complementary results for Section~\ref{sec:comparison}}
\label{sec:proofs-comparison}

This appendix establishes the three complementary suboptimality bounds announced in Section~\ref{sec:comparison}: the crossed empirical quantile covariance on $\mathcal D_\alpha(a_*,M_f)$, the empirical procedures on the unrestricted class $\mathcal Q_{\mathrm{lib}}$, and the boundary-corrected kernel-smoothed covariance of \citet{PM2019b} on $\mathcal D_\alpha(a_*,M_f)$.

\subsection{Crossed empirical quantile covariance on \texorpdfstring{$\mathcal D_\alpha(a_*,M_f)$}{the regular class}}

For $m\ge 2$, split each block $\mathbf X_i$ by observation index before sorting into two disjoint halves $\mathbf X_i^{(1)}$ and $\mathbf X_i^{(2)}$ of size $M=\lfloor m/2\rfloor$ (omitting the last observation when $m$ is odd). Writing $\widehat q_i^{\mathrm{emp},(s)}$ for the empirical quantile of $\mathbf X_i^{(s)}$ and $\widehat q_{\bar\mu}^{\mathrm{emp},(s)}=n^{-1}\sum_{j=1}^n \widehat q_j^{\mathrm{emp},(s)}$ ($s\in\{1,2\}$), the symmetrized crossed empirical quantile covariance is
\begin{equation}
  \begin{aligned}
    \widehat C_{\mathrm{emp}}^{\mathrm{cross}}
    = \frac{1}{2(n-1)}\sum_{i=1}^n \Big[
      &\big(\widehat q_i^{\mathrm{emp},(1)} - \widehat q_{\bar\mu}^{\mathrm{emp},(1)}\big)
       \otimes\big(\widehat q_i^{\mathrm{emp},(2)} - \widehat q_{\bar\mu}^{\mathrm{emp},(2)}\big)\\
    {}+{} &\big(\widehat q_i^{\mathrm{emp},(2)} - \widehat q_{\bar\mu}^{\mathrm{emp},(2)}\big)
       \otimes\big(\widehat q_i^{\mathrm{emp},(1)} - \widehat q_{\bar\mu}^{\mathrm{emp},(1)}\big)\Big].
  \end{aligned}
  \label{eq:emp-cross-cov}
\end{equation}

\begin{proposition}[Suboptimality of the crossed empirical covariance on $\mathcal D_\alpha(a_*,M_f)$]
\label{prop:subopt-crossed}
Fix $0<a_*<1$ and $M_f>1$. There exists a constant $c_{a_*,M_f}>0$ such that, for every $\alpha>0$, $n\ge 2$, and $m\ge 2$, the crossed empirical covariance estimator \eqref{eq:emp-cross-cov} satisfies
\[
  \sup_{Q\in\mathcal D_\alpha(a_*,M_f)}
  \mathbb E_Q\big[\|\widehat C_{\mathrm{emp}}^{\mathrm{cross}} - C_Q\|_2\big]
  \ge \frac{c_{a_*,M_f}}{m}.
\]
\end{proposition}

\begin{proof}
\emph{Population construction.}
Set $\varepsilon=\min\{(1-a_*)/2,(M_f-1)/3\}\in(0,1/2]$, and let $\mu_\pm$ have the affine densities
\[
  f_\pm(x) = 1 \pm \varepsilon(2x-1),
  \qquad x\in I.
\]
Both densities integrate to $1$, satisfy $f_\pm\ge 1-\varepsilon\ge a_*$, and have supremum norm $1+\varepsilon$. For $0<\alpha<1$, their $\alpha$-H\"older seminorm is $2\varepsilon$, since $|f_\pm(x)-f_\pm(y)|/|x-y|^\alpha = 2\varepsilon|x-y|^{1-\alpha}$. For $\alpha\ge 1$, the first derivative is constant of absolute value $2\varepsilon$, all higher derivatives vanish, and the H\"older seminorm of the highest derivative is zero whenever $\alpha$ is noninteger. Thus $\|f_\pm\|_{C^\alpha}=1+3\varepsilon\le M_f$ for every $\alpha>0$, so the two-distribution population $Q=(\delta_{\mu_+}+\delta_{\mu_-})/2$ belongs to $\mathcal D_\alpha(a_*,M_f)$.

\emph{Expectation and projection.}
Let $M=\lfloor m/2\rfloor\ge 1$. For any population distribution, write $r_M(\mu_i)=\mathbb E[\widehat q_i^{\mathrm{emp},(1)}\mid\mu_i]$ for the common conditional mean of the two half-block empirical quantiles and $\bar r=n^{-1}\sum_{i=1}^n r_M(\mu_i)$. Conditional on $\mu_1,\ldots,\mu_n$, the family of first halves is independent of the family of second halves because the split is defined by disjoint observation indices before sorting. The conditional expectation of either centered tensor product for individual $i$ in \eqref{eq:emp-cross-cov} is therefore $(r_M(\mu_i)-\bar r)^{\otimes 2}$. Since the curves $r_M(\mu_i)$ are i.i.d., their sample covariance with denominator $n-1$ is unbiased, whence
\begin{equation}
  \mathbb E_Q\big[\widehat C_{\mathrm{emp}}^{\mathrm{cross}}\big]
  = \mathrm{Cov}\big(r_M(\mu_i)\big).
  \label{eq:comparison-cross-mean}
\end{equation}

For $Q=(\delta_{\mu_+}+\delta_{\mu_-})/2$, set $q_\pm=q_{\mu_\pm}$, $\Delta=q_+-q_-$, and $\Delta_M=r_M(\mu_+)-r_M(\mu_-)$. Because $\mu_+$ and $\mu_-$ have equal probability $1/2$, we obtain
\[
  \mathbb E_Q\big[\widehat C_{\mathrm{emp}}^{\mathrm{cross}}\big]
  = \tfrac14 \Delta_M^{\otimes 2},
  \qquad
  C_Q = \tfrac14 \Delta^{\otimes 2}.
\]

On each empirical cell $((j-1)/M,j/M]$, the rank-mean identity \eqref{eq:order-stat-mean}, $\mathbb E[Z_{(j)}\mid\mu]=\langle q_\mu,\beta_{j,M}\rangle$, yields $\Delta_M(u)=\langle\Delta,\beta_{j,M}\rangle$. By the binomial theorem, $M^{-1}\sum_{j=1}^M\beta_{j,M}\equiv 1$ (including $\beta_{1,1}\equiv 1$). Integrating over the cells and using the quantile representation of the mean gives
\[
  \begin{aligned}
    \int_0^1 \Delta_M(u)\,du
    &= \frac{1}{M}\sum_{j=1}^M \langle\Delta,\beta_{j,M}\rangle
     = \int_0^1 \Delta(u)\,du =: \bar\Delta,\\
    \bar\Delta
    &= \int_0^1 x\big\{f_+(x)-f_-(x)\big\}\,dx
     = 2\varepsilon\int_0^1 x(2x-1)\,dx
     = \frac{\varepsilon}{3} > 0.
  \end{aligned}
\]
Let $B=\mathbb E_Q[\widehat C_{\mathrm{emp}}^{\mathrm{cross}}]-C_Q$ and $B[\mathbf 1](u)=\int_0^1 B(u,v)\,dv$. By Jensen's inequality and Cauchy--Schwarz in the second variable $v$,
\begin{equation}
  \mathbb E_Q\big[\|\widehat C_{\mathrm{emp}}^{\mathrm{cross}} - C_Q\|_2\big]
  \ge \|B\|_2
  \ge \|B[\mathbf 1]\|_2
  = \frac{\bar\Delta}{4}\|\Delta_M - \Delta\|_2.
  \label{eq:comparison-cross-projection}
\end{equation}

\emph{Piecewise-constant approximation error.}
It remains to lower bound $\|\Delta_M-\Delta\|_2$. Since $f_\pm\ge 1-\varepsilon\ge 1/2$, we have $F_{\mu_\pm}(x)\ge x/2$ and thus $q_\pm(u)\le 2u$. For $0\le u\le 1/8$, both quantiles lie in $[0,1/4]$, so $2q_\pm(u)-1\le -1/2$, whence $f_+(q_+(u))\le 1-\varepsilon/2$ and $f_-(q_-(u))\ge 1+\varepsilon/2$. Differentiating $F_{\mu_\pm}(q_\pm(u))=u$ gives
\[
  \Delta'(u)
  = \frac{1}{f_+(q_+(u))} - \frac{1}{f_-(q_-(u))}
  \ge \frac{1}{1-\varepsilon/2} - \frac{1}{1+\varepsilon/2}
  = \frac{\varepsilon}{1-\varepsilon^2/4}
  \ge \varepsilon.
\]
For any subinterval $J\subset[0,1/8]$ of length $\ell>0$ and any constant $a\in\mathbb R$, the mean of $\Delta$ on $J$ minimizes the squared error, so
\[
  \int_J (\Delta(u)-a)^2\,du
  \ge \frac{1}{2\ell}\int_J\int_J (\Delta(u)-\Delta(v))^2\,du\,dv
  \ge \frac{\varepsilon^2}{2\ell}\int_J\int_J (u-v)^2\,du\,dv
  = \frac{\varepsilon^2\ell^3}{12}.
\]
The uniform grid of mesh $1/(8M)$ refines the empirical grid $\{j/M\}_{j=0}^M$, because every grid point $j/M=(8j)/(8M)$ is a multiple of $1/(8M)$. Its first $M$ subintervals partition $(0,1/8]$ and $\Delta_M$ is constant on each of them. Summing over these $M$ subintervals gives, for every $M\ge 1$,
\[
  \|\Delta_M - \Delta\|_2^2
  \ge \frac{M\varepsilon^2}{12(8M)^3},
  \qquad
  \|\Delta_M - \Delta\|_2
  \ge \frac{\varepsilon}{32\sqrt 6\,M}.
\]
Substituting this bound and $\bar\Delta=\varepsilon/3$ into \eqref{eq:comparison-cross-projection} and using $M\le m/2$ yields the claim with $c_{a_*,M_f}=\varepsilon^2/(192\sqrt 6)$.
\end{proof}

In the sparse regime $m\le\min\{\log(2n),\,n^{1/(2+2\alpha)}\}$, Corollary~\ref{cor:upper-bounds} gives a covariance risk bound of order $m^{-(1+\alpha)}$ on $\mathcal D_\alpha(a_*,M_f)$. For every fixed $\alpha>0$, the ratio of the maximal risk in Proposition~\ref{prop:subopt-crossed} to this minimax rate therefore grows at least as a positive constant times $m^\alpha$ as $m\to\infty$.

\subsection{Empirical procedures on \texorpdfstring{$\mathcal Q_{\mathrm{lib}}$}{the unrestricted class}}

Recall from Section~\ref{sec:comparison} the individual empirical quantile $\widehat q_i^{\mathrm{emp}}(u)=X_{i,(\lceil mu\rceil)}$ ($u\in(0,1)$), the empirical barycenter and sample-centered empirical covariance
\begin{equation*}
  \widehat q_{\bar\mu}^{\mathrm{emp}} = \frac{1}{n}\sum_{i=1}^n \widehat q_i^{\mathrm{emp}},
  \qquad
  \widehat C_{\mathrm{emp}} = \frac{1}{n-1}\sum_{i=1}^n \big(\widehat q_i^{\mathrm{emp}} - \widehat q_{\bar\mu}^{\mathrm{emp}}\big)^{\otimes 2},
  \tag{\ref*{eq:emp-estimators}}
\end{equation*}
and the population-centered variant $\widehat C_{\mathrm{emp}}^Q = n^{-1}\sum_{i=1}^n (\widehat q_i^{\mathrm{emp}} - q_{\bar\mu})^{\otimes 2}$.

\begin{proposition}[Suboptimality of empirical reconstruction on $\mathcal Q_{\mathrm{lib}}$]
\label{prop:subopt-free}
There exists a universal constant $c>0$ such that, for all $n\ge 2$ and $m\ge 1$,
\[
  \sup_{Q\in\mathcal Q_{\mathrm{lib}}} \mathbb E_Q\big[\|\widehat q_{\bar\mu}^{\mathrm{emp}} - q_{\bar\mu}\|_2\big]
  \ge c\,m^{-1/4},
  \qquad
  \sup_{Q\in\mathcal Q_{\mathrm{lib}}} \mathbb E_Q\big[\|\widehat C_{\mathrm{emp}} - C_Q\|_2\big]
  \ge c\,m^{-1/4}.
\]
The covariance lower bound also holds for $\widehat C_{\mathrm{emp}}^Q$ and, for $m\ge 2$, for $\widehat C_{\mathrm{emp}}^{\mathrm{cross}}$.
\end{proposition}

\begin{proof}
Let $\mu_B=(\delta_0+\delta_1)/2$ and take the two-distribution population $Q=(\delta_{\delta_0}+\delta_{\mu_B})/2\in\mathcal Q_{\mathrm{lib}}$. The latent quantiles are $0$ and $H=\mathbf 1_{(1/2,1]}$ (taking left limits at $1$), so $q_{\bar\mu}=H/2$ and $C_Q=H^{\otimes 2}/4$. In a block of size $r\ge 1$ drawn from $\mu_B$, the number of zeros $B_r$ has distribution $\mathrm{Bin}(r,1/2)$, and since $B_r$ is an integer, the empirical quantile at $u\in(0,1)$ equals $\mathbf 1_{\{\lceil ru\rceil>B_r\}}=\mathbf 1_{\{B_r/r<u\}}$. Set
\[
  F_r(u) = \mathbb P(B_r/r < u),
  \qquad
  J_r = \big[\tfrac12 - (8\sqrt r)^{-1},\,\tfrac12\big).
\]
To lower bound $F_r$ on $J_r$, put $S_r=2B_r-r$, a sum of $r$ i.i.d.\ Rademacher signs satisfying $\mathbb E[S_r^2]=r$ and $\mathbb E[S_r^4]=r+6\binom{r}{2}=3r^2-2r$. By symmetry of $S_r$ and the Paley--Zygmund inequality applied to $S_r^2$,
\[
  \mathbb P\big(S_r \le -\sqrt r/2\big)
  = \tfrac12 \mathbb P\big(S_r^2 \ge r/4\big)
  \ge \tfrac12\big(1-\tfrac14\big)^2 \frac{r^2}{3r^2-2r}
  \ge \frac{3}{32}.
\]
On the event $\{S_r\le -\sqrt r/2\}$, we have $B_r/r\le \frac12 - (4\sqrt r)^{-1} < u$ for every $u\in J_r$, hence $F_r(u)\ge 3/32$ throughout $J_r$ for every $r\ge 1$.

\emph{Empirical barycenter.}
Let $Y$ denote the empirical quantile of one full block under $Q$, so that $\mathbb E_Q[Y(u)]=F_m(u)/2$. Because $q_{\bar\mu}=0$ on $J_m$, Jensen's inequality yields
\[
  \mathbb E_Q\big[\|\widehat q_{\bar\mu}^{\mathrm{emp}} - q_{\bar\mu}\|_2\big]
  \ge \|\mathbb E_Q[\widehat q_{\bar\mu}^{\mathrm{emp}}] - q_{\bar\mu}\|_2
  \ge \frac{3}{64}\sqrt{|J_m|}.
\]

\emph{Sample-centered and population-centered empirical covariance.}
For $u\le v$, the binary curve $Y$ satisfies $Y(u)Y(v)=Y(u)$. Since $\widehat C_{\mathrm{emp}}$ has denominator $n-1$, its expectation is $\mathrm{Cov}(Y)$, which satisfies
\[
  \mathrm{Cov}(Y)(u,v)
  = \tfrac12 F_m(u) - \tfrac14 F_m(u)F_m(v)
  \ge \tfrac14 F_m(u).
\]
On the rectangle $J_m\times[3/4,1]$, we have $C_Q=0$, $q_{\bar\mu}(u)=0$, and $q_{\bar\mu}(v)=1/2$. For the population-centered estimator $\widehat C_{\mathrm{emp}}^Q$, this gives
\[
  \mathbb E_Q\big[\widehat C_{\mathrm{emp}}^Q(u,v)\big]
  = \mathbb E_Q\big[Y(u)\big(Y(v)-\tfrac12\big)\big]
  = \tfrac12 \mathbb E_Q[Y(u)]
  = \tfrac14 F_m(u).
\]
Both expected kernels are therefore at least $3/128$ on $J_m\times[3/4,1]$, so Jensen's inequality lower bounds each covariance risk by $(3/128)\sqrt{|J_m|/4}$.

\emph{Crossed empirical covariance.}
Finally, for $\widehat C_{\mathrm{emp}}^{\mathrm{cross}}$ with $m\ge 2$ and $M=\lfloor m/2\rfloor\ge 1$, the two conditional half-block mean curves are $0$ and $F_M$, so \eqref{eq:comparison-cross-mean} gives $\mathbb E_Q[\widehat C_{\mathrm{emp}}^{\mathrm{cross}}]=F_M^{\otimes 2}/4$. For every $v\in[3/4,1]$, symmetry of $B_M\sim\mathrm{Bin}(M,1/2)$ around $M/2$ gives
\[
  F_M(v) \ge \mathbb P(B_M \le M/2) \ge \tfrac12,
\]
with equality on $[3/4,1]$ when $M=1$. On $J_M\times[3/4,1]$, where $C_Q=0$, the expected crossed kernel is thus at least $3/256$, yielding a risk of at least $(3/256)\sqrt{|J_M|/4}$.

Since $|J_r|=(8\sqrt r)^{-1}$ and $M\le m$, the universal constant $c=3/(1024\sqrt 2)$ holds for all four estimators.
\end{proof}

In the sparse regime $m\le\log(2n)$, Theorem~\ref{thm:minimax-rates} gives a minimax risk of order $m^{-1/2}$ on $\mathcal Q_{\mathrm{lib}}$ for both targets, so each empirical risk in Proposition~\ref{prop:subopt-free} exceeds the minimax rate by at least a positive constant times $m^{1/4}\to\infty$ as $m\to\infty$. More generally, whenever $m\to\infty$ with $m=o(n^2)$, dividing each term of \eqref{eq:rate-unrestricted} by $m^{-1/4}$ gives $(m/n^2)^{1/4}$, $m^{-1/4}$, and $\{\log(2n)\}^{-1/4}$, all tending to zero.

\subsection{Boundary-corrected kernel-smoothed covariance of Petersen and M\"uller}

On the known support $I$, consider the boundary-corrected kernel density reconstruction of \citet[Supplementary Material]{PM2019b}. Let $k$ be a bounded symmetric probability density supported on $[-1,1]$. For $0<h\le 1/2$, define $k_h(z)=h^{-1}k(z/h)$ and $w_h(s)=(\int_0^1 k_h(s-x)\,dx)^{-1}$. By symmetry of $k$,
\[
  w_h(s)^{-1}
  = \int_{-s/h}^{(1-s)/h} k(z)\,dz
  = \begin{cases}
      \displaystyle\int_{-s/h}^1 k(z)\,dz, & 0\le s\le h,\\[4pt]
      1, & h<s<1-h,\\[2pt]
      \displaystyle\int_{-1}^{(1-s)/h} k(z)\,dz, & 1-h\le s\le 1,
    \end{cases}
\]
which coincides with the reciprocal of their boundary weight (both boundary expressions equal $1$ at $s=1/2$ when $h=1/2$). Write $K_h(s,x)=w_h(s)k_h(s-x)$ and $b_h(x)=\int_0^1 K_h(s,x)\,ds$. The piecewise formula gives $1\le w_h\le 2$; since $\int_0^1 k_h(s-x)\,ds=w_h(x)^{-1}$ by symmetry, we also have $1/2\le b_h\le 2$. The reconstructed individual density and its quantile are
\begin{equation}
  \widehat f_{i,h}(s)
  = \frac{\sum_{j=1}^m K_h(s,X_{ij})}{\sum_{j=1}^m b_h(X_{ij})},
  \qquad
  Z_i(u) = \inf\left\{x\in I \;\middle|\; \int_0^x \widehat f_{i,h}(s)\,ds \ge u\right\},
  \label{eq:comparison-pm-density}
\end{equation}
with $\widehat f_{i,h}$ set to zero outside $I$. (The factor $h^{-1}$ in $k_h$ cancels between numerator and denominator.) For a single density per individual ($p=1$), the empirical quantile covariance surface of \citet{PM2019b} is
\begin{equation}
  \widehat C_{\mathrm{PM}}
  = \frac{1}{n}\sum_{i=1}^n (Z_i - \bar Z)^{\otimes 2},
  \qquad
  \bar Z = \frac{1}{n}\sum_{i=1}^n Z_i.
  \label{eq:comparison-pm-cov}
\end{equation}

\begin{proposition}[Suboptimality of the kernel-smoothed covariance on $\mathcal D_\alpha(a_*,M_f)$]
\label{prop:subopt-pm}
Fix $\alpha>0$, $0<a_*<1$, and $M_f>1$. For every bounded symmetric density kernel $k$ supported on $[-1,1]$ and every deterministic bandwidth sequence $h_m>0$ tending to zero, there exists $m_0$ depending only on $(h_m)$ such that for all $m\ge m_0$ and $n\ge 2$,
\[
  \sup_{Q\in\mathcal D_\alpha(a_*,M_f)}
  \mathbb E_Q\big[\|\widehat C_{\mathrm{PM}} - C_Q\|_2\big]
  \ge \frac{1}{48m}.
\]
The same bound holds with denominator $n-1$ in \eqref{eq:comparison-pm-cov}. In particular, it applies to the bandwidth $h_m=t\,m^{-1/3}$ ($t>0$ fixed) used by \citet{PM2019b}.
\end{proposition}

\begin{proof}
Take the deterministic uniform population $Q=\delta_{\mathrm{Unif}(I)}\in\mathcal D_\alpha(a_*,M_f)$, for which $C_Q=0$. Write $h=h_m$ and take $m$ large enough that $h\le 1/2$.

For a single individual, drop the index $i$ and set $T=\int_0^1 Z(u)\,du$. For $U\sim\mathrm{Unif}(0,1)$ independent of the block, $Z(U)$ has conditional density $\widehat f_h$, so $T=\int_0^1 s\widehat f_h(s)\,ds$. Define
\[
  g_h(x) = \int_0^1 \big(s-\tfrac12\big)K_h(s,x)\,ds,
  \qquad
  B_m = \frac{1}{m}\sum_{j=1}^m b_h(X_j).
\]
Then $|g_h|\le b_h/2\le 1$, and \eqref{eq:comparison-pm-density} yields
\[
  T - \tfrac12 = \frac{1}{mB_m}\sum_{j=1}^m g_h(X_j).
\]
Substituting $1-x$ for $x$ in the integral defining $w_h$ gives $w_h(1-s)=w_h(s)$, hence $K_h(1-s,1-x)=K_h(s,x)$. Changing $s$ to $1-s$ in the definitions of $b_h$ and $g_h$ then gives
\[
  b_h(1-x) = b_h(x),
  \qquad
  g_h(1-x) = -g_h(x).
\]
In particular, $B_m$ depends on the observations only through their distances from $1/2$. Reflecting all observations $X_j\mapsto 1-X_j$ preserves their joint uniform distribution and maps $T$ to $1-T$, so $\mathbb E_Q[T]=1/2$.

For $j\ne\ell$, reflecting $X_j$ alone preserves both the joint distribution and $B_m$, while reversing the sign of $g_h(X_j)g_h(X_\ell)/B_m^2$, whose expectation therefore vanishes. Expanding $(T-1/2)^2$ and using exchangeability for the diagonal terms yields
\begin{equation}
  m\,\mathrm{Var}_Q(T)
  = \mathbb E_Q\left[\frac{g_h(X_1)^2}{B_m^2}\right].
  \label{eq:comparison-pm-variance}
\end{equation}

For $h\le 1/4$ and $x\in[2h,1-2h]$, the support of $k_h(\cdot-x)$ lies inside $[h,1-h]$, where $w_h\equiv 1$; for such $x$, we have $b_h(x)=1$ and, since $k$ is symmetric, $g_h(x)=x-1/2$. The complement $I\setminus[2h,1-2h]$ has length $4h$. Since $1/2\le b_h\le 2$, we have $|b_h-1|\le 1$, so the uniform distribution of $X_1$ gives
\[
  \mathbb E_Q|B_m - 1|
  \le \mathbb E_Q|b_h(X_1) - 1|
  \le 4h.
\]
The map $z\mapsto z^{-2}$ is $16$-Lipschitz on $[1/2,2]$, while $|g_h(x)^2-(x-1/2)^2|$ vanishes on $[2h,1-2h]$ and is at most $1$ on its complement. Since $|g_h|\le 1$, replacing $B_m^{-2}$ by $1$ in \eqref{eq:comparison-pm-variance} changes the expectation by at most $\mathbb E_Q|B_m^{-2}-1|$, yielding
\[
  \mathbb E_Q\big|B_m^{-2}-1\big| \le 64h,
  \qquad
  \left|\mathbb E_Q\big[g_h(X_1)^2\big] - \frac{1}{12}\right| \le 4h,
  \qquad
  \left|m\,\mathrm{Var}_Q(T) - \frac{1}{12}\right| \le 68h.
\]

Finally, let $T_i=\int_0^1 Z_i(u)\,du$ and $\bar T=n^{-1}\sum_{i=1}^n T_i$. For $d\in\{n-1,n\}$, the inner product of $d^{-1}\sum_{i=1}^n (Z_i-\bar Z)^{\otimes 2}$ with the unit kernel $\mathbf 1\otimes\mathbf 1$ equals $d^{-1}\sum_{i=1}^n (T_i-\bar T)^2\ge 0$. Because $C_Q=0$, Cauchy--Schwarz and the sample variance identity give
\[
  \mathbb E_Q\left[\left\|\frac{1}{d}\sum_{i=1}^n (Z_i - \bar Z)^{\otimes 2} - C_Q\right\|_2\right]
  \ge \frac{n-1}{d}\,\mathrm{Var}_Q(T).
\]

Choose $m_0$ depending only on $(h_m)$ so that $h_m\le 1/1632$ for all $m\ge m_0$ (hence $h_m\le 1/4$ and $68h_m\le 1/24$). Then $\mathrm{Var}_Q(T)\ge 1/(24m)$ for all $m\ge m_0$, independently of $k,n,\alpha,a_*,M_f$. Since $(n-1)/d\ge 1/2$ for every $n\ge 2$, the bound $(48m)^{-1}$ follows for both denominators.
\end{proof}

In the sparse regime $m\le\min\{\log(2n),\,n^{1/(2+2\alpha)}\}$, Corollary~\ref{cor:upper-bounds} gives a covariance risk of order $m^{-(1+\alpha)}=o(m^{-1})$ as $m\to\infty$, so the boundary-corrected smoothed covariance estimator \eqref{eq:comparison-pm-cov} is strictly suboptimal for every $\alpha>0$. This lower bound concerns the specific reconstruction \eqref{eq:comparison-pm-density} and reflects the same within-individual sampling-covariance mechanism seen in Proposition~\ref{prop:subopt-uniform}.

\section{Proofs for Section~\ref{sec:lower-bounds}}
\label{sec:proofs-lower}

This appendix contains the complete proofs of Lemma~\ref{lem:lb-engine} and Propositions~\ref{prop:lb-regular}--\ref{prop:lb-n}, together with the explicit regular and unrestricted constructions and technical lemmas.

\subsection{Proof of the affine moment-matching engine}

We first record the standard two-point and total-variation properties used throughout the section.

\begin{lemma}[Le Cam's bound and total-variation properties]
\label{lem:le-cam}
For any two probability distributions $P_0,P_1$, $d_{\mathrm{TV}}(P_0^{\otimes n},P_1^{\otimes n})\le n\,d_{\mathrm{TV}}(P_0,P_1)$. For conditional distributions $P_{0,s},P_{1,s}$ mixed against a common distribution $\nu(ds)$,
\[
  d_{\mathrm{TV}}\!\left(\int P_{0,s}\,\nu(ds),\,\int P_{1,s}\,\nu(ds)\right)
  \le \int d_{\mathrm{TV}}(P_{0,s},P_{1,s})\,\nu(ds),
\]
and applying a common Markov kernel (in particular, discarding an auxiliary variable) cannot increase total variation distance. Consequently, for every pair $Q_0,Q_1\in\mathcal Q$,
\begin{equation*}
  \begin{aligned}
    R^{\mathrm{bar}}_{n,m}(\mathcal Q)
      &\ge \frac{1}{2}\|q_{\bar\mu_0}-q_{\bar\mu_1}\|_2\,\big(1 - d_{\mathrm{TV}}(P_{Q_0,m}^{\otimes n}, P_{Q_1,m}^{\otimes n})\big),\\
    R^{\mathrm{cov}}_{n,m}(\mathcal Q)
      &\ge \frac{1}{2}\|C_{Q_0}-C_{Q_1}\|_2\,\big(1 - d_{\mathrm{TV}}(P_{Q_0,m}^{\otimes n}, P_{Q_1,m}^{\otimes n})\big).
  \end{aligned}
  \tag{\ref*{eq:le-cam}}
\end{equation*}
\end{lemma}

\begin{proof}
\emph{Tensorization.}
Let $p_0,p_1$ be densities of $P_0,P_1$ with respect to a common dominating measure $\lambda$. By the telescoping identity
\[
  \prod_{i=1}^n p_0(x_i) - \prod_{i=1}^n p_1(x_i)
  = \sum_{j=1}^n \left(\prod_{i<j} p_0(x_i)\right)\big(p_0(x_j)-p_1(x_j)\big)\left(\prod_{i>j} p_1(x_i)\right),
\]
integrating the absolute value with respect to $\lambda^{\otimes n}$ and dividing by $2$ gives $d_{\mathrm{TV}}(P_0^{\otimes n},P_1^{\otimes n})\le n\,d_{\mathrm{TV}}(P_0,P_1)$.

\emph{Mixtures and data processing.}
The mixture inequality and the data-processing property follow directly from the triangle inequality under the integral.

\emph{Le Cam's two-point bound.}
Let $p_{Q_0,m},p_{Q_1,m}$ be densities of $P_{Q_0,m},P_{Q_1,m}$ with respect to a common dominating measure $\lambda$ on $I^m$. For any measurable barycenter estimator $\widehat q$, the triangle inequality gives
\[
  \mathbb E_{Q_0}\|\widehat q-q_{\bar\mu_0}\|_2 + \mathbb E_{Q_1}\|\widehat q-q_{\bar\mu_1}\|_2
  \ge \|q_{\bar\mu_0}-q_{\bar\mu_1}\|_2\int \min(p_{Q_0,m}^{\otimes n},p_{Q_1,m}^{\otimes n})\,d\lambda^{\otimes n},
\]
and the last integral equals $1-d_{\mathrm{TV}}(P_{Q_0,m}^{\otimes n},P_{Q_1,m}^{\otimes n})$. Bounding the maximum of the two risks below by half their sum and taking the infimum over $\widehat q$ yields the first inequality in \eqref{eq:le-cam}; the identical calculation for any measurable covariance estimator $\widehat C$ yields the second.
\end{proof}

\begin{restated}{Lemma}{lem:lb-engine}{Affine moment-matching engine}
Fix $b>0$, $a_0>0$, $B>0$, and $c_0>0$. Suppose that for the target under consideration (barycenter or covariance), for every even integer $N\ge 4$ and every $0<a\le a_0$, there exist two population distributions $Q_0,Q_1\in\mathcal Q$ (built from an affine family that may depend on $N$ and $a$, with uniform constants $a_0,B,c_0$) satisfying:
\begin{enumerate}
  \item \emph{Conditionally affine individual family.} Under both $Q_0$ and $Q_1$, a random individual distribution is generated as $\mu_{S,T}$, where an auxiliary random variable $S$ has the same distribution under $Q_0$ and $Q_1$, and conditional on $S$ the family $(\mu_{S,t})_{|t|\le a}$ satisfies
  \begin{equation*}
    d\mu_{S,t}=(1+t\zeta_S)\,d\mu_{S,0},
    \qquad
    1+t\zeta_S\ge 0,
    \quad
    \mathbb E_{\mu_{S,0}}[\zeta_S]=0,
    \quad
    \mathbb E_{\mu_{S,0}}[\zeta_S^2]\le B.
    \tag{\ref*{eq:prop-affine}}
  \end{equation*}
  \item \emph{Moment matching.} Conditional on $S$, the distributions $\pi_{0,S}$ and $\pi_{1,S}$ of $T$ under $Q_0$ and $Q_1$ are supported on $[-a,a]$ and share all moments up to degree $N-1$:
  \begin{equation*}
    \mathbb E_{\pi_{0,S}}\big[T^k\big] = \mathbb E_{\pi_{1,S}}\big[T^k\big],
    \qquad k=1,\ldots,N-1.
    \tag{\ref*{eq:prop-moments}}
  \end{equation*}
  \item \emph{Target separation.} The population targets satisfy
  \begin{equation*}
    \|q_{\bar\mu_0}-q_{\bar\mu_1}\|_2 \ge c_0\left(\frac{a}{N}\right)^b
    \qquad
    \left(\text{respectively, } \|C_{Q_0}-C_{Q_1}\|_2 \ge c_0\left(\frac{a}{N}\right)^b\right).
    \tag{\ref*{eq:prop-sep}}
  \end{equation*}
\end{enumerate}
Then, for all $n\ge 2$ and $m\ge 1$,
\begin{gather*}
  R^{\mathrm{bar}}_{n,m}(\mathcal Q)
  \ge c\big(m^{-b} + \{m\log(2n)\}^{-b/2}\big)\\
  \big(\text{respectively, }
  R^{\mathrm{cov}}_{n,m}(\mathcal Q)
  \ge c\big(m^{-b} + \{m\log(2n)\}^{-b/2}\big)\big),
\end{gather*}
for a constant $c>0$ depending only on $(b,a_0,B,c_0)$.
\end{restated}

\begin{proof}[Proof of Lemma~\ref{lem:lb-engine}]
We prove the bound for $R^{\mathrm{bar}}_{n,m}(\mathcal Q)$ under $\|q_{\bar\mu_0}-q_{\bar\mu_1}\|_2\ge c_0(a/N)^b$; the argument for $R^{\mathrm{cov}}_{n,m}(\mathcal Q)$ under $\|C_{Q_0}-C_{Q_1}\|_2\ge c_0(a/N)^b$ is identical, using the second inequality in \eqref{eq:le-cam}.

\emph{Conditional likelihood-ratio expansion.}
Fix an even integer $N\ge 4$ and $0<a\le a_0$, and let $Q_0,Q_1\in\mathcal Q$ satisfy Assumptions~1--3 (with measurable kernels $\mu_{s,0},\pi_{e,s}$ and measurable score $(s,x)\mapsto\zeta_s(x)$, Assumptions~1--2 holding almost surely in $S$). Condition on $S$. For $e\in\{0,1\}$, since $1+t\zeta_S\ge 0$ on the support of $\pi_{e,S}$ by \eqref{eq:prop-affine} (Assumption~1), Tonelli's theorem implies that the conditional distribution $P_{Q_e,m\mid S}$ of a block $(X_1,\ldots,X_m)$ given $S$ has density
\[
  L_{e,S}(x_1,\ldots,x_m)
  = \mathbb E_{\pi_{e,S}}\!\left[\prod_{j=1}^m\big(1+T\zeta_S(x_j)\big)\right]
\]
with respect to $\mu_{S,0}^{\otimes m}$. Expanding the product over all subsets $E\subset\{1,\ldots,m\}$ gives
\[
  L_{0,S}(x_1,\ldots,x_m) - L_{1,S}(x_1,\ldots,x_m)
  = \sum_{E\subset\{1,\ldots,m\}}
    \big(\mathbb E_{\pi_{0,S}}[T^{|E|}]-\mathbb E_{\pi_{1,S}}[T^{|E|}]\big)
    \prod_{j\in E}\zeta_S(x_j).
\]
The $|E|=0$ term vanishes because $\pi_{0,S}$ and $\pi_{1,S}$ are probability distributions, and every term with $1\le |E|<N$ vanishes by \eqref{eq:prop-moments} (Assumption~2).

Under $\mu_{S,0}^{\otimes m}$, by \eqref{eq:prop-affine} (Assumption~1), the scores $\zeta_S(X_j)$ ($1\le j\le m$) are i.i.d.\ with mean zero and second moment $\mathbb E_{\mu_{S,0}}[\zeta_S^2]\le B$. For two distinct subsets $E\ne E'$, picking an index in their symmetric difference kills the expectation of the product, so
\[
  \mathbb E_{\mu_{S,0}^{\otimes m}}\!\left[\prod_{j\in E}\zeta_S(X_j)\prod_{j'\in E'}\zeta_S(X_{j'})\right]
  = \mathbf 1_{\{E=E'\}}\big(\mathbb E_{\mu_{S,0}}[\zeta_S^2]\big)^{|E|}.
\]
Counting the $\binom{m}{k}$ subsets of size $k$ establishes the exact squared-$L^2$ identity in \eqref{eq:affine-chi2}:
\[
  \mathbb E_{\mu_{S,0}^{\otimes m}}\big[(L_{0,S}-L_{1,S})^2\big]
  = \sum_{k=N}^m \binom{m}{k}\big(\mathbb E_{\mu_{S,0}}[\zeta_S^2]\big)^k
    \big(\mathbb E_{\pi_{0,S}}[T^k]-\mathbb E_{\pi_{1,S}}[T^k]\big)^2.
\]

\emph{Total-variation bounds.}
Since $\pi_{0,S}$ and $\pi_{1,S}$ are supported on $[-a,a]$, we have $|\mathbb E_{\pi_{0,S}}[T^k]-\mathbb E_{\pi_{1,S}}[T^k]|\le 2a^k$. Using $\binom{m}{k}\le (em/k)^k$ therefore gives the upper bound in \eqref{eq:affine-chi2}:
\[
  \mathbb E_{\mu_{S,0}^{\otimes m}}\big[(L_{0,S}-L_{1,S})^2\big]
  \le 4\sum_{k=N}^m \left(\frac{emBa^2}{k}\right)^k.
\]
If $N>m$, the sum is empty, so $L_{0,S}=L_{1,S}$ almost surely and hence $d_{\mathrm{TV}}(P_{Q_0,m\mid S},P_{Q_1,m\mid S})=0$.

If $ma^2\le\kappa_0 N$ with $\kappa_0:=(16eB)^{-1}$, then $emBa^2/k\le 1/16$ for every $k\ge N$, whence
\[
  \mathbb E_{\mu_{S,0}^{\otimes m}}\big[(L_{0,S}-L_{1,S})^2\big]
  \le 4\sum_{k=N}^\infty 16^{-k}
  = \frac{64}{15}\,16^{-N}.
\]
By Cauchy--Schwarz,
\[
  d_{\mathrm{TV}}(P_{Q_0,m\mid S},P_{Q_1,m\mid S})
  = \frac{1}{2}\mathbb E_{\mu_{S,0}^{\otimes m}}\big|L_{0,S}-L_{1,S}\big|
  \le \frac{4}{\sqrt{15}}\,4^{-N}
  \le 2\cdot 4^{-N}.
\]
Because $S$ has the same distribution under $Q_0$ and $Q_1$, Lemma~\ref{lem:le-cam} gives $P_{Q_0,m}=P_{Q_1,m}$ whenever $N>m$, and $d_{\mathrm{TV}}(P_{Q_0,m},P_{Q_1,m})\le 2\cdot 4^{-N}$ whenever $ma^2\le\kappa_0 N$.

\emph{Choice of $(N,a)$.}
We now apply \eqref{eq:le-cam} at two choices of $(N,a)$:
\begin{itemize}
  \item \emph{Exact obstruction ($m^{-b}$).} Take $a=a_0$ and let $N_{\mathrm{ex}}$ be the smallest even integer at least $\max\{4,m+1\}$. Then $N_{\mathrm{ex}}>m$ and $N_{\mathrm{ex}}\le m+4\le 5m$. Thus $P_{Q_0,m}^{\otimes n}=P_{Q_1,m}^{\otimes n}$ for every $n\ge 2$, and \eqref{eq:le-cam} with \eqref{eq:prop-sep} (Assumption~3) yields
  \begin{equation}
    R^{\mathrm{bar}}_{n,m}(\mathcal Q)
    \ge \frac{c_0}{2}\left(\frac{a_0}{N_{\mathrm{ex}}}\right)^b
    \ge \frac{c_0}{2}\left(\frac{a_0}{5}\right)^b m^{-b}.
    \label{eq:lb-exact-term}
  \end{equation}
  \item \emph{Approximate obstruction ($\{m\log(2n)\}^{-b/2}$).} Let $N$ be the smallest even integer at least $\max\{4,2\log(2n)\}$. Since $n\ge 2$, we have $\log(8n)=\log 4+\log(2n)\le 2\log(2n)\le N\le 4\log(2n)$ and
  \[
    N\log 4 \ge 2\log(2n)\log 4 > \log(8n),
    \qquad\text{hence}\qquad
    2n\cdot 4^{-N} \le \frac{1}{4}.
  \]
  If $m\ge N$, set $\kappa:=\min\{\kappa_0,a_0^2\}$ and $a:=\sqrt{\kappa N/m}$. Then $a\le\sqrt\kappa\le a_0$ and $ma^2=\kappa N\le\kappa_0 N$, so Lemma~\ref{lem:le-cam} yields $d_{\mathrm{TV}}(P_{Q_0,m}^{\otimes n},P_{Q_1,m}^{\otimes n})\le 2n\cdot 4^{-N}\le 1/4$. Applying \eqref{eq:le-cam} with \eqref{eq:prop-sep} (Assumption~3) gives
  \[
    R^{\mathrm{bar}}_{n,m}(\mathcal Q)
    \ge \frac{3c_0}{8}\left(\frac{a}{N}\right)^b
    = \frac{3c_0}{8}\kappa^{b/2}(mN)^{-b/2}
    \ge \frac{3c_0}{8}\left(\frac{\kappa}{4}\right)^{b/2}\{m\log(2n)\}^{-b/2}.
  \]
  If instead $m<N$, then $m<4\log(2n)$ and hence $m^{-b}>2^{-b}\{m\log(2n)\}^{-b/2}$, so \eqref{eq:lb-exact-term} already implies the second bound up to the factor $2^{-b}$.
\end{itemize}
Averaging the two lower bounds completes the proof.
\end{proof}

\subsection{Proof of Proposition~\ref{prop:lb-regular} (regular densities)}
\label{subsec:app-lb-regular}

Throughout this subsection, we fix the disjoint subintervals $I_0=[1/8,1/4]$ and $J_0=[21/32,23/32]$ together with smooth cutoff functions $\psi,\chi_1,\chi_2\colon I\to[0,1]$ such that $\mathrm{supp}(\psi)\subset(1/2,7/8)$ with $\psi\equiv 1$ on $[5/8,3/4]$, $\mathrm{supp}(\chi_1)\subset(1/32,3/8)$ with $\chi_1\equiv 1$ on $[1/16,5/16]$, and $\mathrm{supp}(\chi_2)\subset(1/2,15/16)$ with $\chi_2\equiv 1$ on $[3/5,4/5]$. For $0<h\le 1$ and $\varepsilon>0$ small enough to ensure strict monotonicity uniformly in $h$ (Lemma~\ref{lem:oscillation}), define the oscillatory baseline quantile
\begin{equation}
  q_h(u) = u + \varepsilon h^{1+\alpha}\psi(u)\sin\!\left(\frac{\pi u}{h}\right),
  \qquad u\in I,
  \label{eq:osc-quantile}
\end{equation}
its inverse $F_h=q_h^{-1}$, the affine distribution-function and density family (for $S\in\{-1,1\}$ and $|t|\le a_0$)
\begin{equation}
  F_{S,t}(x) = F_h(x) + S\delta\chi_1(x) + t\chi_2(x),
  \qquad
  f_{S,t}(x) = F'_h(x) + S\delta\chi'_1(x) + t\chi'_2(x),
  \label{eq:reg-family}
\end{equation}
the local quantile expressions to be verified below,
\begin{equation}
  q_{S,t}(u) = u - S\delta \quad (u\in I_0),
  \qquad
  q_{S,t}(v) = v - t + \varepsilon h^{1+\alpha}\sin\!\left(\frac{\pi(v-t)}{h}\right) \quad (v\in J_0),
  \label{eq:reg-zones}
\end{equation}
and, for even $N\ge 4$ and $a>0$ with $t_j=-a+j\cdot(2a/N)$ ($0\le j\le N$), the binomial-parity distributions
\begin{equation}
  \pi_+ = 2^{1-N}\sum_{\substack{0\le j\le N\\ j\text{ even}}}\binom{N}{j}\delta_{t_j},
  \qquad
  \pi_- = 2^{1-N}\sum_{\substack{0\le j\le N\\ j\text{ odd}}}\binom{N}{j}\delta_{t_j}.
  \label{eq:binom-parities}
\end{equation}

\begin{lemma}[Local $C^{1+\alpha}$ inversion near the identity]
\label{lem:local-inversion}
Fix $\alpha>0$. Let $q\colon I\to I$ be a $C^{1+\alpha}$ diffeomorphism with $q(0)=0$, $q(1)=1$, $q'\ge 1/2$, and $\|q-\mathrm{id}\|_{C^{1+\alpha}}\le \varepsilon'\le 1$. Then $F=q^{-1}$ satisfies $\|F-\mathrm{id}\|_{C^{1+\alpha}}\le C_\alpha\varepsilon'$ and its density $f=F'$ satisfies $\|f-1\|_{C^\alpha}\le C_\alpha\varepsilon'$, for a constant $C_\alpha>0$ depending only on $\alpha$.
\end{lemma}

\begin{proof}
Write $k=\lfloor\alpha\rfloor\ge 0$ and $\beta=\alpha-k\in[0,1)$. Since $q(F(x))=x$, we have
\[
  F(x)-x = -(q-\mathrm{id})(F(x)),
  \qquad
  F' = \frac{1}{q'\circ F},
  \qquad
  F'-1 = -\frac{q'\circ F - 1}{q'\circ F}.
\]
Because $q'\ge 1/2$, this gives $\|F-\mathrm{id}\|_\infty\le\varepsilon'$, $\|F'\|_\infty\le 2$, and $\|F'-1\|_\infty\le 2\varepsilon'$.

Differentiating $q(F(x))=x$ repeatedly shows by induction on $j\ge 2$ that
\begin{equation}
  q'(F(x))F^{(j)}(x)
  + \sum c_{j,\ell,m_1,\ldots,m_\ell}\,q^{(\ell)}(F(x))\prod_{r=1}^\ell F^{(m_r)}(x)
  = 0,
  \label{eq:faa-di-bruno}
\end{equation}
where each term in the finite sum has $2\le\ell\le j$ and $1\le m_r\le j-1$ with coefficients depending only on $j$. Since $q'\ge 1/2$, $\|F'\|_\infty\le 2$, and $\|q^{(\ell)}\|_\infty\le\varepsilon'\le 1$ for $2\le\ell\le k+1$, induction on $j=2,\ldots,k+1$ gives $\|F^{(j)}\|_\infty\le C_j\varepsilon'$. This proves the claim when $\beta=0$.

Suppose now that $0<\beta<1$. Since $F$ is $2$-Lipschitz, for $k=0$ we have, for all $x\ne y$ in $I$,
\[
  \frac{|(F'-1)(x)-(F'-1)(y)|}{|x-y|^\beta}
  = \frac{|q'(F(y))-q'(F(x))|}{q'(F(x))q'(F(y))|x-y|^\beta}
  \le 4\cdot 2^\beta \|q-\mathrm{id}\|_{C^{1+\beta}}
  \le 8\varepsilon'.
\]

For $k\ge 1$, isolate $F^{(k+1)}$ in \eqref{eq:faa-di-bruno} for $j=k+1$. Its factors satisfy:
\begin{itemize}
  \item each $q^{(\ell)}\circ F$ ($2\le\ell\le k+1$) has supremum norm at most $\varepsilon'$ and $\beta$-H\"older seminorm at most $2\varepsilon'$ (using $[q^{(k+1)}]_\beta\le\varepsilon'$ when $\ell=k+1$, and $\|q^{(\ell+1)}\|_\infty\le\varepsilon'$ when $\ell\le k$, together with $2$-Lipschitzness of $F$);
  \item each $F^{(m_r)}$ ($1\le m_r\le k$) has bounded supremum norm and is Lipschitz with constant $\|F^{(m_r+1)}\|_\infty\le C_{k+1}$;
  \item $(q'\circ F)^{-1}$ has supremum norm at most $2$ and Lipschitz constant at most $8\varepsilon'\le 8$.
\end{itemize}
Since the $\beta$-H\"older seminorm satisfies $[uv]_\beta\le\|u\|_\infty[v]_\beta+\|v\|_\infty[u]_\beta$, every term in $F^{(k+1)}$ has $\beta$-H\"older seminorm at most $C'_\alpha\varepsilon'$. Thus $\|F-\mathrm{id}\|_{C^{1+\alpha}}\le C_\alpha\varepsilon'$, and hence $\|f-1\|_{C^\alpha}\le \|F-\mathrm{id}\|_{C^{1+\alpha}}\le C_\alpha\varepsilon'$.
\end{proof}

\begin{lemma}[Uniform regularity of the oscillatory family]
\label{lem:oscillation}
For $\alpha>0$ and the smooth cutoff $\psi$ specified above, the function $q_h$ in \eqref{eq:osc-quantile} satisfies $\|q_h-\mathrm{id}\|_{C^{1+\alpha}}\le C_{\alpha,\psi}\varepsilon$ uniformly over $0<h\le 1$. Consequently, there exist positive constants $\varepsilon\le 1/128$, $\delta\le 1/32$, and $a_0\le 1/64$, depending only on $(\alpha,a_*,M_f)$, such that for every $0<h\le 1$, $S\in\{-1,1\}$, and $|t|\le a_0$, $q_h$ is an increasing diffeomorphism of $I$ with $1/2\le q'_h\le 3/2$ and the density $f_{S,t}$ in \eqref{eq:reg-family} satisfies $f_{S,t}\ge\max\{a_*,1/2\}$, $\|f_{S,t}\|_{C^\alpha}\le M_f$, and $\int_0^1 f_{S,t}(x)\,dx=1$.
\end{lemma}

\begin{proof}
Set $r_h(u)=q_h(u)-u=\varepsilon h^{1+\alpha}\psi(u)\sin(\pi u/h)$, $k=\lfloor 1+\alpha\rfloor\ge 1$, and $\beta=1+\alpha-k\in[0,1)$. By the Leibniz rule, for $0\le j\le k$,
\[
  r_h^{(j)}(u)
  = \varepsilon\sum_{\ell=0}^j \binom{j}{\ell}\pi^\ell h^{1+\alpha-\ell}\psi^{(j-\ell)}(u)\sin\!\left(\frac{\pi u}{h}+\frac{\ell\pi}{2}\right).
\]
Since $1+\alpha-\ell\ge\beta\ge 0$ and $h\le 1$, every derivative satisfies $\|r_h^{(j)}\|_\infty\le C_{\alpha,\psi}\varepsilon$.

When $\beta>0$, for $j=k$ and any $u,v\in I$, the elementary bound
\[
  \left|\sin\!\left(\frac{\pi u}{h}+\phi\right) - \sin\!\left(\frac{\pi v}{h}+\phi\right)\right|
  \le \min\!\left\{2,\,\frac{\pi|u-v|}{h}\right\}
  \le 2^{1-\beta}\pi^\beta h^{-\beta}|u-v|^\beta
\]
cancels $h^\beta$ from $h^{1+\alpha-\ell}=h^{k-\ell+\beta}$, leaving $h^{k-\ell}\le 1$. Meanwhile, $|\psi^{(k-\ell)}(u)-\psi^{(k-\ell)}(v)|\le\|\psi^{(k-\ell+1)}\|_\infty|u-v|^\beta$ is multiplied by $h^{k-\ell+\beta}\le 1$. Hence $\|q_h-\mathrm{id}\|_{C^{1+\alpha}}\le C_{\alpha,\psi}\varepsilon$.

Take $\varepsilon>0$ small enough that $C_{\alpha,\psi}\varepsilon\le 1/2$ and $\varepsilon\le 1/128$. Then $1/2\le q'_h\le 3/2$ and $q_h(0)=0,q_h(1)=1$ (as $\psi$ vanishes near $0,1$), so Lemma~\ref{lem:local-inversion} gives $\|F'_h-1\|_{C^\alpha}\le C'_{\alpha,\psi}\varepsilon$. In \eqref{eq:reg-family},
\[
  \|f_{S,t}-1\|_{C^\alpha}
  \le C'_{\alpha,\psi}\varepsilon + \delta\|\chi'_1\|_{C^\alpha} + a_0\|\chi'_2\|_{C^\alpha}.
\]
Choosing $\varepsilon\le 1/128$, $\delta\le 1/32$, and $a_0\le 1/64$ small enough that the right-hand side is at most $\min\{1-a_*,M_f-1,1/2\}$ (which is positive since $0<a_*<1$ and $M_f>1$) gives $f_{S,t}\ge\max\{a_*,1/2\}$ and $\|f_{S,t}\|_{C^\alpha}\le 1+\|f_{S,t}-1\|_{C^\alpha}\le M_f$. Finally, $\int_0^1 f_{S,t}(x)\,dx=F_{S,t}(1)-F_{S,t}(0)=1$ because $\chi_1,\chi_2$ vanish at $0$ and $1$.
\end{proof}

\begin{lemma}[Explicit quantile zones and binomial moment matching]
\label{lem:reg-zones-parities}
With the constants of Lemma~\ref{lem:oscillation}, the quantile $q_{S,t}=F_{S,t}^{-1}$ satisfies \eqref{eq:reg-zones} on $I_0=[1/8,1/4]$ and $J_0=[21/32,23/32]$. Moreover, for every even integer $N\ge 4$ and $a>0$, the distributions $\pi_+,\pi_-$ in \eqref{eq:binom-parities} are probability distributions on $[-a,a]$ sharing all moments up to degree $N-1$.
\end{lemma}

\begin{proof}
\emph{Zone $I_0$.}
For $u\in I_0=[1/8,1/4]$, set $x=u-S\delta$. Since $\delta\le 1/32$, we have $x\in[3/32,9/32]\subset[1/16,5/16]$, where $\chi_1(x)=1$, $\chi_2(x)=0$, and $\psi(x)=0$ (so $F_h(x)=x$). Thus $F_{S,t}(x)=x+S\delta=u$, proving the first identity in \eqref{eq:reg-zones}.

\emph{Zone $J_0$.}
For $v\in J_0=[21/32,23/32]$ and $|t|\le a_0\le 1/64$, we have $v-t\in[41/64,47/64]\subset[5/8,3/4]$, so $\psi(v-t)=1$. Setting $x=q_h(v-t)$, we have $|x-(v-t)|\le\varepsilon h^{1+\alpha}\le 1/128$, whence $x\in[81/128,95/128]\subset[3/5,4/5]$, where $\chi_2(x)=1$ and $\chi_1(x)=0$. Therefore $F_{S,t}(x)=F_h(q_h(v-t))+t=v$, which yields $q_{S,t}(v)=q_h(v-t)$ and proves the second identity in \eqref{eq:reg-zones}.

\emph{Binomial parities.}
For \eqref{eq:binom-parities}, adding and subtracting $(1+1)^N$ and $(1-1)^N$ shows that both the even and odd binomial sums equal $2^{N-1}$, so $\pi_+,\pi_-$ are probability distributions on $[-a,a]$. For any polynomial $P$, the forward difference $(\Delta P)(j)=P(j+1)-P(j)$ lowers the degree by at least one, so
\[
  (\Delta^N P)(0)
  = \sum_{j=0}^N (-1)^{N-j}\binom{N}{j}P(j)
  = 0
  \qquad\text{whenever }\deg P < N.
\]
Applying this identity to $P(j)=(-a+2aj/N)^k$ for $1\le k\le N-1$ gives $\mathbb E_{\pi_+}[T^k]=\mathbb E_{\pi_-}[T^k]$.
\end{proof}

\begin{restated}{Proposition}{prop:lb-regular}{Finite-$m$ lower bounds on $\mathcal D_\alpha(a_*,M_f)$}
Fix $\alpha>0$, $0<a_*<1$, and $M_f>1$. For all $n\ge 2$ and $m\ge 1$,
\[
  \min\!\big\{R^{\mathrm{bar}}_{n,m}(\mathcal D_\alpha(a_*,M_f)),\,R^{\mathrm{cov}}_{n,m}(\mathcal D_\alpha(a_*,M_f))\big\}
  \gtrsim_{\alpha,a_*,M_f} m^{-(1+\alpha)} + \{m\log(2n)\}^{-(1+\alpha)/2}.
\]
\end{restated}

\begin{proof}[Proof of Proposition~\ref{prop:lb-regular}]
Fix the constants $\varepsilon,\delta,a_0$ from Lemma~\ref{lem:oscillation}, and let $N\ge 4$ be even and $0<a\le a_0$. Set $h=2a/N\le 2(1/64)/4=1/128$, and let $\pi_+,\pi_-$ be defined by \eqref{eq:binom-parities}. By Lemma~\ref{lem:oscillation}, every density $f_{S,t}$ satisfies $f_{S,t}\ge a_*$ and $\|f_{S,t}\|_{C^\alpha}\le M_f$, so any population distribution supported on this family belongs to $\mathcal D_\alpha(a_*,M_f)$.

Conditional on $S$, \eqref{eq:reg-family} satisfies $f_{S,t}(x)=(1+t\zeta_S(x))f_{S,0}(x)$ with $\zeta_S=\chi'_2/f_{S,0}$. Since $\chi_2(0)=\chi_2(1)=0$ and $f_{S,0}\ge 1/2$, we have
\[
  \mathbb E_{f_{S,0}}[\zeta_S] = \int_0^1 \chi'_2(x)\,dx = 0,
  \qquad
  \mathbb E_{f_{S,0}}[\zeta_S^2]
  = \int_0^1 \frac{\chi'_2(x)^2}{f_{S,0}(x)}\,dx
  \le 2\int_0^1 \chi'_2(x)^2\,dx =: B,
\]
independently of $S,N,a$.

For every $v\in J_0$ and $0\le j\le N$, writing $t_j=-a+jh$ gives $\pi(v-t_j)/h=\pi v/h+\pi N/2-j\pi$, so $\sin(\pi(v-t_j)/h)=(-1)^j\sin(\pi v/h+\pi N/2)$. By Lemma~\ref{lem:reg-zones-parities}, $\mathbb E_{\pi_+}[v-T]=\mathbb E_{\pi_-}[v-T]$, while the sine terms add with weights $2^{1-N}\binom{N}{j}$, establishing
\begin{equation}
  \mathbb E_{\pi_+}\big[q_{S,T}(v)\big] - \mathbb E_{\pi_-}\big[q_{S,T}(v)\big]
  = 2\varepsilon h^{1+\alpha}\sin\!\left(\frac{\pi v}{h}+\frac{\pi N}{2}\right),
  \qquad v\in J_0.
  \label{eq:reg-phase-add}
\end{equation}
For any phase $\phi$, since $|J_0|=1/16$ and $h\le 1/128$,
\[
  \int_{J_0}\sin^2\!\left(\frac{\pi v}{h}+\phi\right)dv
  = \frac{|J_0|}{2} - \left[\frac{h}{4\pi}\sin\!\left(\frac{2\pi v}{h}+2\phi\right)\right]_{21/32}^{23/32}
  \ge \frac{1}{32} - \frac{h}{2\pi}
  \ge \frac{1}{64}.
\]
\begin{itemize}
  \item \emph{Barycenter.} Fix $S=+1$ and take $T\sim\pi_+$ under $Q_0$ and $T\sim\pi_-$ under $Q_1$. By \eqref{eq:reg-phase-add}, $q_{\bar\mu_0}(v)-q_{\bar\mu_1}(v)=2\varepsilon h^{1+\alpha}\sin(\pi v/h+\pi N/2)$ on $J_0$, so $\|q_{\bar\mu_0}-q_{\bar\mu_1}\|_2\ge \frac{\varepsilon}{4}h^{1+\alpha}=\frac{\varepsilon 2^{1+\alpha}}{4}(a/N)^{1+\alpha}$.
  \item \emph{Covariance.} Take $S\in\{-1,1\}$ uniformly; set $(T\mid S=+1)\sim\pi_+$, $(T\mid S=-1)\sim\pi_-$ under $Q_0$, and swap the two conditional distributions under $Q_1$. Because $\psi,\chi_1,\chi_2$ vanish at $1/2$, we have $F_{S,t}(1/2)=F_h(1/2)=1/2$; since $\chi_2=0$ on $[0,1/2]$ and $\chi_1=0$ on $[1/2,1]$, $q_{S,t}(u)$ depends only on $S$ for $u\in(0,1/2]$ and only on $t$ for $u\in[1/2,1)$. Because the marginals of $S$ and $T$ coincide under $Q_0$ and $Q_1$, the barycenter $q_{\bar\mu}$ is identical everywhere on $(0,1)$.

  On $I_0$, $q_{S,T}(u)-q_{\bar\mu}(u)=-S\delta$ by \eqref{eq:reg-zones}; on $J_0$, $q_{S,T}(v)$ does not depend on $S$. Since $\mathbb E_{Q_e}[S]=0$, for all $(u,v)\in I_0\times J_0$,
  \[
    C_{Q_e}(u,v)
    = -\delta\,\mathbb E_{Q_e}\big[S\,q_{S,T}(v)\big]
    = (-1)^{e+1}\frac{\delta}{2}\Big(\mathbb E_{\pi_+}\big[q_{+1,T}(v)\big] - \mathbb E_{\pi_-}\big[q_{+1,T}(v)\big]\Big).
  \]
  By \eqref{eq:reg-phase-add}, $(C_{Q_0}-C_{Q_1})(u,v)=-2\delta\varepsilon h^{1+\alpha}\sin(\pi v/h+\pi N/2)$ on $I_0\times J_0$. Since $|I_0|=1/8$, integrating its square over $I_0\times J_0$ gives $\|C_{Q_0}-C_{Q_1}\|_2\ge \frac{\delta\varepsilon}{8\sqrt 2}h^{1+\alpha}\gtrsim_{\alpha,a_*,M_f}(a/N)^{1+\alpha}$.
\end{itemize}
In both cases, Lemma~\ref{lem:lb-engine} with $b=1+\alpha$ yields the stated lower bound.
\end{proof}

\subsection{Proof of Proposition~\ref{prop:lb-unrestricted} (unrestricted class)}

\begin{lemma}[Moment-matching pair with a central cumulative gap]
\label{lem:chebyshev-plateau}
Set $c_*=1/100$. For every even integer $N\ge 4$ and every $a>0$, there exist two discrete probability distributions $\pi_+,\pi_-$ on $[-a,a]$ whose moments coincide up to degree $N$ and which satisfy
\[
  \pi_+\big((-\infty,x)\big) - \pi_-\big((-\infty,x)\big) \ge \frac{1}{2},
  \qquad x\in(-h,h),
  \qquad h = \frac{c_* a}{N}.
\]
\end{lemma}

\begin{proof}
\emph{Polynomial and moment-matching weights.}
Let $T_N$ be the $N$-th Chebyshev polynomial ($T_N(\cos\theta)=\cos(N\theta)$), with roots $x_j=\cos((2j-1)\pi/(2N))$ for $1\le j\le N$. Because $N$ is even, $\min_j|x_j|=\sin(\pi/(2N))\ge 1/N$. Setting $r_N=c_*/N<1/N$ and adapting \citet{CDKL2022}, the degree-$(N+2)$ even polynomial
\[
  \omega_N(x) = (x^2-r_N^2)T_N(x)
\]
has $N+2$ distinct real roots $\{\pm r_N,x_1,\ldots,x_N\}\subset(-1,1)$.

Define the signed weights $w_z=1/\omega'_N(z)$ at each root $z$ of $\omega_N$. For any polynomial $P$ of degree at most $N$, Lagrange interpolation gives
\[
  P(x) = \sum_z P(z)\frac{\omega_N(x)}{(x-z)\omega'_N(z)}.
\]
Comparing the coefficient of $x^{N+1}$ (zero on the left, nonzero leading coefficient of $\omega_N$ times $\sum_z w_z P(z)$ on the right) yields $\sum_z w_z P(z)=0$.

\emph{Central weights at $\pm r_N$.}
Because $\omega_N$ is even, $\omega'_N$ is odd, so $w_{-z}=-w_z$. At the two central roots $\pm r_N$, we have $\omega'_N(\pm r_N)=\pm 2r_N T_N(r_N)$, and $|T_N(r_N)|\le 1$ gives
\[
  W := |w_{r_N}| = |w_{-r_N}| = \frac{1}{2r_N|T_N(r_N)|} \ge \frac{N}{2c_*}.
\]

\emph{Outer weights at the Chebyshev roots.}
Differentiating $T_N(\cos\theta)=\cos(N\theta)$ at each Chebyshev root $x_j$ yields $|T'_N(x_j)|=N/\sqrt{1-x_j^2}$. Since $|x_j|\ge 1/N$ and $c_*=1/100$, we have $x_j^2-r_N^2\ge x_j^2(1-c_*^2)>\frac{1}{2}x_j^2$, hence
\[
  |w_{x_j}|
  = \frac{\sqrt{1-x_j^2}}{N(x_j^2-r_N^2)}
  \le \frac{2}{Nx_j^2}.
\]
Factoring $T_N(x)=2^{N-1}\prod_{j=1}^N(x-x_j)$ gives $T'_N(x)/T_N(x)=\sum_{j=1}^N(x-x_j)^{-1}$ near $0$; differentiating at $x=0$ yields
\[
  \frac{T''_N(0)}{T_N(0)} - \left(\frac{T'_N(0)}{T_N(0)}\right)^2
  = -\sum_{j=1}^N x_j^{-2}.
\]
Since $N$ is even, $T'_N(0)=0$ and the Chebyshev differential equation $(1-x^2)T''_N(x)-xT'_N(x)+N^2 T_N(x)=0$ gives $T''_N(0)=-N^2 T_N(0)$. Therefore $\sum_{j=1}^N x_j^{-2}=N^2$, and summing the outer-weight bound gives
\[
  \sum_{j=1}^N |w_{x_j}| \le 2N.
\]

\emph{Normalization and cumulative gap.}
Choose the global sign $s_N\in\{-1,1\}$ so that $s_N w_{-r_N}=+W$ (and hence $s_N w_{r_N}=-W$). By antisymmetry, the positive and negative parts of the weights $(s_N w_z)$ have the same total mass
\[
  M_N = W + \frac{1}{2}\sum_{j=1}^N |w_{x_j}| \le W + N.
\]
Normalizing them defines two probability distributions $\tilde\pi_+,\tilde\pi_-$ on $[-1,1]$ whose moments match up to degree $N$, with
\[
  \tilde\pi_+(\{-r_N\}) = \tilde\pi_-(\{r_N\})
  = \frac{W}{M_N}
  \ge \frac{1}{1+N/W}
  \ge \frac{1}{1+2c_*}.
\]
For every $y\in(-r_N,r_N)$, we have $-r_N\in(-\infty,y)$ and $r_N\notin(-\infty,y)$, so $\tilde\pi_+((-\infty,y))\ge W/M_N$ and $\tilde\pi_-((-\infty,y))\le 1-W/M_N$. Subtracting gives
\[
  \tilde\pi_+\big((-\infty,y)\big) - \tilde\pi_-\big((-\infty,y)\big)
  \ge \frac{2W}{M_N} - 1
  \ge \frac{1-2c_*}{1+2c_*}
  = \frac{49}{51}
  \ge \frac{1}{2}.
\]
Pushing $\tilde\pi_+,\tilde\pi_-$ forward by $y\mapsto ay$ produces $\pi_+,\pi_-$ on $[-a,a]$ with the stated properties.
\end{proof}

\begin{restated}{Proposition}{prop:lb-unrestricted}{Finite-$m$ lower bounds on $\mathcal Q_{\mathrm{lib}}$}
For all $n\ge 2$ and $m\ge 1$,
\[
  \min\!\big\{R^{\mathrm{bar}}_{n,m}(\mathcal Q_{\mathrm{lib}}),\,R^{\mathrm{cov}}_{n,m}(\mathcal Q_{\mathrm{lib}})\big\}
  \gtrsim m^{-1/2} + \{m\log(2n)\}^{-1/4},
\]
up to a universal constant.
\end{restated}

\begin{proof}[Proof of Proposition~\ref{prop:lb-unrestricted}]
Fix $a_0=1/8$, an even integer $N\ge 4$, and $0<a\le a_0$, and let $\pi_+,\pi_-$ be the distributions from Lemma~\ref{lem:chebyshev-plateau}, with $h=c_* a/N\le 1/3200$. For $S\in\{-1,1\}$ and $|t|\le a_0$, define the three-atom distribution
\begin{equation}
  \mu_{S,t}
  = \frac{1}{4}\delta_{(1+S)/8}
    + \left(\frac{1}{4}+t\right)\delta_{1/2}
    + \left(\frac{1}{2}-t\right)\delta_{3/4},
  \label{eq:threshold-measure}
\end{equation}
whose atoms lie at $(1+S)/8\in\{0,1/4\}$, $1/2$, and $3/4$ with weights $1/4$, $1/4+t\ge 1/8$, and $1/2-t\ge 3/8$. Its distribution function equals $1/4$ on $[(1+S)/8,1/2)$, $1/2+t$ on $[1/2,3/4)$, and $1$ on $[3/4,1]$, which yields the quantile formula for every $u\in(0,1)$:
\begin{equation}
  q_{S,t}(u)
  = \frac{1+S}{8}\mathbf 1_{(0,1/4]}(u)
    + \frac{1}{2}\mathbf 1_{(1/4,1)}(u)
    + \frac{1}{4}\mathbf 1_{\{t<u-1/2\}}.
  \label{eq:threshold-quantile}
\end{equation}

Conditional on $S$, we have $d\mu_{S,t}=(1+t\zeta_S)\,d\mu_{S,0}$ with
\[
  \zeta_S\big((1+S)/8\big)=0,
  \qquad
  \zeta_S(1/2)=4,
  \qquad
  \zeta_S(3/4)=-2,
\]
satisfying $1+t\zeta_S\ge 1/2>0$, $\mathbb E_{\mu_{S,0}}[\zeta_S]=0$, and $\mathbb E_{\mu_{S,0}}[\zeta_S^2]=\frac{1}{4}\cdot 16+\frac{1}{2}\cdot 4=6$, so \eqref{eq:prop-affine} holds with $B=6$.

By \eqref{eq:threshold-quantile} and Lemma~\ref{lem:chebyshev-plateau}, for all $v\in(1/2-h,1/2+h)\subset(1/4,1)$,
\begin{equation}
  \mathbb E_{\pi_+}\big[q_{S,T}(v)\big] - \mathbb E_{\pi_-}\big[q_{S,T}(v)\big]
  = \frac{1}{4}\Big(\pi_+\big((-\infty,v-1/2)\big) - \pi_-\big((-\infty,v-1/2)\big)\Big)
  \ge \frac{1}{8}.
  \label{eq:chebyshev-gap}
\end{equation}
\begin{itemize}
  \item \emph{Barycenter.} Fix $S=+1$ and take $T\sim\pi_+$ under $Q_0$ versus $T\sim\pi_-$ under $Q_1$. By \eqref{eq:chebyshev-gap}, $q_{\bar\mu_0}(v)-q_{\bar\mu_1}(v)\ge 1/8$ on $(1/2-h,1/2+h)$, so
  \[
    \|q_{\bar\mu_0}-q_{\bar\mu_1}\|_2
    \ge \left(\int_{1/2-h}^{1/2+h}\frac{1}{64}\,dv\right)^{1/2}
    = \frac{\sqrt{2h}}{8}
    = \frac{\sqrt{2c_*}}{8}\left(\frac{a}{N}\right)^{1/2}.
  \]
  \item \emph{Covariance.} Draw $S\in\{-1,1\}$ uniformly; take $(T\mid S=+1)\sim\pi_+$, $(T\mid S=-1)\sim\pi_-$ under $Q_0$, and swap them under $Q_1$. By \eqref{eq:threshold-quantile}, $q_{S,t}(u)$ depends only on $S$ on $(0,1/4]$ and only on $t$ on $(1/4,1)$, so equal marginals of $S$ and $T$ (with $T\sim\bar\pi:=(\pi_++\pi_-)/2$) yield the same barycenter $q_{\bar\mu}$ everywhere on $(0,1)$. By \eqref{eq:threshold-quantile}, the centered quantile is
  \[
    q_{S,T}(u) - q_{\bar\mu}(u)
    = \frac{S}{8}\mathbf 1_{(0,1/4]}(u)
      + \frac{1}{4}\Big(\mathbf 1_{\{T<u-1/2\}} - \bar\pi\big((-\infty,u-1/2)\big)\Big).
  \]
  For $u\in(0,1/4)$, we have $u-1/2<-1/4<-a_0\le T$, so $q_{S,T}(u)-q_{\bar\mu}(u)=S/8$. For $v\in(1/2-h,1/2+h)$, we have $v>1/4$, so $q_{S,T}(v)-q_{\bar\mu}(v)=\frac{1}{4}(\mathbf 1_{\{T<v-1/2\}}-\bar\pi((-\infty,v-1/2)))$. Using $\mathbb E_{Q_e}[S]=0$, we obtain for all $(u,v)\in(0,1/4)\times(1/2-h,1/2+h)$,
  \[
    C_{Q_e}(u,v)
    = \frac{1}{32}\mathbb E_{Q_e}\big[S\,\mathbf 1_{\{T<v-1/2\}}\big]
    = \frac{(-1)^e}{16}\Big(\mathbb E_{\pi_+}\big[q_{+1,T}(v)\big] - \mathbb E_{\pi_-}\big[q_{+1,T}(v)\big]\Big),
  \]
  whence $(C_{Q_0}-C_{Q_1})(u,v)=\frac{1}{8}(\mathbb E_{\pi_+}[q_{+1,T}(v)]-\mathbb E_{\pi_-}[q_{+1,T}(v)])\ge 1/64$ on this rectangle of area $h/2$ by \eqref{eq:chebyshev-gap}. Integrating its square over $(0,1/4)\times(1/2-h,1/2+h)$ gives
  \[
    \|C_{Q_0}-C_{Q_1}\|_2
    \ge \frac{1}{64}\sqrt{\frac{h}{2}}
    = \frac{\sqrt{c_*}}{64\sqrt 2}\left(\frac{a}{N}\right)^{1/2}.
  \]
\end{itemize}
Since $\pi_+,\pi_-$ match moments up to degree $N$ (in particular satisfying \eqref{eq:prop-moments}), Assumptions~1--3 of Lemma~\ref{lem:lb-engine} hold with $b=1/2$, $a_0=1/8$, and $B=6$, yielding both lower bounds with a universal constant.
\end{proof}

\subsection{Proof of Proposition~\ref{prop:lb-n} (parametric lower bounds)}

\begin{restated}{Proposition}{prop:lb-n}{Parametric ($n^{-1/2}$) lower bounds}
For all $n\ge 2$ and $m\ge 1$,
\[
  \min\!\big\{R^{\mathrm{bar}}_{n,m}(\mathcal Q_{\mathrm{lib}}),\,R^{\mathrm{cov}}_{n,m}(\mathcal Q_{\mathrm{lib}})\big\}
  \gtrsim n^{-1/2},
\]
up to a universal constant, and for every $\alpha>0$, $0<a_*<1$, and $M_f>1$,
\[
  \min\!\big\{R^{\mathrm{bar}}_{n,m}(\mathcal D_\alpha(a_*,M_f)),\,R^{\mathrm{cov}}_{n,m}(\mathcal D_\alpha(a_*,M_f))\big\}
  \gtrsim_{\alpha,a_*,M_f} n^{-1/2}.
\]
\end{restated}

\begin{proof}[Proof of Proposition~\ref{prop:lb-n}]
Let $\mu_0,\mu_1\in\mathcal P(I)$ be two fixed distinct distributions with quantiles $q_0,q_1$:
\begin{itemize}
  \item on $\mathcal Q_{\mathrm{lib}}$, take $\mu_0=\delta_0$ and $\mu_1=\delta_1$, so $\|q_1-q_0\|_2=1$;
  \item on $\mathcal D_\alpha(a_*,M_f)$, take $\mu_0=\mathrm{Unif}(I)$ ($q_0(u)=u$) and $\mu_1$ with quantile $q_1(u)=u+\varepsilon_0\psi(u)$ (using the smooth cutoff $\psi$ of Appendix~\ref{subsec:app-lb-regular}), where Lemma~\ref{lem:local-inversion} guarantees that $f_{\mu_1}\ge a_*$ and $\|f_{\mu_1}\|_{C^\alpha}\le M_f$ for $\varepsilon_0>0$ sufficiently small depending only on $(\alpha,a_*,M_f)$, so every mixture $Q_\theta=(1-\theta)\delta_{\mu_0}+\theta\delta_{\mu_1}$ belongs to $\mathcal D_\alpha(a_*,M_f)$ and $\|q_1-q_0\|_2=\varepsilon_0\|\psi\|_2>0$.
\end{itemize}

For $\theta\in(0,1)$, define $Q_\theta=(1-\theta)\delta_{\mu_0}+\theta\delta_{\mu_1}$, and set $\theta_0=1/4$ and $\theta_1=1/4+(8\sqrt n)^{-1}$. Then $q_{\bar\mu_{\theta}}=(1-\theta)q_0+\theta q_1$ and $C_{Q_\theta}=\theta(1-\theta)(q_1-q_0)^{\otimes 2}$, so
\[
  \begin{aligned}
    \|q_{\bar\mu_{\theta_1}}-q_{\bar\mu_{\theta_0}}\|_2
      &= \frac{1}{8\sqrt n}\|q_1-q_0\|_2,\\
    \|C_{Q_{\theta_1}}-C_{Q_{\theta_0}}\|_2
      &= \frac{1}{8\sqrt n}\!\left(\frac{1}{2}-\frac{1}{8\sqrt n}\right)\!\|q_1-q_0\|_2^2
       \ge \frac{3}{64\sqrt n}\|q_1-q_0\|_2^2.
  \end{aligned}
\]

Under $Q_\theta$, the observed blocks are generated by applying the same conditional sampling kernel to $n$ i.i.d.\ $\mathrm{Bernoulli}(\theta)$ labels selecting $\mu_0$ or $\mu_1$. By Lemma~\ref{lem:le-cam},
\[
  d_{\mathrm{TV}}\big(P_{Q_{\theta_0},m}^{\otimes n},P_{Q_{\theta_1},m}^{\otimes n}\big)
  \le d_{\mathrm{TV}}\big(\mathrm{Bern}(\theta_0)^{\otimes n},\mathrm{Bern}(\theta_1)^{\otimes n}\big).
\]
For one Bernoulli variable, the likelihood ratio $L_i$ of $\mathrm{Bern}(\theta_1)$ to $\mathrm{Bern}(\theta_0)$ satisfies $\mathbb E_{\theta_0}[L_i]=1$ and
\[
  \mathbb E_{\theta_0}[L_i^2]
  = 1 + \frac{(\theta_1-\theta_0)^2}{\theta_0(1-\theta_0)}
  = 1 + \frac{1}{12n}.
\]
By independence across the $n$ labels,
\[
  \mathbb E_{\theta_0}\!\left[\left(\prod_{i=1}^n L_i - 1\right)^2\right]
  = \left(1+\frac{1}{12n}\right)^n - 1
  \le e^{1/12} - 1
  < \frac{1}{4},
\]
so Cauchy--Schwarz gives $d_{\mathrm{TV}}(\mathrm{Bern}(\theta_0)^{\otimes n},\mathrm{Bern}(\theta_1)^{\otimes n})\le \frac{1}{2}\sqrt{e^{1/12}-1}<1/4$. Applying \eqref{eq:le-cam} yields both $n^{-1/2}$ lower bounds.
\end{proof}

\end{document}